\documentclass[11pt]{amsart}
\usepackage[a4paper,margin=24mm]{geometry}
\usepackage{amsmath,amssymb,amsthm,mathtools,mathrsfs,booktabs,array}
\usepackage[expansion=false]{microtype}
\usepackage{xcolor}
\usepackage[bookmarksnumbered,colorlinks=true,linkcolor=blue!45!black,
  citecolor=blue!45!black,urlcolor=blue!45!black]{hyperref}
\hypersetup{pdftitle={Associated varieties of simple affine vertex algebras},
  pdfauthor={Cuipo Jiang, Jingtian Song, Tong Wu, Yubing Zhang},
  pdfsubject={A uniform proof by affine cells and Levi restriction},pdfdisplaydoctitle=true}
\numberwithin{equation}{section}
\allowdisplaybreaks[2]
\newtheorem{theorem}{Theorem}[section]
\newtheorem{proposition}[theorem]{Proposition}
\newtheorem{lemma}[theorem]{Lemma}
\newtheorem{corollary}[theorem]{Corollary}
\newtheorem*{corollary*}{Corollary}
\theoremstyle{definition}

\theoremstyle{remark}

\theoremstyle{plain}
\newtheorem{thm}[theorem]{Theorem}

\theoremstyle{definition}

\theoremstyle{plain}

\DeclareMathOperator{\ad}{ad}
\DeclareMathOperator{\Ind}{Ind}
\DeclareMathOperator{\sgn}{sgn}
\DeclareMathOperator{\lie}{Lie}
\DeclareMathOperator{\spr}{Spr}
\DeclareMathOperator{\AV}{AV}
\newcommand{\g}{\mathfrak g}
\newcommand{\gh}{\widehat{\g}}
\newcommand{\frakh}{\mathfrak h}
\newcommand{\hh}{\widehat{\frakh}}
\newcommand{\lfr}{\mathfrak l}
\newcommand{\zf}{\mathfrak z}
\newcommand{\NN}{\mathcal N}
\newcommand{\OO}{\mathbb{O}}
\newcommand{\C}{\mathbb C}
\newcommand{\Z}{\mathbb Z}
\newcommand{\cH}{\mathcal H}
\newcommand{\vac}{\mathbf 1}
\newcommand{\one}{\mathbf 1}
\newcommand{\gdual}{{\mathfrak g^\vee}}
\newcommand{\Gdual}{{G^\vee}}
\newcommand{\grvar}{\mathsf q}
\newcommand{\indic}[1]{\mathbf 1_{\{#1\}}}
\DeclareMathOperator{\Ad}{Ad}
\DeclareMathOperator{\Hom}{Hom}

\DeclareMathOperator{\id}{id}
\DeclareMathOperator{\rank}{rank}
\newcommand{\R}{\mathbb R}

\title{Associated varieties of simple affine vertex algebras}
\newcommand{\SJTUAddress}{School of Mathematical Sciences, Shanghai Jiao Tong University, Shanghai 200240, China}

\author{Cuipo Jiang}
\author{Jingtian Song}
\author{Tong Wu}
\author{Yubing Zhang}
\address{Cuipo Jiang, Jingtian Song, Tong Wu, and Yubing Zhang, \SJTUAddress}
\email[Jiang]{\href{mailto:cpjiang@sjtu.edu.cn}{\textcolor{black}{cpjiang@sjtu.edu.cn}}}
\email[Song]{\href{mailto:dailycrazy@sjtu.edu.cn}{\textcolor{black}{dailycrazy@sjtu.edu.cn}}}
\email[Wu]{\href{mailto:wt_lovetju@sjtu.edu.cn}{\textcolor{black}{wt\_lovetju@sjtu.edu.cn}}}
\email[Zhang]{\href{mailto:silence.z@sjtu.edu.cn}{\textcolor{black}{silence.z@sjtu.edu.cn}}}
\date{}

\begin{document}
\begin{abstract}
  For every finite-dimensional complex simple Lie algebra \(\g\) and rational level \(k>-h^\vee\), we determine the associated variety of the simple affine vertex algebra \(L_k(\g)\), which is the closure of a Jordan class.
  Using Bala–Carter theory and covering Barbasch–Vogan duality, we determine this class explicitly.
  This proves the conjecture of Shan-Yan-Zhao~\cite{SYZ25,SYZ} in simply laced types and extends it to all types.
\end{abstract}
\maketitle
\markboth{Associated varieties of simple affine vertex algebras}{Associated varieties of simple affine vertex algebras}
\setcounter{tocdepth}{1}
\tableofcontents

\section{Introduction}\label{sec:main}
Let \(\g\) be a finite-dimensional complex simple Lie algebra with adjoint group \(G\), Coxeter number \(h\), dual Coxeter number \(h^\vee\) and lacing number \(r^\vee\).
For \(k\in\C\), let \(V^k(\g)\) be the universal affine vertex algebra at level \(k\)~\cite{FZ92,LL04} and \(L_k(\g)\) its simple graded quotient.
The \emph{associated variety} \(X_{L_k(\g)}\) of \(L_k(\g)\), introduced in~\cite{Ara12}, is the maximal spectrum of its \(C_2\)-algebra~\cite{Zhu96}, with the reduced structure.
Identifying \(\g^*\) with \(\g\) by the normalized invariant form, we regard \(X_{L_k(\g)}\) as a closed conical \(G\)-stable subvariety of \(\g\).

By Arakawa-Jiang-Moreau~\cite{AJM} and Gorelik-Kac~\cite{GK07},
\[
  X_{L_k(\g)}\subsetneq\g
  \quad\Longleftrightarrow\quad V^k(\g)\text{ is not simple}
  \quad\Longleftrightarrow\quad r^\vee(k+h^\vee)\in\mathbb Q_{\ge0}\setminus\{1/m:m\in\Z_{>0}\}.
\]
Thus \(V^k(\g)\) is simple and \(X_{L_k(\g)}=\g\) whenever \(k+h^\vee\notin\mathbb Q_{\ge0}\).
At the critical level \(k=-h^\vee\), it follows from~\cite{FF92,FG04} that \(X_{L_k(\g)}=\NN(\g)\), the nilpotent cone of \(\g\).
We therefore assume throughout that \(k+h^\vee\in\mathbb Q_{>0}\) and write
\begin{equation}\label{eq:level}
  k+h^\vee=\frac pq,\qquad p,q\in\Z_{>0},\qquad \gcd(p,q)=1.
\end{equation}

The level \(k\) is called \emph{admissible}~\cite{KW89,KW08} if
\[
  p\ge
  \begin{cases}
    h^\vee & \text{if }\gcd(q,r^\vee)=1,\\
    h & \text{if }\gcd(q,r^\vee)>1.
  \end{cases}
\]
For admissible \(k\), Arakawa~\cite{arakawa2015} proved that \(X_{L_k(\g)}\) is the closure of a nilpotent orbit depending only on \(q\).
Arakawa-van~Ekeren-Moreau~\cite{AvEM} realized this orbit closure as the associated variety of a primitive ideal of \(U(\g)\).

Nilpotent orbit closures also occur at non-admissible levels.
For \(\g\) of type \(D_4\), \(E_6\), \(E_7\) or \(E_8\) and \(k=-h^\vee/6-1\), Arakawa-Moreau~\cite{AMJoseph} obtained the closure of the minimal nilpotent orbit.
The closure of the subregular orbit occurs in type \(G_2\) at \(k=-2\) and in type \(D_4\) at \(k=-14/3\), as shown by Arakawa-Dai-Fasquel-Li-Moreau~\cite{ADFLM} and Adamovi\'c-Vukorepa~\cite{AV}, respectively.
Recently, Adamovi\'c-Dai-Sun~\cite{ADS} classified the noncritical levels for which \(X_{L_k(\g)}\) is contained in the nilpotent cone.

A proper associated variety may also contain nonzero semisimple elements.
Arakawa-Moreau~\cite{AMSheets} showed that the associated varieties of \(L_{-1}(\mathfrak{sl}_n)\) for \(n\ge4\), \(L_{-m}(\mathfrak{sl}_{2m})\) for \(m\ge2\), and \(L_{2-r}(\mathfrak{so}_{2r})\) for odd \(r\ge5\) are closures of Dixmier sheets.
Arakawa-Futorny-K\v{r}i\v{z}ka~\cite{AFK} showed that if their chiralization of the generalized Grothendieck simultaneous resolution exists at level \(k\), then \(X_{L_k(\g)}\) is contained in the closure of the corresponding Dixmier sheet.
They also gave explicit examples in classical and exceptional types.

Fasquel~\cite{Fasquel} proved that \(X_{L_{-5/2}(\mathfrak{sl}_4)}\) is the closure of the Jordan class of an element with both semisimple and nilpotent parts nonzero.
For \(\g=\mathfrak{sl}_3\), Jiang-Song~\cite{JS} determined \(X_{L_k(\g)}\) for all non-admissible levels.

For simply laced \(\g\), Shan-Yan-Zhao~\cite{SYZ25,SYZ} conjectured a uniform description of the associated variety, first at integral levels and then at rational levels.
In this paper, we prove their conjecture and extend it to all types.
For every \(k\) as in~\eqref{eq:level}, we show that \(X_{L_k(\g)}\) is the closure of a Jordan class and determine this class explicitly from the vacuum cell of the integral affine Weyl group.

\subsection{The main result}
For semisimple \(s\in\g\), write \(L_s=G^s\) and \(\lfr_s=\lie L_s=\g^s\).
For a Levi subgroup \(L\subseteq G\) with Lie algebra \(\lfr\), write \(\zf(\lfr)\) for the centre of \(\lfr\) and \(\NN(\lfr)=\NN([\lfr,\lfr])\) for its \emph{nilpotent cone}.
The \emph{Jordan class} of a nilpotent \(L\)-orbit \(\OO\subseteq\NN(\lfr)\) is
\[J(\lfr,\OO)=G\cdot\bigl(\zf(\lfr)^{\mathrm{reg}}+\OO\bigr),\qquad \zf(\lfr)^{\mathrm{reg}}=\{s\in\zf(\lfr):L_s=L\}.\]

Let \(\Gdual\) be the dual group of the degree-\(q\) cover of the simply connected group with Lie algebra \(\g\), and let \(\gdual=\lie\Gdual\).
The correspondence of simple roots gives a bijection between the standard Levi subgroups of \(G\) and \(\Gdual\).
For any Levi subgroup \(L\subseteq G\), the corresponding Levi subgroup \(L^\vee\subseteq\Gdual\) is determined up to conjugacy.
Write \(\lfr^\vee=\lie L^\vee\) and denote the covering Barbasch--Vogan duality maps for the induced covers~\cite{GLLS} by
\[d_L\colon\NN(\lfr^\vee)/L^\vee\longrightarrow\NN(\lfr)/L,\qquad d_{L^\vee}\colon\NN(\lfr)/L\longrightarrow\NN(\lfr^\vee)/L^\vee.\]

Let \(\mathbf c_0\) be the two-sided cell of the vacuum label \(x\) in the integral affine Weyl group \(\widehat W\) (see \cite{JSW}).
Under Lusztig's bijection, \(\mathbf c_0\) corresponds to a nilpotent \(\Gdual\)-orbit \(\OO_{\mathbf c_0}\).
Proposition~\ref{prop:vacuum-cell} characterizes this orbit by
\begin{equation}\label{eq:source}
  \overline{\OO_{\mathbf c_0}}=\{y\in\gdual:\pi_{q\theta^\vee}(y)^{2p}=0\},
\end{equation}
where \(\theta\) is the highest root of \(\g\) and \(\pi_{q\theta^\vee}\) is the irreducible finite-dimensional representation of \(\gdual\) of highest weight \(q\theta^\vee\).

\begin{theorem}\label{thm:main}
  Let \(\g\) be a finite-dimensional complex simple Lie algebra and let \(k\in\mathbb Q\) satisfy \(k>-h^\vee\).
  Choose a \emph{Bala--Carter datum} \((L^\vee,\OO_L^\circ)\) for \(\OO_{\mathbf c_0}\), i.e., a Levi subgroup \(L^\vee\subseteq\Gdual\)
  together with a distinguished nilpotent \(L^\vee\)-orbit \(\OO_L^\circ\subseteq\lfr^\vee\) satisfying \(\Gdual\cdot\OO_L^\circ=\OO_{\mathbf c_0}\).
  Let \(L\subseteq G\) be the corresponding Levi subgroup and put \(\OO=d_L(\OO_L^\circ)\).
  Then
  \begin{equation}\label{eq:whole}
    X_{L_k(\g)}=\overline{J(\lfr,\OO)}.
  \end{equation}
  Equivalently, for every Jordan decomposition \(s+f\) in \(\g\),
  \begin{equation}\label{eq:main-point}
    s+f\in X_{L_k(\g)}\quad\Longleftrightarrow\quad \OO_{\mathbf c_0}\cap\overline{d_{L_s^\vee}(L_s\cdot f)}\ne\varnothing,
  \end{equation}
  where the closure on the right is taken in \(\lfr_s^\vee\).
  In particular, for simply laced \(\g\), \eqref{eq:whole} is the formula conjectured by Shan-Yan-Zhao
  in~\cite[Conjecture~2.4.1]{SYZ25} for \(q=1\) and in~\cite[(2.4.2) and Conjecture~3.1.1]{SYZ} for arbitrary \(q\).
\end{theorem}

\begin{corollary}\label{cor:main-geometry}
  With the notation of Theorem~\ref{thm:main}, \(X_{L_k(\g)}\) is irreducible and its semisimple and nilpotent loci are given by
  \begin{equation}\label{eq:ssnil}
    \bigl(X_{L_k(\g)}\bigr)_{\rm ss}=G\cdot\zf(\lfr),\qquad X_{L_k(\g)}\cap\NN(\g)=\overline{d_G(\OO_{\mathbf c_0})}=\overline{\Ind_L^G\OO},
  \end{equation}
  where \(\Ind_L^G\) denotes Lusztig--Spaltenstein induction.
\end{corollary}

\subsection{Outline of the proof}
We prove \eqref{eq:whole} by fixing the semisimple part \(s\) in the Jordan decomposition and comparing the fibres of the two varieties over \(s\).
In Section~\ref{sec:intersect} we show that the fibre of \(\overline{J(\lfr,\OO)}\) is nonempty if and only if \(\OO_{\mathbf c_0}\) meets \(\lfr_s^\vee\).
In this case the intersection is a single \(L_s^\vee\)-orbit, and the fibre is the closure of its image under \(d_{L_s}\).
In Section~\ref{sec:wakimoto} we use the parabolic Wakimoto homomorphism to identify the fibre of \(X_{L_k(\g)}\) with \(X_{B_{L_s}}\cap\NN(\lfr_s)\),
where \(B_{L_s}\) is a graded quotient of the universal affine vertex algebra of \([\lfr_s,\lfr_s]\).

Let \(V\) be a nonzero graded quotient of \(V^k(\g)\).
In Section~\ref{sec:weak-modules} we consider simple affine highest weight modules.
Starting with one such module in the vacuum block, we use Arkhipov's twisting functors and the Kazhdan--Lusztig left preorder to construct others.
We find points of \(X_V\) by studying the common annihilator of their top spaces with respect to a suitable shifted grading.
We apply this method in the next two sections, first to a family of modules and then to a single module.

In Section~\ref{sec:euler} we translate Levi labels along the centre of \(\lfr_s\) to show that \(B_{L_s}\ne0\) if and only if \(\OO_{\mathbf c_0}\) meets \(\lfr_s^\vee\).
In this case all simple subquotients of \(B_{L_s}\) correspond to the same \(L_s^\vee\)-orbit \(\OO_{\mathbf c_0}\cap\lfr_s^\vee\).
In Section~\ref{sec:nil-support} we combine Drinfeld--Sokolov reduction with the construction of Section~\ref{sec:weak-modules} to obtain a cell criterion for \(X_V\cap\NN(\g)\).
Applying this criterion to each simple factor of \([\lfr_s,\lfr_s]\) and using the adjunction in Section~\ref{sec:cell-orbits}, we obtain the same orbit closure as in Section~\ref{sec:intersect}.
Thus the two fibres coincide for every semisimple \(s\).
In Section~\ref{sec:finish} we deduce Theorem~\ref{thm:main} from the uniqueness of the Jordan decomposition.

\smallskip
\paragraph{\textbf{Acknowledgements.}}
The first author thanks Tomoyuki Arakawa, Libor K\v{r}i\v{z}ka, Peng Shan, Anne Moreau, Dra\v{z}en Adamovi\'c and Vyacheslav Futorny for valuable discussions and comments.
In unpublished work in 2025, Arakawa-Jiang-K\v{r}i\v{z}ka determined the associated variety of \(L_k(\mathfrak{sl}_n)\) in the cases \(p=n-1\) and \(n=2p\).
Some of the results in type \(G_2\) were presented at the conference “Vertex algebras and related topics” at RIMS, Kyoto University, in March 2026.
The results for \(\mathfrak{sl}_n\) with \(p\mid n\) were presented at “Workshop on Lie theory at Hefei University of Technology and the 13th regional algebra conference” in September 2026.
The results in type \(A\) were presented at “Algebraic conference in Shanghai University” in November 2026.
We thank the organizers for their invitations and hospitality.

\section{Preliminaries}\label{sec:pre}

\subsection{Affine vertex algebras and associated varieties}\label{sec:affine-vacuum}
Fix a Cartan subalgebra \(\frakh\) of \(\g\) and a set of positive roots \(\Phi^+\) in the root system \(\Phi\) of \((\g,\frakh)\).
Then
\[\g=\mathfrak n_-\oplus\frakh\oplus\mathfrak n_+,\qquad \mathfrak n_\pm=\bigoplus_{\alpha\in\Phi^+}\g_{\pm\alpha}.\]
Let \(r^\vee\) be the lacing number, \(\theta\) the highest root and \(\theta_s\) the highest short root, with \(\theta_s=\theta\) in simply laced types.
We identify \(\frakh\) with \(\frakh^*\) using the \emph{normalized invariant bilinear form} \((\cdot,\cdot)\) on \(\g\), for which \((\alpha,\alpha)=2\) for every long root \(\alpha\).
Put
\[\alpha^\vee=\frac{2\alpha}{(\alpha,\alpha)},\qquad \rho=\frac12\sum_{\alpha\in\Phi^+}\alpha,\qquad \rho^\vee=\frac12\sum_{\alpha\in\Phi^+}\alpha^\vee,\qquad \|\xi\|^2=(\xi,\xi).\]
Index the simple roots \(\alpha_i\) by \(J=\{1,\ldots,n\}\), where \(n=\rank\g\).
The reflections \(s_i=s_{\alpha_i}\) generate the \emph{Weyl group} \(W\).
Put
\[Q=\sum_i\Z\alpha_i,\qquad Q^\vee=\sum_i\Z\alpha_i^\vee,\qquad P_+=\{\mu\in\frakh^*:(\mu,\alpha_i^\vee)\in\Z_{\ge0}\text{ for all }i\in J\}.\]

For \(x\in\g\) and \(m\in\Z\), write \(x(m)=x\otimes t^m\).
The \emph{affine Lie algebra}
\[\gh=\g[t,t^{-1}]\oplus\C K\oplus\C D\]
has bracket given by
\[
  \begin{aligned}
    [x(m),y(n)]&=[x,y](m+n)+m(x,y)\delta_{m+n,0}K,\\
    [D,x(m)]&=mx(m),\qquad [K,\gh]=0.
  \end{aligned}
\]
Its triangular decomposition is
\[\gh=\widehat{\mathfrak n}_-\oplus\hh\oplus\widehat{\mathfrak n}_+,\qquad \hh=\frakh\oplus\C K\oplus\C D,\qquad \widehat{\mathfrak n}_\pm=\mathfrak n_\pm\oplus t^{\pm1}\g[t^{\pm1}].\]
We regard \(\frakh^*\) as the subspace of \(\hh^*\) vanishing on \(K\) and \(D\).
For \(\xi\in\hh^*\), write \(\bar\xi=\xi|_{\frakh}\) for its \emph{finite part}.
Let \(\Lambda_0,\delta\) be the basis dual to \(K,D\), extended by zero on \(\frakh\).
Extend the form to \(\hh^*\) by setting \((\Lambda_0,\delta)=1\), \((\Lambda_0,\Lambda_0)=(\delta,\delta)=0\), and \((\frakh^*,\C\Lambda_0+\C\delta)=0\).
Put \(\alpha_0=\delta-\theta\), \(\widehat Q_+=\sum_{i=0}^n\Z_{\ge0}\alpha_i\), and \(\widehat\rho=\rho+h^\vee\Lambda_0\).

Let \(L(\lambda)\) be the simple \(\gh\)-module of highest weight \(\lambda\in\hh^*\).
On the one-dimensional module \(\C_k\), \(\g[t]\) and \(D\) act by zero and \(K\) by \(k\).
The \emph{universal affine vertex algebra} at level \(k\)~\cite{FZ92,LL04} is the \emph{vacuum module}
\[V^k(\g)=U(\gh)\otimes_{U(\g[t]\oplus\C K\oplus\C D)}\C_k.\]
Its \emph{vacuum vector} \(\vac=1\otimes1\) has highest weight \(k\Lambda_0\).
Since \(k\ne-h^\vee\), the Sugawara operator \(L_0=-D\) gives the grading by \emph{conformal weight}
\[V^k(\g)=\bigoplus_{d\ge0}V^k(\g)[d],\qquad V^k(\g)[d]=\{v\in V^k(\g):Dv=-dv\}.\]
The vertex algebra ideals of \(V^k(\g)\) are precisely its graded \(\gh\)-submodules.
Denote the unique maximal proper ideal by \(N\) and the simple quotient by \(L_k(\g)=V^k(\g)/N\).

For a vertex algebra \(V\)~\cite{Bor86,FLM89,Kac98,FBZ04,LL04}, put
\[C_2(V)=\operatorname{span}\{a_{(-2)}b:a,b\in V\},\qquad R_V=V/C_2(V),\qquad X_V=\operatorname{Specm} R_V.\]
Here \(X_V\) is the \emph{associated variety} of \(V\)~\cite{Ara12}.
The \emph{\(C_2\)-algebra} \(R_V\) is a Poisson algebra by Zhu~\cite{Zhu96}.
For the quotient map \(\sigma\colon V\to R_V\), we have
\[\sigma(a)\sigma(b)=\sigma(a_{(-1)}b),\qquad \{\sigma(a),\sigma(b)\}=\sigma(a_{(0)}b)\quad (a,b\in V).\]
For a graded quotient \(V\) of \(V^k(\g)\), we have \(C_2(V)=t^{-2}\g[t^{-1}]V\).
In particular, the PBW theorem gives an isomorphism
\[S(\g)\xrightarrow{\sim} R_{V^k(\g)},\qquad a\longmapsto\sigma(a(-1)\vac).\]
With \(J_V=\ker(V^k(\g)\to V)\) and \(\sigma\) now the quotient map for \(V^k(\g)\), we get \(R_V=S(\g)/\sigma(J_V)\).
Hence
\begin{equation}\label{eq:c2-ideal}
  X_V=\{\xi\in\g:\sigma(v)(\xi)=0\ \text{for all }v\in J_V\},
\end{equation}
which is a closed conical \(G\)-stable subset of \(\g\).

A module \(M\) over \([\gh,\gh]=\g[t,t^{-1}]\oplus\C K\) is called \emph{smooth} if \(x(n)m=0\) for \(n\gg0\), for any \(x\in\g\) and \(m\in M\).
By \cite[\S2.5]{arakawa2015}, weak \(V^k(\g)\)-modules are precisely the smooth modules of level \(k\).
Such a module \(M\) is a weak \(V\)-module if and only if
\[v_{(n)}M=0\qquad(v\in J_V,\ n\in\Z).\]

\subsection{The dual group and the integral affine Weyl group}\label{subsec:integral}
We define a \(W\)-invariant integral quadratic form on \(Q^\vee\) with value \(1\) on short coroots, which determines a degree-\(q\) cover of the simply connected group with Lie algebra \(\g\).
Let \(\Gdual\) be the \emph{dual group} of this cover \cite[\S2.2]{Weissman}.
For \(\alpha\in\Phi\), let
\[d_\alpha=\frac{(\alpha^\vee,\alpha^\vee)}{2}=\frac{2}{(\alpha,\alpha)},\qquad n_\alpha=\frac{q}{\gcd(q,d_\alpha)}.\]
In the notation of~\cite[\S2.1]{GLLS}, the root of \(\Gdual\) corresponding to \(\alpha\) and its coroot are, respectively,
\begin{equation}\label{eq:cover}
  \widetilde\alpha^\vee=n_\alpha\alpha^\vee,\qquad \widetilde\alpha=\frac{\alpha}{n_\alpha}.
\end{equation}
Since \(s_{\widetilde\alpha^\vee}=s_\alpha\), we identify the Weyl groups of \(G\) and \(\Gdual\).
The correspondence of simple roots \(\alpha_i\leftrightarrow\widetilde\alpha_i^\vee\) gives a bijection between their standard Levi subgroups \cite[\S2.5]{Weissman}.

By \eqref{eq:cover}, \(\Phi(\Gdual)=q\Phi^\vee\) if \(\gcd(q,r^\vee)=1\) and \(\Phi(\Gdual)=q\Phi\) otherwise.
For a root \(\widetilde\alpha^\vee\) of \(\Gdual\), we define \(d_{\widetilde\alpha^\vee}\) and \(n_{\widetilde\alpha^\vee}\) by the same formulas at degree \(q\), normalizing the long roots of \(\Gdual\) to have squared length \(2\).
Thus for every \(\alpha\in\Phi\)
\begin{equation}\label{eq:periods}
  d_{\widetilde\alpha^\vee}=
  \begin{cases}
    r^\vee/d_{\alpha},&\gcd(q,r^\vee)=1,\\
    d_{\alpha},&\gcd(q,r^\vee)>1,
  \end{cases}
  \qquad n_{\widetilde\alpha^\vee}=n_\alpha.
\end{equation}
Applying \eqref{eq:cover} at the same degree \(q\) sends \(\widetilde\alpha^\vee\) to \(n_{\alpha}\widetilde\alpha=\alpha\) and hence recovers the original root system.

For \(\gamma\in Q^\vee\), define \(t_\gamma\) on \(\hh^*\) by
\[t_\gamma(\xi)=\xi+\xi(K)\gamma-\bigl((\bar\xi,\gamma)+\tfrac12\xi(K)\|\gamma\|^2\bigr)\delta.\]
For a sublattice \(A\subseteq Q^\vee\), write \(T_A=\{t_\gamma:\gamma\in A\}\).
By~\cite[Proposition~6.5 and (6.5.8)]{kac1990}, the \emph{affine Weyl group} of \(\gh\) is
\[W_{\rm aff}=\langle s_{\alpha_0},\ldots,s_{\alpha_n}\rangle=T_{Q^\vee}\rtimes W.\]
The \emph{integral root system} of \(\lambda\in\hh^*\) consists of the real affine roots \(\beta\) with \(\langle\lambda+\widehat\rho,\beta^\vee\rangle\in\Z\).
Their reflections generate the \emph{integral Weyl group} of \(\lambda\).
For \(\alpha\in\Phi\) and \(j\in\Z\), we have
\[\langle k\Lambda_0+\widehat\rho,(\alpha+j\delta)^\vee\rangle=\langle\rho,\alpha^\vee\rangle+\frac pq d_\alpha j.\]
The integral root system of \(k\Lambda_0\) is therefore
\(\{\alpha+jn_\alpha\delta:\alpha\in\Phi,\ j\in\Z\}.\)
Its simple roots are \(\beta_i=\alpha_i\) for \(i\in J\) and
\[
  \beta_0=
  \begin{cases}
    q\delta-\theta,&\gcd(q,r^\vee)=1,\\
    (q/r^\vee)\delta-\theta_s,&\gcd(q,r^\vee)>1.
  \end{cases}
\]
Set \(s_0=s_{\beta_0}\) and \(\mathcal S=\{s_0,s_1,\ldots,s_n\}\).
The integral Weyl group of \(k\Lambda_0\) is
\[\widehat W=\langle s_0,s_1,\ldots,s_n\rangle=T_\Gamma\rtimes W,\qquad \Gamma=\sum_{\alpha\in\Phi}\Z n_\alpha\alpha^\vee.\]
Thus \eqref{eq:cover} identifies the translation lattice \(\Gamma\) with the root lattice of \(\Gdual\). We also define \(\operatorname{lin}\colon W_{\rm aff}\to W\) by \(\operatorname{lin}(t_\gamma w)=w\).

For \(\xi\in\hh^*\) with \(\xi(K)=p/q\), the translation formula gives
\begin{equation}\label{eq:finite-part-action}
  \frac qp\overline{t_\gamma w\xi}=w\left(\frac qp\bar\xi\right)+\gamma\qquad(\gamma\in\Gamma,\ w\in W).
\end{equation}
We let \(\widehat W\) act on \(\frakh^*\) by \((t_\gamma w)(u)=w(u)+\gamma\) for \(u\in\frakh^*\).
By \eqref{eq:finite-part-action} and the invariance of the bilinear form on \(\hh^*\), \(\xi\) and \((q/p)\bar\xi\) have the same stabilizer in \(\widehat W\) whenever \(\xi(K)=p/q\).

On \(\R Q^\vee\), the reflection \(s_{\alpha-jn_\alpha\delta}=t_{jn_\alpha\alpha^\vee}s_\alpha\) fixes the hyperplane \(\alpha(h)=jn_\alpha\) pointwise.
The \emph{fundamental alcove} of \(\widehat W\) is
\[\mathcal A=\{h\in\R Q^\vee:0<\alpha(h)<n_\alpha\text{ for all }\alpha\in\Phi^+\}.\]

Write \(\ell\) and \(\le\) for the length function and Bruhat order of \(\widehat W\).
For \(K\subseteq\{0,\ldots,n\}\), let \(W_K=\langle s_i:i\in K\rangle\).
When \(W_K\) is finite, write \(w_K\) for its longest element.
Since \(W_J=W\), we write
\[{}^J\widehat W=\{y\in\widehat W:\ell(s_i y)>\ell(y)\text{ for all }i\in J\}\]
for the set of \emph{minimal length representatives} of \(W\backslash\widehat W\).
Equivalently, \(y\in{}^J\widehat W\) if and only if \(y^{-1}\alpha_i>0\) for every \(i\in J\).

\subsection{The vacuum block}\label{subsec:block}
Let \(\Lambda\) be the unique weight in \(\widehat W(k\Lambda_0+\widehat\rho)\) satisfying \(\langle\Lambda,\beta_i^\vee\rangle\ge0\) for \(0\le i\le n\).
We have \((q/p)\bar\Lambda\in\overline{\mathcal A}\) and
\[
  \operatorname{Stab}_{\widehat W}(\Lambda)=W_I,
  \qquad
  I=\{i\in\{0,\ldots,n\}:s_i\Lambda=\Lambda\}.
\]
For \(w\in\widehat W\), let
\begin{equation}\label{eq:highest-weights}
  \mu_w=\overline{w\Lambda}-\rho\in Q,\qquad qd_w=\frac{q}{2p}(\mu_w,\mu_w+2\rho)\in \Z,\qquad w\Lambda-\widehat\rho=k\Lambda_0+\mu_w-qd_w\delta.
\end{equation}
\(qd_w\in\Z\) is the conformal weight of the highest weight vector.

Let \(\mathcal O\) be the category of \(\hh\)-weight \(\gh\)-modules with finite-dimensional weight spaces and weights contained in a finite union of sets \(\lambda-\widehat Q_+\), where \(\lambda\in\hh^*\).
The \emph{vacuum block} is the block of \(\mathcal O\) containing \(V^k(\g)\).
Since \(k\ne-h^\vee\), the linkage class of \(k\Lambda_0\) is \(\widehat W\Lambda-\widehat\rho\)~\cite[\S2.3]{fiebig2006}.
We index the simple objects \(L_y=L(y\Lambda-\widehat\rho)\) of this block by the longest representatives \(y\) of the cosets \(yW_I\).

The module \(L_y\) is locally finite over \(\g\) exactly when \(\mu_y\in P_+\).
The corresponding labels form the set
\[X=\{y\in{}^J\widehat W:y\text{ is longest in }yW_I\}=\{y\in\widehat W:y\text{ is longest in }yW_I,\ \mu_y\in P_+\}.\]
Indeed, for \(y\) longest in \(yW_I\) and \(i\in J\), we have
\[y^{-1}\alpha_i>0\quad\Longleftrightarrow\quad \langle y\Lambda,\alpha_i^\vee\rangle>0\quad\Longleftrightarrow\quad \langle\mu_y,\alpha_i^\vee\rangle\ge0.\]
If \(\langle y\Lambda,\alpha_i^\vee\rangle=0\), then \(y^{-1}\alpha_i\) is a root of \(W_I\) and is negative since \(y\) is longest in \(yW_I\).
For a nonzero pairing, the first equivalence follows from the dominance of \(\Lambda\) (see the proof of \cite[Proposition~3.2(iii)]{JSW}).
The second follows from \(\langle y\Lambda,\alpha_i^\vee\rangle=\langle\mu_y,\alpha_i^\vee\rangle+1\in\Z\).

The \emph{vacuum label} \(x\in X\) is characterized by \(x\Lambda=k\Lambda_0+\widehat\rho\).
For \(y\in X\), let \(\Delta_y\) be the \emph{parabolic Verma module} of highest weight \(y\Lambda-\widehat\rho\) for the parabolic subalgebra \(\g[t]\oplus\C K\oplus\C D\).
In particular, \(\Delta_x=V^k(\g)\) and \(L_x=L_k(\g)\).

\subsection{Kazhdan--Lusztig theory and characters}\label{subsec:kl}
Let \(\cH\) be the \emph{equal-parameter Hecke algebra} of \(\widehat W\) over \(\Z[z,z^{-1}]\).
Its \emph{standard basis} \(\{H_w:w\in\widehat W\}\) satisfies
\[(H_s+z)(H_s-z^{-1})=0\quad(s\in\mathcal S),\qquad H_uH_w=H_{uw}\quad\text{if }\ell(uw)=\ell(u)+\ell(w).\]
The \emph{bar involution} sends \(z\) to \(z^{-1}\) and \(H_w\) to \(H_{w^{-1}}^{-1}\).
Each element of the \emph{Kazhdan--Lusztig basis} \cite{kazhdan1979} is determined by bar invariance and the expansion
\[\underline H_w=\sum_{u\le w}h_{u,w}(z)H_u,\qquad h_{w,w}=1,\quad h_{u,w}\in z\Z[z]\quad(u<w).\]
In particular, \(\underline H_s=H_s+z\) for \(s\in\mathcal S\).
Set \(h_{u,w}=0\) if \(u\nleq w\).
Define the \emph{structure constants} \(h_{u,w,y}(z)\) by
\[\underline H_u\underline H_w=\sum_{y\in\widehat W}h_{u,w,y}(z)\underline H_y.\]
In the equal-parameter case, positivity~\cite[Corollary~1.2(1)--(2)]{EW} gives \(h_{u,w}\in\Z_{\ge0}[z]\) and \(h_{u,w,y}\in\Z_{\ge0}[z,z^{-1}]\).

At \(z=1\), we identify \(H_w(1)\) with \(w\in\C[\widehat W]\) and continue to write \(\underline H_w\) for \(\underline H_w(1)\).
Let \(D_y\) be the linear functional giving the coefficient of \(\underline H_y\) in this basis.
Then
\[\underline H_w=\sum_{u\le w}h_{u,w}(1)u,\qquad w=\sum_{y\le w}D_y(w)\underline H_y.\]
Thus on every finite Bruhat interval the matrices \((h_{u,w}(1))_{u,w}\) and \((D_y(w))_{y,w}\) are inverses.
The Kazhdan--Lusztig multiplication formula~\cite[Theorem~6.6(b) and Corollary~6.7(b)]{lusztig2014} gives
\[s\underline H_w=\underline H_w\quad(sw<w),\qquad \underline H_w s=\underline H_w\quad(ws<w)\qquad(s\in\mathcal S).\]
In particular, \(\underline H_{w_I}=\sum_{u\in W_I}u\), since it is supported on \(W_I\), is right \(W_I\)-invariant and has leading coefficient one.
If \(b\) is longest in \(bW_I\), then \(bs_i<b\) and hence \(\underline H_b s_i=\underline H_b\) for all \(i\in I\).
For such \(b\), the transition matrix from the coset sums \(b\underline H_{w_I}\) to \(\underline H_b\) is unitriangular with respect to the Bruhat order.
Thus the space of right \(W_I\)-invariants has the decomposition
\begin{equation}\label{eq:right-invariants}
  \C[\widehat W]\underline H_{w_I}
  =\bigoplus_{\substack{b\in\widehat W\\
    b\ \text{longest in }bW_I}}
  \C\underline H_b.
\end{equation}

Write \(M(\lambda)\) for the affine Verma module of highest weight \(\lambda\), and let \(y\) be the longest element of \(yW_I\).
Since \(k+h^\vee>0\) and \(\Lambda\) is dominant for the integral root system, the Kashiwara--Tanisaki character formula~\cite[Theorem~1.1(i)]{KT2}, applied to \(\Lambda-\widehat\rho\), gives
\begin{equation}\label{eq:sing}
  \operatorname{ch}L_y=\sum_{w\in\widehat W}D_y(w)\operatorname{ch}M(w\Lambda-\widehat\rho).
\end{equation}
With \(\widehat\Phi^+\) the set of positive affine roots, let
\[\widehat D=e^{\widehat\rho}\prod_{\gamma\in\widehat\Phi^+}(1-e^{-\gamma})^{\operatorname{mult}\gamma}.\]
Multiplying \eqref{eq:sing} by \(\widehat D\) replaces \(\operatorname{ch}M(w\Lambda-\widehat\rho)\) by \(e^{w\Lambda}\).
Summing the coefficients over the coset \(wW_I\) therefore gives
\begin{equation}\label{eq:coset}
  [e^{w\Lambda}]\bigl(\widehat D\,\operatorname{ch}L_y\bigr)=D_y(w\underline H_{w_I}).
\end{equation}

\section{Affine cells and covering duality}\label{sec:cell-orbits}
We use the Springer correspondence and Joseph's formula to determine the orbits attached to the vacuum cell and to the cells defined by Dynkin elements.
We also prove the adjunction \eqref{eq:cover-adjunction} for covering Barbasch--Vogan duality.

\subsection{Cells and the Springer correspondence}\label{subsec:cells}
For \(u,w\in\widehat W\), we write \(u\leftarrow_L w\)
(resp.\ \(u\leftarrow_R w\)) if \(h_{s,w,u}\ne0\)
(resp.\ \(h_{w,s,u}\ne0\)) for some \(s\in\mathcal S\).
For the \emph{left preorder}, write \(u\preceq_L w\) if \(u=u_0\leftarrow_L u_1\leftarrow_L\cdots\leftarrow_L u_m=w\) for some \(m\ge0\).
For the \emph{right preorder} \(\preceq_R\) use \(\leftarrow_R\), and for the \emph{two-sided preorder} \(\preceq_{LR}\) allow either arrow at each step \cite[\S8.1]{lusztig2014}.
The corresponding equivalence classes for \(\sim_L,\sim_R,\sim_{LR}\) are the \emph{left, right and two-sided cells}, respectively.
We use the same notation for finite Weyl groups.

Since \(\C[\widehat W]\) is generated by \(\underline H_s=1+s\), \(s\in\mathcal S\), positivity of the structure constants gives
\[u\preceq_{LR}w\quad\Longleftrightarrow\quad D_u(\underline H_v\underline H_w\underline H_{v'})>0\quad\text{for some }v,v'\in\widehat W.\]
Taking \(v'=1\) or \(v=1\) gives the analogous criterion for \(\preceq_L\) or \(\preceq_R\), respectively.

For the \emph{closure order} on nilpotent orbits, write \(\OO'\le\OO\) if \(\OO'\subseteq\overline{\OO}\).

\begin{thm}[{\cite[Theorem~4.8(b)]{lusztig1989}; \cite[Theorem~4(b)]{bezrukavnikov2009}}]\label{thm:cell-orbit}
  There is a bijection \(\mathbf c\mapsto\OO_{\mathbf c}\) from the two-sided cells of \(\widehat W\) to the nilpotent \(\Gdual\)-orbits in \(\gdual\) such that
  \[\mathbf c'\preceq_{LR}\mathbf c\quad\Longleftrightarrow\quad \OO_{\mathbf c'}\le \OO_{\mathbf c}.\]
\end{thm}

For \(w\in\mathbf c\), put \(\OO_w=\OO_{\mathbf c}\).
Recall that Lusztig's \emph{\(a\)-function} is given by
\[a(w)=\max_{x,y\in\widehat W}\deg_z h_{x,y,w}(z),\qquad \deg_z 0=-\infty.\]
The maximum exists by \cite[\S\S13.3--13.4, 13.6]{lusztig2014}.
In the equal-parameter case, P4 and P9 of \cite[\S\S14.2 and 15.6]{lusztig2014} give
\[u\preceq_{LR}w\ \Longrightarrow\ a(u)\ge a(w),\qquad
  u\preceq_L w,\ a(u)=a(w)\ \Longrightarrow\ u\sim_L w.\]
In particular, \(a(\mathbf c):=a(w)\) is independent of \(w\in\mathbf c\).
By P12, \(a\) restricts to the \(a\)-function of any standard parabolic subgroup.

Let \(R\) be a connected complex reductive group with Lie algebra \(\mathfrak r\) and Weyl group \(W_R\).
Denote by \(\spr_R(\OO,\one)\) or \(\spr_{\mathfrak r}(\OO,\one)\) the \emph{Springer representation} of \(W_R\) corresponding to a nilpotent orbit \(\OO\) with the trivial local system.
We normalize \(\spr_R\) by \(\spr_R(\OO_{\rm reg}(R),\one)=\one\) and \(\spr_R(0,\one)=\sgn\).

For a finite Weyl group \(W\) and \(u\in W\), write \([u]_L\) for the \emph{left cell module}
\[[u]_L=\frac{\operatorname{span}_{\C}\{\underline H_d:d\preceq_L u\}}{\operatorname{span}_{\C}\{\underline H_d:d\preceq_L u,\ d\not\sim_L u\}}.\]
For a two-sided cell \(\mathbf c\) of \(W\), the corresponding \emph{family} consists of all \(E\in\operatorname{Irr}W\) such that
\[\Hom_W(E,[u]_L\otimes\sgn)\ne0\qquad\text{for some }u\in\mathbf c.\]
By Barbasch--Vogan and Lusztig \cite[Theorem~5.25]{Lus84}, this gives a bijection between the two-sided cells of \(W\) and Lusztig's families in \(\operatorname{Irr}W\) (see \cite[\S21.1 and Lemma~21.2]{lusztig2014} for the sign convention).
For each such \(E\), \(a(E)=a(\mathbf c)\) by \cite[Proposition~20.6(c)]{lusztig2014}.
In particular, the cell of the longest element corresponds to \(\sgn\).

Let \(W'\) be a subgroup of \(W\) generated by reflections, and let \(V_{W'}\) be its reflection representation.
For \(E\in\operatorname{Irr}W'\), define its \emph{\(b\)-value} by
\[b(E)=\min\{d\ge0:\Hom_{W'}(E,\operatorname{Sym}^d V_{W'})\ne0\}.\]
Each family in \(\operatorname{Irr}W'\) contains a unique \emph{special representation} \(E\), characterized by \(a(E)=b(E)\) \cite[\S4.14]{Lus84}.
Such an \(E\) occurs with multiplicity one in \(\operatorname{Sym}^{b(E)}V_{W'}\) \cite[\S1.1]{LusUni}.
For any \(E\) satisfying this multiplicity condition, the \emph{\(j\)-induction} \(j_{W'}^W E\) is the unique irreducible constituent \(F\) of \(\Ind_{W'}^W E\) with \(b(F)=b(E)\) \cite{LS}.

\begin{lemma}[{\cite[\S6.5 and \S7]{lusztig1989}}]\label{lem:parahoric-j-cell}
  Let \(R\) be a connected reductive group with root lattice \(Q_R\) and Weyl group \(W_R\).
  Let \(W_K\subseteq Q_R\rtimes W_R\) be a finite standard parabolic subgroup and \(\mathbf c_K\) a two-sided cell of \(W_K\) with special representation \(E\).
  Identify \(W_K\) with \(\operatorname{lin}(W_K)\) via the projection \(\operatorname{lin}\colon Q_R\rtimes W_R\to W_R\).
  Then \(\mathbf c_K\) is contained in a unique two-sided cell \(\mathbf c\) of \(Q_R\rtimes W_R\), and
  \begin{equation}\label{eq:parahoric-springer}
    \spr_R(\OO_{\mathbf c},\one)=j_{\operatorname{lin}(W_K)}^{W_R}E.
  \end{equation}
  In particular, for fixed \(K\), the map \(\mathbf c_K\mapsto\OO_{\mathbf c}\) preserves order.
\end{lemma}
For \(R=\Gdual\), we identify \(Q_R\rtimes W_R\) with \(\widehat W\) via \((\gamma,v)\mapsto t_\gamma v\) (Section~\ref{subsec:integral}).

Let \(P\) be a parabolic subgroup of a connected reductive group \(R\) with Levi factor \(R_0\) and nilradical \(\mathfrak u\).
For a nilpotent \(R_0\)-orbit \(\OO_0\subseteq\mathfrak r_0=\lie R_0\), the \emph{induced orbit} \(\Ind_{R_0}^R\OO_0\) is the unique nilpotent \(R\)-orbit meeting \(\OO_0+\mathfrak u\) in a dense subset.
It is independent of \(P\) \cite[Theorem~2.2]{LS}.
By \cite[Theorem~3.5]{LS},
\begin{equation}\label{eq:springer-ind}
  \spr_R(\Ind_{R_0}^R \OO_0,\one)=j_{W_{R_0}}^{W_R}\spr_{R_0}(\OO_0,\one).
\end{equation}
In particular, the \emph{Richardson orbit} \(\Ind_{R_0}^R\{0\}\) corresponds to \(j_{W_{R_0}}^{W_R}\sgn_{W_{R_0}}\).

\subsection{Point stabilizers and annihilator varieties}\label{subsec:point-orbits}
Let \(R\) be a connected complex reductive group and \(\frakh_R\) a Cartan subalgebra of \(\mathfrak r=\lie R\).
Fix a set of positive roots \(\Phi_R^+\subseteq\Phi_R\) and put \(\rho_R=\frac12\sum_{\beta\in\Phi_R^+}\beta\).
Identify \(\mathfrak r^*\) with \(\mathfrak r\) via a nondegenerate invariant form.
For an \(\mathfrak r\)-module \(M\), denote by \(\AV(M)=\mathcal V(\operatorname{gr}\operatorname{Ann}_{U(\mathfrak r)}M)\) its \emph{annihilator variety}, where \(\operatorname{gr}\) refers to the PBW filtration.

Let \(L_{\mathfrak r}(\lambda)\) be the simple \(\mathfrak r\)-module of highest weight \(\lambda\in\frakh_R^*\).
The \emph{integral root system} and \emph{integral Weyl group} of \(\lambda\) are
\[\Phi_{[\lambda]}=\{\beta\in\Phi_R:\langle\lambda,\beta^\vee\rangle\in\Z\},\qquad W_{[\lambda]}=\langle s_\beta:\beta\in\Phi_{[\lambda]}\rangle.\]
Put \(\Phi_{[\lambda]}^+=\Phi_{[\lambda]}\cap\Phi_R^+\).
Let \(w_\lambda\in W_{[\lambda]}\) be the element of minimal length such that \(w_\lambda^{-1}\lambda\) is antidominant for \(\Phi_{[\lambda]}^+\) \cite[\S3.1, Proposition~4.4 and (4.2)]{BGWX}.

\begin{thm}[{Joseph's formula \cite[Theorem~3.10]{Joseph}}]\label{thm:joseph}
  For \(\lambda\in\frakh_R^*\), let \(E\) be the special representation of \(W_{[\lambda]}\) attached to the two-sided cell of \(w_\lambda\).
  Then for some nilpotent \(R\)-orbit \(\OO\),
  \begin{equation}\label{eq:joseph}
    \AV\bigl(L_{\mathfrak r}(\lambda-\rho_R)\bigr)=\overline{\OO},\qquad \spr_R(\OO,\one)=j_{W_{[\lambda]}}^{W_R} E.
  \end{equation}
\end{thm}

For reductive \(\mathfrak r\), apply the formula to each simple factor.
The central component of the annihilator variety is zero since the centre acts by scalars.
If \(\lambda\) is strictly dominant for \(\Phi_{[\lambda]}^+\), then \(w_\lambda\) is the longest element of \(W_{[\lambda]}\) and \(E=\sgn\).

Take \(R=\Gdual\) and identify its real weight space with \(\R Q^\vee\).
For a root subsystem \(\Psi\subseteq\Phi\), write \(W_\Psi=\langle s_\beta:\beta\in\Psi\rangle\).
For \(u\in\R Q^\vee\), set
\[\Phi_u^{(q)}=\{\beta\in\Phi:\beta(u)\in n_\beta\Z\},\qquad W_u^{(q)}=W_{\Phi_u^{(q)}}.\]
In particular, \(\Phi_u^{(1)}=\{\beta\in\Phi:\beta(u)\in\Z\}\).
By \eqref{eq:cover}, \(\langle u,\widetilde\beta\rangle=\beta(u)/n_\beta\).
The stabilizer \(\widehat W_u=\operatorname{Stab}_{\widehat W}(u)\) is generated by the affine reflections fixing \(u\).
Thus Section~\ref{subsec:integral} gives
\[\widehat W_u=\langle s_{\beta-\beta(u)\delta}:\beta\in\Phi_u^{(q)}\rangle,\qquad \operatorname{lin}(s_{\beta-\beta(u)\delta})=s_\beta.\]
Thus
\begin{equation}\label{eq:vacuum-stabilizer}
  W_{[u]}=W_u^{(q)}=\operatorname{lin}(\widehat W_u).
\end{equation}
Since no nontrivial translation fixes \(u\), \(\operatorname{lin}\) induces an isomorphism \(\widehat W_u\simeq W_u^{(q)}\).
For the parabolic subgroup \(K_u=\operatorname{Stab}_W(u)=\operatorname{Stab}_{W_u^{(q)}}(u)\), put \(\sigma_u=j_{K_u}^{W_u^{(q)}}\sgn_{K_u}\).
Choose \(r\in\widehat W\) and \(K_0\subseteq K\) such that
\begin{equation}\label{eq:stabilizer-pair}
  r\widehat W_u r^{-1}=W_K,\qquad rK_u r^{-1}=W_{K_0}.
\end{equation}
Indeed, the first equality holds for \(ru\in\overline{\mathcal A}\).
Then \(rK_u r^{-1}=\operatorname{Stab}_{W_K}(r(0))\) is parabolic in \(W_K\), hence standard after replacing \(r\) by \(wr\) for some \(w\in W_K\).
We identify \(W_K\) with \(W_u^{(q)}\) via \(s\mapsto\operatorname{lin}(r^{-1}sr)\).

\begin{samepage}
\begin{proposition}\label{prop:point-orbit}
  Let \(u\in\R Q^\vee\) be dominant and choose \(r,K_0,K\) as in \eqref{eq:stabilizer-pair}.
  The family of \(w_{K_0}w_K\) in \(W_K\) contains \(\sigma_u\otimes\sgn_{W_K}\), and
  \[\overline{\OO_{w_{K_0}w_K}}=\AV\bigl(L_{\gdual}(u-\rho_{\Gdual})\bigr).\]
\end{proposition}

\begin{proof}
  We use two choices of simple roots of \(\Phi_u^{(q)}\), one corresponding to the simple reflections of \(W_K\) and the other determined by \(\Phi_u^{(q)}\cap\Phi^+\).
  In both cases \(K_u\) is a standard parabolic subgroup, by \eqref{eq:stabilizer-pair} in the first case and by the dominance of \(u\) in the second.
  For either choice, denote the longest elements of \(K_u\) and \(W_u^{(q)}\) by \(w_{K_u}\) and \(w_{W_u^{(q)}}\), respectively.
  Apply Lemma~\ref{lem:parahoric-j-cell} for the root system \(\Phi_u^{(q)}\) to \(w_{K_u}\) in \(K_u\) and in \(W_u^{(q)}\).
  Comparing the two Springer representations, we see that the special representation attached to \(w_{K_u}\) in \(W_u^{(q)}\) is \(j_{K_u}^{W_u^{(q)}}\sgn_{K_u}=\sigma_u\).
  By \cite[Corollary~21.6]{lusztig2014}, the family of \(w_{K_u}w_{W_u^{(q)}}\) contains \(\sigma_u\otimes\sgn_{W_u^{(q)}}\).
  The first choice gives the first assertion.

  For the second choice, we have
  \[\{w\in W_u^{(q)}:w^{-1}u\text{ is antidominant}\}=K_u w_{W_u^{(q)}},\qquad w_u=w_{K_u}w_{W_u^{(q)}}.\]
  The two sets of simple roots are conjugate under \(W_u^{(q)}\), so they give the same families in \(\operatorname{Irr}W_u^{(q)}\).
  Thus \(w_u\) and \(w_{K_0}w_K\) correspond to the same family, namely that of \(\sigma_u\otimes\sgn_{W_u^{(q)}}\).
  Let \(E\) be its special representation.
  Since \(\operatorname{lin}(W_K)=\operatorname{lin}(r)W_u^{(q)}\operatorname{lin}(r)^{-1}\), both \eqref{eq:joseph} and Lemma~\ref{lem:parahoric-j-cell} give the Springer representation \(j_{W_u^{(q)}}^W E\).
  The assertion follows by injectivity of the Springer correspondence.
\end{proof}
\end{samepage}

\subsection{Covering duality and adjunction}\label{subsec:covering}
Denote by \(d_R^{(a)}\) the \emph{covering Barbasch--Vogan duality} map of degree \(a\) with target \(R\).
We write \(d_R\) if \(a\) is understood.
For simple \(R\), we take the simply connected root datum and normalize the long roots to have squared length \(2\).
Put \(d_\gamma=2/(\gamma,\gamma)_R\) for each root \(\gamma\) of \(R\).

Let \(h_{\OO^\vee}\) be the dominant Dynkin element of a nilpotent \(\Gdual\)-orbit \(\OO^\vee\).
In our notation, \cite[Definition~2.1 and (2.1)]{GLLS} give
\begin{equation}\label{eq:coverdefinition}
  \overline{d_G^{(q)}(\OO^\vee)}=\AV\bigl(L_{\g}(h_{\OO^\vee}^{(q)}/2-\rho)\bigr),\qquad
  \left\langle h_{\OO^\vee}^{(q)}/2,\alpha^\vee\right\rangle=\frac{\widetilde\alpha^\vee(h_{\OO^\vee})}{2n_\alpha}\quad(\alpha\text{ simple}).
\end{equation}
Thus, for a fixed root system, \(d_G\) depends only on the integers \(n_\alpha\).

\begin{lemma}[{\cite[Theorem~1.1]{GLLS}}]\label{lem:cover-properties}\leavevmode
  \begin{enumerate}
    \item The map \(d_G\) is order-reversing, i.e., \(\OO_1\le\OO_2\) implies \(d_G(\OO_2)\le d_G(\OO_1)\).
    \item For corresponding Levi subgroups \(L,L^\vee\) with the induced covers and any nilpotent \(L^\vee\)-orbit \(\OO_L^\vee\subseteq\lfr^\vee\), we have
    \begin{equation}\label{eq:ind-cover}
       d_G(\Gdual\cdot\OO_L^\vee)=\Ind_L^G d_L(\OO_L^\vee).
      \end{equation}
       In particular, for a maximal torus \(T\), we have \(d_G(0)=\Ind_T^G(0)=\OO_{\rm reg}(G)\).
  \end{enumerate}

\end{lemma}

We now prove the following \emph{adjunction}.
For type \(A\), see also \cite[p.~26, after Corollary~3.10]{GW} for the inequality \(\OO\le d_Gd_{\Gdual}(\OO)\).

\begin{theorem}\label{thm:gw-bidual}
  Let \(\Gdual\) be the dual group of the degree-\(q\) cover of Section~\ref{subsec:integral}, with \(q\in\Z_{>0}\).
  For any nilpotent \(G\)-orbit \(\OO\) and nilpotent \(\Gdual\)-orbit \(\OO^\vee\), we have
  \begin{equation}\label{eq:cover-adjunction}
    \OO\le d_G(\OO^\vee)\quad\Longleftrightarrow\quad \OO^\vee\le d_{\Gdual}(\OO).
  \end{equation}
  In particular, \(\OO\le d_G d_{\Gdual}(\OO)\).
\end{theorem}

\begin{proof}
  By \eqref{eq:periods}, we may interchange \(G\) and \(\Gdual\) without changing \(q\).
  It suffices to prove \(\OO\le d_Gd_{\Gdual}(\OO)\) for all \(\OO\).
  Indeed, by Lemma~\ref{lem:cover-properties}\textup{(i)},
  \[\OO^\vee\le d_{\Gdual}(\OO)\quad\Longrightarrow\quad \OO\le d_Gd_{\Gdual}(\OO)\le d_G(\OO^\vee),\]
  and the converse follows by symmetry.

  Suppose \(G\) is of classical type.
  Let \(\lambda,\mu\) be the partitions of \(\OO,\OO^\vee\), respectively.
  We use the dominance order \cite{GerA,GerClassical,Hesselink} and treat the two labels of a very even partition separately.
  Put \(S_i(\lambda)=\sum_{a=1}^i\lambda_a\) for \(i\ge0\), with missing parts equal to zero.
  Let \(M,z\) be as follows.
  \[
    \begin{array}{cccc}
      \text{types of }G,\Gdual & q & M & z\\ \hline
      A_n,A_n & \text{arbitrary} & n+1 & q\\
      D_n,D_n & \text{arbitrary} & 2n & q\\
      B_n,C_n\ \text{or}\ C_n,B_n & \text{odd} & 2n+1 & q\\
      B_n,B_n & \text{even} & 2n+1 & q\\
      C_n,C_n & \text{even} & 2n+\indic{q/2\text{ odd}} & q/2
    \end{array}
  \]

  For each part \(\mu_b=az+c\), \(0\le c<z\), take the partition \((z^a,c)\), omitting zero parts.
  Let \(F_z(\mu)\) be the sum of these partitions, taken row by row.
  Then
  \[S_i(F_z(\mu))=\sum_b\min\{iz,\mu_b\}=\min_{j\ge0}\{|\mu|-S_j(\mu)+zij\},\]
  where the minimum is attained at \(j=\#\{b:\mu_b>iz\}\).

  By \cite[(3.1)--(3.4) and Theorem~3.24(i)]{GLLS}, to obtain the partition of \(d_G(\OO^\vee)\) from \(F_z(\mu)\),
  we add \(M-|\mu|\) to the first part, subtract \(M-|\lambda|\) from the last part and take the corresponding collapse.
  In types \(B,D\), the quadratic form in \cite[\S\S3.1.2 and 3.1.4]{GLLS} takes the value \(2d_\beta\) on \(\beta^\vee\), so we use degree \(2q\) there, as \(2q/\gcd(2q,2d_\beta)=n_\beta\).
  Since \(\lambda\) is of the required type, we may compare it with the partition before collapse \cite[Lemma~6.3.3 and the discussion following it]{CM}.
  Thus, at the level of partitions,
  \[
    \begin{aligned}
      \OO\le d_G(\OO^\vee)
      &\iff S_i(\lambda)\le\min\{|\lambda|,S_i(F_z(\mu))+M-|\mu|\} &&(i\ge1)\\
      &\iff S_i(\lambda)\le\min_{j\ge0}\{M-S_j(\mu)+zij\} &&(i\ge1)\\
      &\iff S_i(\lambda)+S_j(\mu)\le M+zij &&(i,j\ge1),
    \end{aligned}
  \]
  where we used \(S_i(\lambda)\le|\lambda|\le M\).
  The last condition is symmetric in \(\lambda\) and \(\mu\).

  In type \(D_n\), suppose that the partition of \(d_G(\OO^\vee)\) is very even.
  It equals \(F_q(\mu)\), since a nontrivial \(D\)-collapse produces an odd part \cite[Lemma~6.3.8]{CM}.
  The rows of \(F_q(\mu)\) are equal in consecutive pairs.
  Since each summand is weakly decreasing, the same holds for each summand.
  Thus \(2q\mid\mu_b\) for all \(b\), and \(\mu\) is also very even.
  Writing \(\mu=q\nu\), we have
  \[F_q(\mu)=q\nu^\top,\qquad F_q(F_q(\mu))=\mu.\]
  Hence equality of very even partitions on either side of \eqref{eq:cover-adjunction} implies equality on the other.
  By \cite[(3.5)]{GLLS}, both maps preserve the two labels for \(n/2\) even and interchange them for \(n/2\) odd.
  This proves \eqref{eq:cover-adjunction} in the classical case.

  If \(G\) is exceptional, \(G\) and \(\Gdual\) have the same type.
  We identify their nilpotent orbits by the Bala--Carter labels.
  For \(q\ge30\), both maps send every orbit to the regular orbit \cite[Appendix~A]{GLLS}.
  For \(1\le q<30\), a direct check using \cite[Appendix~A]{GLLS} and Spaltenstein's closure diagrams \cite{Spalt} gives
  \(d_Gd_{\Gdual}(\OO')=\OO'\) for every maximal element \(\OO'\) of a fibre of \(d_{\Gdual}\).
  Since \(d_{\Gdual}\) reverses order, maximality can be checked on adjacent vertices.
  For any \(\OO\), choose such an \(\OO'\) with \(\OO\le\OO'\) and \(d_{\Gdual}(\OO')=d_{\Gdual}(\OO)\).
  Then
  \[\OO\le\OO'=d_Gd_{\Gdual}(\OO')=d_Gd_{\Gdual}(\OO).\qedhere\]
\end{proof}

\subsection{The regular orbit and the vacuum cell}\label{subsec:regular}
For simple \(R\), let \(R^\vee\) be the dual group of the degree-\(a\) cover of \(R\), \(a\in\Z_{>0}\), and set
\(\OO_a(R)=d_R^{(a)}(\OO_{\rm reg}(R^\vee))\).
Since the Dynkin labels of \(\OO_{\rm reg}(R^\vee)\) are all \(2\), \eqref{eq:coverdefinition} gives
\begin{equation}\label{eq:denom}
  \overline{\OO_a(R)}=\AV\bigl(L_{\mathfrak r}(\lambda-\rho_R)\bigr),\qquad \langle\lambda,\gamma^\vee\rangle=\frac{\gcd(a,d_\gamma)}{a}\quad(\gamma\text{ simple}).
\end{equation}

Let \(m=r^\vee p/\gcd(q,r^\vee)\) be the numerator of \(r^\vee(k+h^\vee)\) in lowest terms.
Then \(m/\gcd(m,r^\vee)=p\), and by \eqref{eq:periods},
\begin{equation}\label{eq:vacuum-parameter}
  \frac{\gcd(m,d_{\widetilde\beta^\vee})}{m}=\frac{\gcd(q,d_\beta)}{p d_\beta}\qquad(\beta\in\Phi).
\end{equation}

\begin{proposition}\label{prop:vacuum-cell}
  For the vacuum label \(x\) of Section~\ref{subsec:block}, we have
  \begin{equation}\label{eq:vac-cell}
    x\sim_L w_I,\qquad \OO_x=\OO_{\mathbf c_0}=\OO_m(\Gdual).
  \end{equation}
  Moreover,
  \[\overline{\OO_{\mathbf c_0}}=\AV\bigl(L_{\gdual}(q\rho/p-\rho_{\Gdual})\bigr)=\{y\in\gdual:\pi_{q\theta^\vee}(y)^{2p}=0\}.\]
\end{proposition}

\begin{proof}
  Put \(u=q\rho/p\).
  Since \(x\Lambda=k\Lambda_0+\widehat\rho\) and \(u\) is strictly dominant, \eqref{eq:finite-part-action} gives
  \(\widehat W_u=xW_Ix^{-1}\) and \(K_u=\{1\}\).
  For each simple root \(\alpha\), \(\langle\rho,\alpha^\vee\rangle=1\) and \eqref{eq:vacuum-parameter} give
  \[\langle u,\widetilde\alpha\rangle=\frac{q}{p n_\alpha d_\alpha}=\frac{\gcd(m,d_{\widetilde\alpha^\vee})}{m}.\]
  Hence by Proposition~\ref{prop:point-orbit} with \(r=x^{-1},\,K=I,\,K_0=\varnothing\) and \eqref{eq:denom},
  \[\overline{\OO_{w_I}}=\AV\bigl(L_{\gdual}(u-\rho_{\Gdual})\bigr)=\overline{\OO_m(\Gdual)}.\]

  For \(m\ge2\), \(x\sim_L w_I\) by \cite[\S2.3 and Proposition~4.7]{JSW}, since \(p\) in \cite[(2.1)]{JSW} is our \(m\).
  If \(m=1\), then \(u=\rho_{\Gdual}\), so \(\OO_{w_I}=\{0\}\).
  As \(x\) is longest in \(xW_I\), we have \(x\preceq_L w_I\).
  Thus \(\OO_x\le\OO_{w_I}=\{0\}\) by Theorem~\ref{thm:cell-orbit}.
  Hence \(x\sim_{LR}w_I\), and \(a(x)=a(w_I)\) gives \(x\sim_L w_I\) by P9.
  For arbitrary \(m\), the above pairings give
  \[
    u=\begin{cases}
      \rho_{\Gdual}/m,&\gcd(m,r^\vee)=1,\\
      \rho_{\Gdual}^\vee/m,&\gcd(m,r^\vee)>1,
    \end{cases}
  \]
  where we identify \(\rho_{\Gdual}^\vee\), the half-sum of the positive coroots, with a weight via the normalized form on \(\gdual\).
  By \eqref{eq:cover} and \eqref{eq:periods}, \(\widetilde\theta^\vee=q\theta^\vee\) is the highest root of \(q\Phi\) in the first case and the highest short root of \(q\Phi^\vee\) in the second.
  Now \eqref{eq:source} follows from \cite[(1) and Theorem~1.1]{AvEM} with parameter \(m\).
\end{proof}

\subsection{The cell attached to a nilpotent orbit}\label{subsec:dynkin-cell}
Let \(f\in\NN(\g)\).
Up to conjugacy, fix an \(\mathfrak{sl}_2\)-triple \((e,h_f,f)\) with \(h_f\) dominant and put \(x_f=h_f/2\).
For \(f=0\), take the zero triple.
In the notation of Section~\ref{subsec:point-orbits}, put
\[K_f=K_{x_f},\quad \sigma_f=\sigma_{x_f},\quad \Phi_f^{(a)}=\Phi_{x_f}^{(a)},\quad W_f^{(a)}=W_{x_f}^{(a)}\quad(a=1,q).\]
Set \(\Phi_0=\{\beta\in\Phi:\beta(x_f)=0\}\) and \(\Phi_0^+=\Phi_0\cap\Phi^+\).
Then
\[\Phi_0\subseteq\Phi_f^{(q)}\subseteq\Phi_f^{(1)},\qquad K_f=W_{\Phi_0}\subseteq W_f^{(q)}\subseteq W_f^{(1)}.\]

For \(u=x_f\), choose \(r\in\widehat W\) such that
\begin{equation}\label{eq:dynkin-perturbation}
  (1-\epsilon)x_f+\epsilon^2\rho^\vee\in r^{-1}\mathcal A\qquad(0<\epsilon\ll1).
\end{equation}
Then \(rx_f\in\overline{\mathcal A}\).
Put \(W_f=r\widehat W_{x_f}r^{-1}\) and \(W_f^0=rW_{\Phi_0}r^{-1}\).
Thus \(W_f\) is a finite standard parabolic subgroup of \(\widehat W\).
The map \(s\mapsto\operatorname{lin}(r^{-1}sr)\) identifies \((W_f,W_f^0)\) with \((W_f^{(q)},W_{\Phi_0})\).
Evaluating \(\beta-\beta(x_f)\delta\) at the point in \eqref{eq:dynkin-perturbation} gives \(-\epsilon\beta(x_f)+\epsilon^2\beta(\rho^\vee)\).
Under the above identification, the positive roots of \(W_f\) correspond to
\[\Phi_0^+\cup\{\beta\in\Phi_f^{(q)}:\beta(x_f)<0\}.\]
Thus \(-x_f\) is dominant with stabilizer \(W_{\Phi_0}\), so \(W_f^0\) is standard in \(W_f\).
Let \(w_f,w_f^0\) be the longest elements of \(W_f,W_f^0\), respectively, and put \(z_f=w_f^0w_f\).

\begin{lemma}\label{lem:grading-orbit}
  The family of \(z_f\) in \(W_f\) contains \(\sigma_f\otimes\sgn_{W_f}\), and \(\OO_{z_f}=d_{\Gdual}(G\cdot f)\).
\end{lemma}

\begin{proof}
  Apply Proposition~\ref{prop:point-orbit} with \(u=x_f\) and \(r\) as in \eqref{eq:dynkin-perturbation} to obtain the first assertion.
  Since \(\langle x_f,\widetilde\alpha\rangle=\alpha(h_f)/(2n_\alpha)\) for each simple root \(\alpha\), \eqref{eq:periods} and \eqref{eq:coverdefinition} give
  \[\overline{\OO_{z_f}}=\AV\bigl(L_{\gdual}(x_f-\rho_{\Gdual})\bigr)=\overline{d_{\Gdual}(G\cdot f)}.\qedhere\]
\end{proof}

\section{Fibres of the Jordan class closure}\label{sec:intersect}
Fix a semisimple element \(s\in\g\). Put \(L_s=G^s\) and \(\lfr_s=\g^s\).
The elements of \(\g\) with semisimple part \(s\) form \(s+\NN(\lfr_s)\).
For a \(G\)-stable subset \(Z\subseteq\g\), define its \emph{fibre} over \(s\) by
\begin{equation}\label{eq:fibredef}
  Z(s)=\{f\in\NN(\lfr_s):s+f\in Z\}.
\end{equation}
If \(Z\) is closed, then \(Z(s)\ne\varnothing\) exactly when \(s\in Z\), since \(0\in\overline{L_s\cdot f}\) for every \(f\in\NN(\lfr_s)\).

For the pair \((\lfr,\OO)\) in Theorem~\ref{thm:main}, let \(Y=\overline{J(\lfr,\OO)}\).
We compute the fibres of \(Y\).
We show that \(Y(s)\) is nonempty if and only if \(\OO_{\mathbf c_0}\) meets \(\lfr_s^\vee\).
In this case, the intersection is a single \(L_s^\vee\)-orbit and
\[Y(s)=\overline{d_{L_s}\bigl(\OO_{\mathbf c_0}\cap\lfr_s^\vee\bigr)}.\]
In particular, taking \(s=0\) gives
\[Y\cap\NN(\g)=\overline{d_G(\OO_{\mathbf c_0})}.\]
The key step is to show that, when nonempty, \(\OO_{\mathbf c_0}\cap\lfr_s^\vee\) is the vacuum orbit for the Levi subalgebra at the induced levels.
The fibre formula then follows from the closure formula for Jordan classes and the compatibility of covering duality with induction in \eqref{eq:ind-cover}.

\subsection{Compatibility with Levi subgroups}\label{sec:levels}
For a Levi subgroup \(L\subseteq G\), write \(\lfr=\lie L=\zf\oplus\bigoplus_i\lfr_i\), where \(\zf=\zf(\lfr)\) and the \(\lfr_i\) are the simple ideals of \([\lfr,\lfr]\).
Let \(L_i\) and \(L_i^\vee\) be the corresponding simple factors of the derived groups of \(L\) and \(L^\vee\), up to central isogeny.

Let \(\kappa\) and \(\kappa_i\) be the normalized invariant forms on \(\g\) and \(\lfr_i\), respectively.
Let \(h_i^\vee\) be the dual Coxeter number of \(\lfr_i\).
Define the level \(k_i\) on \(\lfr_i\) by
\[(k_i+h_i^\vee)\kappa_i=(k+h^\vee)\kappa|_{\lfr_i}.\]
Write \(\kappa|_{\lfr_i}=d_i\kappa_i\).
Since long roots have squared length \(2\) in both normalizations, \(d_i=r^\vee\) if all roots of \(\lfr_i\) are short in \(\g\), and \(d_i=1\) otherwise.
Thus
\begin{equation}\label{eq:levels}
  k_i+h_i^\vee=d_i\frac pq=\frac{p_i}{q_i},\qquad \gcd(p_i,q_i)=1,\qquad q_i=\frac{q}{\gcd(q,d_i)}.
\end{equation}


We choose standard representatives for the corresponding Levi subgroups.

\begin{lemma}\label{lem:levi-compatibility}
  For \(\beta\in\Phi(L_i)\), put \(d_{\beta,i}=\kappa_i(\beta^\vee,\beta^\vee)/2\).
  Then
  \[\frac pq d_\beta=\frac{p_i}{q_i}d_{\beta,i},\qquad n_\beta=\frac{q}{\gcd(q,d_\beta)}=\frac{q_i}{\gcd(q_i,d_{\beta,i})}.\]
  In particular, the degree-\(q\) root correspondence \eqref{eq:cover} restricts to the degree-\(q_i\) root correspondence~\(\Phi(L_i)\longleftrightarrow\Phi(L_i^\vee)\).
\end{lemma}

\begin{proof}
  The first equality follows from \eqref{eq:levels} and \(d_\beta=d_i d_{\beta,i}\).
  The second follows by comparing the denominators in lowest terms.
  Both correspondences send \(\beta\) to \(n_\beta\beta^\vee\) with coroot \(\beta/n_\beta\).
  Conversely, by \eqref{eq:periods} for \(G\) and \(L_i\), both constructions send \(\widetilde\beta^\vee\) back to \(n_\beta\widetilde\beta=\beta\).
\end{proof}

The \emph{vacuum orbit} \(\OO_{\mathbf c_0}^L\) in \(\lfr^\vee\) is the product of the orbits attached to the vacuum cells of the \(\lfr_i\) at levels \(k_i\).
For a torus, this is the zero orbit.

\begin{proposition}\label{prop:levi-compatibility}
  Under the product decompositions of nilpotent orbits, we have
  \[d_L=\prod_i d_{L_i}^{(q_i)},\qquad d_{L^\vee}=\prod_i d_{L_i^\vee}^{(q_i)}.\]
\end{proposition}

\begin{proof}
  Pull back the induced covers to the product of the connected centre and the simply connected simple factors.
  The summands are orthogonal, so the duality maps act on each factor separately \cite[\S2.1, after Definition~2.1]{GLLS}.
  By Lemma~\ref{lem:levi-compatibility}, the integers in \eqref{eq:coverdefinition} agree in both directions with those for the normalized degree-\(q_i\) covers.
\end{proof}

\begin{samepage}
\begin{corollary}\label{cor:levi-duality}
  Let \(L\) and \(L^\vee\) be corresponding Levi subgroups.
  \begin{enumerate}
    \item For nilpotent orbits \(\OO\) of \(L\) and \(\OO^\vee\) of \(L^\vee\),
      \[\OO\le d_L(\OO^\vee)\quad\Longleftrightarrow\quad \OO^\vee\le d_{L^\vee}(\OO).\]
    \item For corresponding Levi subgroups \(M\subseteq L\) and \(M^\vee\subseteq L^\vee\) and any nilpotent \(M^\vee\)-orbit \(\OO_M^\vee\), we have
      \[d_L(L^\vee\cdot\OO_M^\vee)=\Ind_M^L d_M(\OO_M^\vee).\]
  \end{enumerate}
\end{corollary}
\end{samepage}

\begin{proof}
  The closure order is the product order.
  Thus \textup{(i)} follows from Proposition~\ref{prop:levi-compatibility} and Theorem~\ref{thm:gw-bidual} applied to each simple factor.
  For \textup{(ii)}, apply \eqref{eq:ind-cover} to each simple factor.
  Induction commutes with products. Restricting the quadratic form to \(M\) through \(L\) gives the same integers \(n_\beta\) as restricting it directly from \(G\).
\end{proof}

\subsection{Intersection with a dual Levi}
\begin{lemma}\label{lem:levi-boundary}
  Let \(R_0\) be a Levi subgroup of a connected complex reductive group \(R\), with Lie algebras \(\mathfrak r_0\) and \(\mathfrak r\), respectively.
  For every nilpotent \(R_0\)-orbit \(\OO_0\subseteq\mathfrak r_0\), we have
  \[(R\cdot\OO_0)\cap\overline{\OO_0}=\OO_0.\]
\end{lemma}

\begin{proof}
  Since \(R_0\) is reductive, we can choose an \(R_0\)-stable complement \(V\) of \(\mathfrak r_0\) in \(\mathfrak r\).
  For \(e\in\mathfrak r_0\), we have
  \[\dim(R\cdot e)=\dim(R_0\cdot e)+\rank\bigl((\ad e)|_V\bigr).\]
  As we pass from \(\OO_0\) to a boundary orbit, the first term strictly decreases. By lower semicontinuity, the second cannot increase.
  Thus every boundary orbit lies in an \(R\)-orbit of strictly smaller dimension than \(R\cdot\OO_0\).
\end{proof}

\begin{theorem}\label{thm:intersection}
  For every Levi subgroup \(L\subseteq G\) with Lie algebra \(\lfr\),
  \begin{align}
    \overline{\OO_{\mathbf c_0}}\cap\lfr^\vee&=\overline{\OO_{\mathbf c_0}^L},\label{eq:closed}\\
    \OO_{\mathbf c_0}\cap\lfr^\vee&=
    \begin{cases}
      \OO_{\mathbf c_0}^L & \text{if }\Gdual\cdot\OO_{\mathbf c_0}^L=\OO_{\mathbf c_0},\\
      \varnothing & \text{otherwise}.
    \end{cases}\label{eq:open}
  \end{align}
  In particular, every nonempty intersection with the orbit itself is a single \(L^\vee\)-orbit.
\end{theorem}

\begin{proof}
  We may assume that \(L\) is standard.
  For a torus, both sides of \eqref{eq:closed} are \(\{0\}\).
  In general, we use the two descriptions in Proposition~\ref{prop:vacuum-cell}, one for each inclusion.

  Let \(e=(e_i)_i\in\NN(\lfr^\vee)\).
  Choose an \(\mathfrak{sl}_2\)-triple \((e,h,f)\) in \(\lfr^\vee\), using the zero triple on each zero component. Conjugate the triple by \(L^\vee\) so that \(h=(h_i)_i\) lies in the fixed Cartan subalgebra.
  By \eqref{eq:source} and \(\mathfrak{sl}_2\)-theory, \(e\in\overline{\OO_{\mathbf c_0}}\) if and only if the largest eigenvalue of \(\pi_{q\theta^\vee}(h)\) is less than \(2p\).
  Since the \(W\)-orbit of \(h\) meets the closed dominant chamber, this eigenvalue is \(q\max_{w\in W}(w\theta^\vee)(h)\).
  Every root of \(G\) is a weight of its adjoint representation. Thus \(\beta^\vee/d_\beta=\beta\) lies in the convex hull of \(W\theta=W\theta^\vee\) for every \(\beta\in\Phi\). Hence
  \[e\in\overline{\OO_{\mathbf c_0}}\quad\Longleftrightarrow\quad |\beta^\vee(h)|<2\frac pq d_\beta\quad\text{for all }\beta\in\Phi.\]
  For \(\beta\in\Phi(L_i)\), we have \(\beta^\vee(h)=\beta^\vee(h_i)\).
  By Lemma~\ref{lem:levi-compatibility}, the inequalities for these roots give the same criterion for \(e_i\) at level \(k_i\).
  Hence \(\overline{\OO_{\mathbf c_0}}\cap\lfr^\vee \subseteq\overline{\OO_{\mathbf c_0}^L}\).

  For the reverse inclusion, let \(v\) be a highest weight vector of \(M=L_{\gdual}(q\rho/p-\rho_{\Gdual})\). Let \(N\) be the simple quotient of \(M_0=U(\lfr^\vee)v\).
  For each simple root \(\beta\) of \(L_i\), Lemma~\ref{lem:levi-compatibility} gives
  \[\left\langle\frac qp\rho,\widetilde\beta\right\rangle=\frac{q}{p n_\beta d_\beta}=\frac{q_i}{p_i n_\beta d_{\beta,i}}=\left\langle\frac{q_i}{p_i}\rho_i,\widetilde\beta\right\rangle,\]
  where \(\rho_i\) is the half-sum of the positive roots of \(L_i\).
  The weight \(\rho_{\Gdual}\) restricts to \(\rho_{L_i^\vee}\) on each simple factor, and the centre acts by scalars. Thus Proposition~\ref{prop:vacuum-cell} gives
  \[\AV(M)=\overline{\OO_{\mathbf c_0}},\qquad \AV(N)=\overline{\OO_{\mathbf c_0}^L}.\]

  Let \(\operatorname{pr}\colon U(\gdual)\to U(\lfr^\vee)\) be the PBW projection for the standard parabolic decomposition \(\gdual=\mathfrak u^-\oplus\lfr^\vee\oplus\mathfrak u\).
  For \(z\in\zf(\lfr^\vee)\) with \(\gamma(z)>0\) for every root of \(\mathfrak u\), the top \(z\)-eigenspace is \(M_0\).
  Since \(\mathfrak u\) annihilates \(M_0\) and \(\mathfrak u^-\) lowers the eigenvalue, the top component of \(av'\) is \(\operatorname{pr}(a)v'\) for \(v'\in M_0\) and \(a\in U(\gdual)\).
  Thus
  \[\operatorname{pr}(\operatorname{Ann} M)\subseteq\operatorname{Ann} M_0\subseteq\operatorname{Ann} N.\]
  The projection preserves the PBW filtration. On the associated graded algebras, it is the restriction to \((\lfr^\vee)^*\).
  Taking zero sets and using the restricted invariant form on \(\lfr^\vee\) gives \(\AV(N)\subseteq\AV(M)\cap\lfr^\vee\), proving \eqref{eq:closed}.

  Suppose \(e\in\OO_{\mathbf c_0}\cap\lfr^\vee\).
  By \eqref{eq:closed}, \(e\in\overline{\OO_{\mathbf c_0}^L}\) and
  \[\OO_{\mathbf c_0}\le\Gdual\cdot\OO_{\mathbf c_0}^L\le\OO_{\mathbf c_0}.\]
  Hence \(\Gdual\cdot\OO_{\mathbf c_0}^L=\OO_{\mathbf c_0}\), and Lemma~\ref{lem:levi-boundary} gives \(e\in\OO_{\mathbf c_0}^L\).
  Conversely, if \(\Gdual\cdot\OO_{\mathbf c_0}^L=\OO_{\mathbf c_0}\), then \(\OO_{\mathbf c_0}^L\subseteq\OO_{\mathbf c_0}\cap\lfr^\vee\).
  This proves \eqref{eq:open}.
\end{proof}

\subsection{The fibre formula}\label{sec:fibres}
\begin{lemma}\label{lem:jordan}
  Let \(L\subseteq G\) be a Levi subgroup with Lie algebra \(\lfr\).
  For a nilpotent \(L\)-orbit \(\OO\subseteq\NN(\lfr)\), put \(Y=\overline{J(\lfr,\OO)}\).
  For semisimple \(s\in\g\), conjugate \((L,\OO)\) and \(s\) separately so that \(L\) and \(L_s\) contain the fixed maximal torus.
  Then
  \begin{equation}\label{eq:jordan-fibre}
    Y(s)=\bigcup_{\substack{w\in W\\{}^w L\subseteq L_s}}\overline{\Ind_{{}^w L}^{L_s}({}^w\OO)} .
  \end{equation}
  In particular, \(Y_{\rm ss}=G\cdot\zf(\lfr)\) and \(Y(0)=\overline{\Ind_L^G\OO}\).
\end{lemma}

\begin{proof}
  We use Borho's closure formula \cite[\S2.6, Case~2 of the proof, and \S3.1, Satz~(b)]{Borho}.
  The semisimple parts in \(\zf(\lfr)\) conjugate to \(s\) are precisely the \(w^{-1}s\) with \({}^w L\subseteq L_s\).
  Indeed, this inclusion is equivalent to \(w^{-1}s\in\zf(\lfr)\).
  For a representative \(\dot w\) of \(w\), the elements sending \(w^{-1}s\) to \(s\) form the coset \(L_s\dot w\). Thus this term contributes \(\overline{\Ind_{{}^w L}^{L_s}({}^w\OO)}\) to the fibre.
  This proves \eqref{eq:jordan-fibre}.
  Each closure contains zero, so \(Y_{\rm ss}=G\cdot\zf(\lfr)\).
  At \(s=0\), all the induced orbits coincide.
\end{proof}

We now return to the Bala--Carter datum in Theorem~\ref{thm:main}.
Recall that a nilpotent element is \emph{distinguished} if every torus in its centralizer is central in the ambient group.
Since \(\OO_L^\circ\subseteq\OO_{\mathbf c_0}\cap\lfr^\vee\), \eqref{eq:open} gives \(\OO_L^\circ=\OO_{\mathbf c_0}^L\).
Thus
\begin{equation}\label{eq:candidate}
  Y=\overline{J(\lfr,d_L(\OO_{\mathbf c_0}^L))}.
\end{equation}

For a Jordan decomposition \(s+f\), we may assume \(s\in\frakh\).
The possible images of \(s\) form a single \(W\)-orbit.
For fixed \(s\), the images of \(f\) are \(L_s\)-conjugate.
The Weyl group transports Levi root systems and their duals. It preserves \(n_\alpha\) and the weighted Dynkin labels and thus intertwines the covering duality maps.
Since \(\OO_{\mathbf c_0}\) is \(\Gdual\)-stable, the condition in \eqref{eq:main-point} does not depend on these choices.

\begin{theorem}\label{thm:target}
  Let \(s\in\g\) be semisimple.
  Then
  \begin{equation}\label{eq:fibre}
    Y(s)=
    \begin{cases}
      \overline{d_{L_s}(\OO_{\mathbf c_0}^{L_s})} &\text{if } \Gdual\cdot \OO_{\mathbf c_0}^{L_s}=\OO_{\mathbf c_0},\\
      \varnothing &\text{otherwise}.
    \end{cases}
  \end{equation}
  For every Jordan decomposition \(s+f\), we have
  \begin{equation}\label{eq:incidence}
    s+f\in Y\quad\Longleftrightarrow\quad \OO_{\mathbf c_0}\cap\overline{d_{L_s^\vee}(L_s\cdot f)}\ne\varnothing.
  \end{equation}
  The closure on the right is taken in \(\lfr_s^\vee\).
\end{theorem}

\begin{proof}
  As in Lemma~\ref{lem:jordan}, take \(L\) and \(L_s\) to contain the fixed maximal torus.
  For each \(w\in W\) with \({}^w L\subseteq L_s\), the corresponding term of \eqref{eq:jordan-fibre} is
  \[\overline{\Ind_{{}^w L}^{L_s}({}^w d_L(\OO_{\mathbf c_0}^L))}=\overline{d_{L_s}(L_s^\vee\cdot{}^w\OO_{\mathbf c_0}^L)}.\]
  Here we use Corollary~\ref{cor:levi-duality}\textup{(ii)} for \({}^w L\subseteq L_s\) and the fact that conjugation transports the weighted Dynkin diagrams.
  Each orbit \(L_s^\vee\cdot{}^w\OO_{\mathbf c_0}^L\) lies in \(\OO_{\mathbf c_0}\cap\lfr_s^\vee\), because \(\Gdual\cdot\OO_{\mathbf c_0}^L=\OO_{\mathbf c_0}\).

  Conversely, let \(e\in\OO_{\mathbf c_0}\cap\lfr_s^\vee\).
  Extend \(Z(L_s^\vee)^\circ\), which centralizes \(e\), to a maximal torus \(T_e\) of \(Z_\Gdual(e)^\circ\).
  By the Bala--Carter theorem \cite{BalaCarter} (see \cite[Theorem~8.1.1, its proof and \S8.2]{CM}), \(Z_\Gdual(T_e)\) is a Bala--Carter Levi for \(e\), and
  \[Z_\Gdual(T_e)\subseteq Z_\Gdual(Z(L_s^\vee)^\circ)=L_s^\vee.\]
  After conjugating \(e\) and this Levi by \(L_s^\vee\), we may assume the Levi contains the fixed maximal torus of \(\Gdual\).
  By conjugacy of Bala--Carter data and of maximal tori in the Levi, some \(w\in W\) sends \((L^\vee,\OO_{\mathbf c_0}^L)\) to this Levi and its distinguished orbit.
  Hence \({}^wL\subseteq L_s\) and \(e\in L_s^\vee\cdot{}^w\OO_{\mathbf c_0}^L\).

  Thus the union in \eqref{eq:jordan-fibre} is empty if and only if \(\OO_{\mathbf c_0}\cap\lfr_s^\vee\) is empty.
  In that case, both sides of \eqref{eq:incidence} are false.
  Otherwise, \eqref{eq:open} identifies this intersection with the single orbit \(\OO_{\mathbf c_0}^{L_s}\), so all terms in the union coincide.
  This proves \eqref{eq:fibre}.

  In the nonempty case, Corollary~\ref{cor:levi-duality}\textup{(i)} applied to \(L_s\) gives
  \[L_s\cdot f\le d_{L_s}(\OO_{\mathbf c_0}^{L_s})\quad\Longleftrightarrow\quad \OO_{\mathbf c_0}^{L_s}\le d_{L_s^\vee}(L_s\cdot f).\]
  By \eqref{eq:fibre}, the left side means that \(f\in Y(s)\).
  Since \(\OO_{\mathbf c_0}\cap\lfr_s^\vee=\OO_{\mathbf c_0}^{L_s}\), the right side is exactly the intersection condition in \eqref{eq:incidence}.
\end{proof}

\section{Fibres of the associated variety via Levi quotients}\label{sec:wakimoto}
We now fix the semisimple part \(s\) and study the fibre of \(X_{L_k(\g)}\) over \(s\).
The parabolic Wakimoto homomorphism reduces the problem to computing a nilpotent locus in \([\lfr_s,\lfr_s]\).

\subsection{The parabolic Wakimoto homomorphism}\label{subsec:levi-quotient}
Fix a standard Levi subgroup \(L\subseteq G\) with Lie algebra \(\lfr\) and let \(s\in\zf(\lfr)^{\mathrm{reg}}\), so that \(L_s=L\).
Let \(P=L\ltimes U\) be the standard parabolic subgroup with Levi factor \(L\), and let \(P^-\) be its opposite.
Let \(\mathfrak u\) and \(\mathfrak u^-\) be their respective nilradicals.
Identify \(U\) with the big cell in \(P^-\backslash G\).

Write \(\lfr=\zf\oplus\bigoplus_i\lfr_i\) as in Section~\ref{sec:levels} and set
\[V_L=\bigotimes_i V^{k_i}(\lfr_i),\qquad \mathcal F_L=\mathcal D^{\rm ch}(U)\otimes\operatorname{Heis}_{(p/q)\kappa|_{\zf}},\]
where \(\operatorname{Heis}_{(p/q)\kappa|_{\zf}}\) is the Heisenberg vertex algebra associated with \((\zf,(p/q)\kappa|_{\zf})\).
The vertex algebra \(\mathcal D^{\rm ch}(U)\) of chiral differential operators on \(U\) is the \(\beta\gamma\)-system
freely generated by fields \(\gamma_\beta,p_\beta\) of degrees zero and one, respectively, for \(\beta\in\Phi(\mathfrak u)\), with OPEs determined by
\[p_\alpha(z)\gamma_\beta(w)\sim\frac{\delta_{\alpha\beta}}{z-w}.\]
In particular, \(R_{\mathcal D^{\rm ch}(U)}=\C[T^*U]\).

With the levels \(k_i\) in \eqref{eq:levels}, the parabolic Wakimoto homomorphism \cite[Theorem~6.1]{Frenkel} takes the form
\begin{equation}\label{eq:wakimoto-map}
  \iota_L\colon V^k(\g)\longrightarrow\widetilde V=\mathcal F_L\otimes V_L.
\end{equation}
For \(L=G\), we have \(\mathcal F_L=\C\) and \(\iota_L=\id\).
Note that
\[X_{\widetilde{V}}=T^*U\times\lfr^*\simeq U\times\mathfrak u^*\times\lfr^*.\]
Let \(N\) be the maximal proper ideal of \(V^k(\g)\) and let \(\widetilde N\) be the vertex ideal of \(\widetilde V\) generated by \(\iota_L(N)\).
Define \(B_L\) by
\[K_L=\{v\in V_L:\vac\otimes v\in\widetilde N\},\qquad B_L=V_L/K_L.\]
Note that \(B_L\) may be zero, in which case we set \(X_{B_L}=\varnothing\).

Choose root vectors \(V_\beta\in\g_\beta\) for \(\beta\in\Phi(\mathfrak u)\) and write elements in $U$ as $g_-=\exp\Bigl(\sum_\beta\gamma_\beta V_\beta\Bigr).$
Identifying \(U\) with the big cell in \(P^-\backslash G\) allows us to define, for \(a\in\g\), the vector field \(X_a=\sum_\beta X_a^\beta(\gamma)\partial_{\gamma_\beta}\) on \(U\) by
\[(X_aF)(g_-)=\left.\frac{d}{dt}\right|_{t=0}F(P^-g_-\exp(ta)),\qquad F\in\C[U].\]
For \(a\in\lfr\), let
\[j_a=a(-1)\vac\in\operatorname{Heis}_{(p/q)\kappa|_{\zf}}\otimes V_L\]
be the corresponding current.
Let
\[j\colon\C[U]\otimes\lfr\longrightarrow\widetilde V,\qquad F\otimes a\longmapsto F\otimes a(-1)\vac,\]
and write \(j_b=j(b)\) for \(b\in\C[U]\otimes\lfr\).
By \cite[(3.4) and Theorem~3]{dBF}, the Wakimoto
currents are given by
\begin{equation}\label{eq:parabolic-current}
  \mathcal J_a:=\iota_L(a(-1)\vac)=\sum_\beta :p_\beta X_a^\beta:+j_{(\Ad(g_-)a)_{\lfr}}+\sum_\beta c_a^\beta(\gamma)\partial\gamma_\beta,
\end{equation}
where \((-)_{\lfr}\) denotes the projection onto \(\lfr\) and \(c_a^\beta(\gamma)\in\C[U]\).

\begin{lemma}\label{lem:point}
  Let \(\xi\in\lfr\) and \(\widetilde\xi=(1,0,\xi)\in T^*U\times\lfr\), where we identify \(\lfr^*\) with \(\lfr\) by \(\kappa|_{\lfr}\).
  If \(\ad\xi|_{\mathfrak u^-}\) is invertible, then
  \[\xi\in X_{L_k(\g)}\quad\Longleftrightarrow\quad \widetilde\xi\in X_{\widetilde V/\widetilde N}.\]
\end{lemma}

\begin{proof}
  Recall that for any vertex algebra \(V\), we denote by \(\sigma\colon V\to R_V=V/C_2(V)\) the canonical projection.
  Set \(\chi(v)=\sigma(v)(\widetilde\xi)\) for \(v\in\widetilde V\).
  By \eqref{eq:parabolic-current}, we have \(\chi(\mathcal J_a)=\kappa(a,\xi)\) for all \(a\in\g\).
  Hence
  \[\chi(\iota_L(v))=\sigma(v)(\xi)\qquad(v\in V^k(\g)).\]
  Thus it suffices to show that \(\chi(\iota_L(N))=0\) implies \(\chi(\widetilde N)=0\).

  Assume that \(\chi(\iota_L(N))=0\).
  The vertex algebra \(\widetilde V\) is strongly generated by \(\gamma_\beta,p_\beta\) for \(\beta\in\Phi(\mathfrak u)\) and \(j_h-\kappa(h,\xi)\vac\) for \(h\in\lfr\), all of which lie in \(\ker\chi\).
  For \(a\in\g\), write \(a=\sum_\beta a_\beta V_\beta+h+b\), where \(a_\beta\in\C\), \(h\in\lfr\) and \(b\in\mathfrak u^-\).
  Define
  \begin{equation}\label{eq:wakimoto-symbol}
    P_a=\sum_\beta a_\beta p_\beta+j_h-\kappa(h,\xi)\vac+\sum_\beta\kappa(V_\beta,[b,\xi])\gamma_\beta.
  \end{equation}
  Clearly, \(P_{V_\beta}=p_\beta\) and \(P_h=j_h-\kappa(h,\xi)\vac\) for \(h\in\lfr\).
  Let \(\{V_\beta^*\}\subseteq\mathfrak u^-\) be the basis dual to \(\{V_\beta\}\) with respect to \(\kappa\).
  Since \(\ad\xi|_{\mathfrak u^-}\) is invertible, we may choose \(b_\beta\in\mathfrak u^-\) such that \([b_\beta,\xi]=V_\beta^*\).
  Then \(P_{b_\beta}=\gamma_\beta\).
  Thus the \(P_a\), \(a\in\g\), strongly generate \(\widetilde V\).

  By \eqref{eq:parabolic-current}, we have
  \[\mathcal J_a=\kappa(a,\xi)\vac+P_a+R_a,\]
  where \(R_a\) is a linear combination of normally ordered monomials of the form
  \[:\partial^{d_1}P_{a_1}\cdots\partial^{d_r}P_{a_r}:,\qquad a_i\in\g,\quad d_i\ge0,\quad r+\sum_{i=1}^r d_i\ge2.\]
  It therefore suffices to prove that
  \begin{equation}\label{eq:mode-vanishing}
    \chi\bigl((P_{a_1})_{(n_1)}\cdots(P_{a_m})_{(n_m)}\iota_L(v)\bigr)=0
  \end{equation}
  for all \(v\in N\), \(a_1,\ldots,a_m\in\g\) and \(n_1,\ldots,n_m\in\Z\).
  Define the degree by
  \[\deg\bigl((P_{a_1})_{(n_1)}\cdots(P_{a_m})_{(n_m)}\bigr):=\sum_{i=1}^m(2n_i+1).\]
  Since \(\chi(P_a)=0\), we have \(\chi\bigl((P_a)_{(n)}u\bigr)=0\) for $n<0,\ u\in\widetilde V.$
  We move the negative modes to the left.
  By the commutation relations of the currents and the \(\beta\gamma\)-system, \([(P_a)_{(m)},(P_b)_{(n)}]\) is a linear combination of \((P_c)_{(m+n)}\), \(c\in\g\), and \(\id\).
  Each such mode has degree \(2(m+n)+1<2(m+n)+2\).
  The scalar term is nonzero only if \(m+n=-1\) or \(0\), in which case \(0\le 2(m+n)+2\).
  Thus each commutator shortens the product without increasing its degree.
  Hence it suffices to prove \eqref{eq:mode-vanishing} for \(n_i\ge0\).

  In the expansion of \(\bigl(:\partial^{d_1}P_{a_1}\cdots \partial^{d_r}P_{a_r}:\bigr)_{(n)},\) the indices \(m_1,\ldots,m_r\) satisfy \(\sum_{i=1}^r m_i=n+1-r-d,\) with $d=\sum_{i=1}^r d_i$.
  Since \(r+d\ge2\) for every monomial in \(R_a\), each term in the expansion of \((R_a)_{(n)}\) has degree
  \[\sum_{i=1}^r(2m_i+1)=2(n+1-r-d)+r=2n+2-r-2d<2n+1.\]
  Thus, for \(n\ge0\), we have
  \[\mathcal J_a(n)=(P_a)_{(n)}+(R_a)_{(n)},\]
  where every term of \((R_a)_{(n)}\) has degree strictly less than \(2n+1\).

  For \(n_i\ge0\), we prove \eqref{eq:mode-vanishing} by induction on \(D=\sum_{i=1}^m(2n_i+1)\).
  The case \(D=0\) follows from \(\chi(\iota_L(N))=0\).
  Since \(N\) is stable under the affine currents, we have
  \[0=\chi\bigl(\mathcal J_{a_1}(n_1)\cdots\mathcal J_{a_m}(n_m)\iota_L(v)\bigr).\]
  Substituting \(\mathcal J_{a_i}(n_i)=(P_{a_i})_{(n_i)}+(R_{a_i})_{(n_i)}\), we see that every term involving some \((R_{a_i})_{(n_i)}\) has degree strictly less than \(D\).
  Since reordering does not increase the degree, all such terms vanish by the induction hypothesis.
  This proves \eqref{eq:mode-vanishing} and hence \(\chi(\widetilde N)=0\).
\end{proof}

\begin{samepage}
\begin{theorem}\label{prop:actual}
  We have \(\widetilde N=\mathcal F_L\otimes K_L\) and, for \(s\in\zf(\lfr)^{\mathrm{reg}}\),
  \begin{equation}\label{eq:actual-fibre}
    X_{L_k(\g)}(s)=X_{B_L}\cap\NN(\lfr).
  \end{equation}
  In particular,
  \begin{equation}\label{eq:actual-nonzero}
    s\in X_{L_k(\g)}\quad\Longleftrightarrow\quad B_L\ne0.
  \end{equation}
\end{theorem}
\end{samepage}

\begin{proof}
  Let \(h_1,\ldots,h_l\) and \(h^1,\ldots,h^l\) be dual bases of \(\zf\) with respect to \((p/q)\kappa|_{\zf}\).
  By the PBW theorem, the map \(P\mapsto P\vac\) gives a vector space isomorphism
  \[\C\bigl[(\gamma_\beta)_{(-n-1)},(p_\beta)_{(-n-1)},h_i(-n-1)\mid\beta\in\Phi(\mathfrak u),\ 1\le i\le l,\ n\ge0\bigr]\xrightarrow{\sim}\mathcal F_L.\]
  Under this identification, the negative modes of the generating fields act by multiplication, while the commutation relations give
  \[(p_\beta)_{(n)}=\frac{\partial}{\partial(\gamma_\beta)_{(-n-1)}},\qquad (\gamma_\beta)_{(n)}=-\frac{\partial}{\partial(p_\beta)_{(-n-1)}},\qquad h^i(n+1)=(n+1)\frac{\partial}{\partial h_i(-n-1)}.\]
  Since \(\widetilde N\) is a vertex ideal of \(\mathcal F_L\otimes V_L\), it is stable under all these modes and hence under multiplication and differentiation in each variable.
  By stability under multiplication and the definition of \(K_L\), we have \(\mathcal F_L\otimes K_L\subseteq\widetilde N\).

  For the reverse inclusion, let \(u\in\widetilde N\) and let \(x_1,\ldots,x_r\) be the distinct variables among \((\gamma_\beta)_{(-n-1)}\), \((p_\beta)_{(-n-1)}\) and \(h_i(-n-1)\) occurring in \(u\).
  Write
  \[u=\sum_{\mathbf a\in\Z_{\ge0}^r}x_1^{a_1}\cdots x_r^{a_r}\vac\otimes v_{\mathbf a},\qquad v_{\mathbf a}\in V_L,\]
  where only finitely many \(v_{\mathbf a}\) are nonzero.
  Let \(d=\max\{|\mathbf a|:v_{\mathbf a}\ne0\}\), where \(|\mathbf a|=a_1+\cdots+a_r\).
  For each \(\mathbf a\) with \(|\mathbf a|=d\), stability under differentiation gives
  \[\frac{\partial^d u}{\partial x_1^{a_1}\cdots\partial x_r^{a_r}}=a_1!\cdots a_r!\,\vac\otimes v_{\mathbf a}\in\widetilde N.\]
  Hence \(v_{\mathbf a}\in K_L\) whenever \(|\mathbf a|=d\).
  Subtracting the homogeneous component of degree \(d\) and proceeding by induction on \(d\), we obtain \(\widetilde N=\mathcal F_L\otimes K_L\).
  Since \(\widetilde N\) is graded, \(K_L\) is a graded ideal of \(V_L\).
  Consequently,
  \[X_{\widetilde V/\widetilde N}=X_{\mathcal F_L\otimes B_L}=T^*U\times\zf^*\times X_{B_L}.\]

  Let \(f=\sum_i f_i\in\NN(\lfr)\), with \(f_i\in\NN(\lfr_i)\), and put \(\xi=s+f\).
  Since \(G^s=L\), \(\ad s\) is invertible on \(\mathfrak u^-\).
  As \(\ad f\) is nilpotent and commutes with \(\ad s\), \(\ad\xi\) is also invertible on \(\mathfrak u^-\).
  For \(z\in\zf\) and \(a_i\in\lfr_i\), we have
  \[\kappa\Bigl(\xi,z+\sum_i a_i\Bigr)=\kappa(s,z)+\sum_i d_i\kappa_i(f_i,a_i).\]
  Thus, identifying \(\zf^*\) and \(\lfr_i^*\) with \(\zf\) and \(\lfr_i\) via \(\kappa|_{\zf}\) and \(\kappa_i\), respectively, the point \(\widetilde\xi\) of Lemma~\ref{lem:point} takes the form
  \[\widetilde\xi=(1,0,s,(d_i f_i)_i).\]
  Applying Lemma~\ref{lem:point}, we obtain
  \[
    \begin{aligned}
      s+f\in X_{L_k(\g)}&\iff (1,0,s,(d_i f_i)_i)\in T^*U\times\zf\times X_{B_L}\\
      &\iff (d_i f_i)_i\in X_{B_L}\\
      &\iff f\in X_{B_L}.
    \end{aligned}
  \]
  The last equivalence follows from the \(L\)-stability of \(X_{B_L}\), since each nilpotent orbit in \(\lfr_i\) is invariant under multiplication by nonzero scalars.
  This proves
  \[X_{L_k(\g)}(s)=X_{B_L}\cap\NN(\lfr).\]
  Finally, \(X_{B_L}\) contains the origin whenever \(B_L\ne0\), since \(B_L\) is graded.
  As \(X_0=\varnothing\), taking \(f=0\) gives
  \[s\in X_{L_k(\g)}\quad\Longleftrightarrow\quad B_L\ne0.\qedhere\]
\end{proof}

\subsection{Simple subquotients of the Levi quotient}\label{subsec:levi-labels}
Let \(\Phi(L)\) and \(W_L\) be the root system and Weyl group of \(L\).
For each simple ideal \(\lfr_i\) of \([\lfr,\lfr]\), let \(\widehat W_i\) be the integral affine Weyl group of the vacuum weight at the level \(k_i\) of \eqref{eq:levels}.
By Lemma~\ref{lem:levi-compatibility}, the integral roots of these factors are precisely the integral roots of \(k\Lambda_0\) with finite part in \(\Phi(L)\).
By Section~\ref{subsec:integral}, we therefore have
\[\widehat W(L):=\prod_i\widehat W_i=T_{\Gamma_L}\rtimes W_L\subseteq\widehat W,\qquad \Gamma_L=\Z\Phi(L^\vee)\subseteq\Gamma.\]
For each \(i\), let \(\Lambda^{(i)}\) and \(x_i\) be the dominant weight and vacuum label of Section~\ref{subsec:block} for \(\lfr_i\) at level \(k_i\).
Put
\[W_{I_i}=\operatorname{Stab}_{\widehat W_i}(\Lambda^{(i)}).\]
The simple objects in the vacuum block containing \(V^{k_i}(\lfr_i)\) are indexed by the longest representatives \(y_i\) of the cosets \(y_iW_{I_i}\) in \(\widehat W_i\).
The corresponding simple \(\widehat{\lfr}_i\)-module is
\[L^{(i)}_{y_i}=L(y_i\Lambda^{(i)}-\widehat\rho_i).\]
Let \(X_i\) be the set of labels \(y_i\) for which \(L^{(i)}_{y_i}\) is locally finite over \(\lfr_i\).

A \emph{Levi label} is a tuple \(y_L=(y_i)_i\in\widehat W(L)\) with each \(y_i\) longest in \(y_iW_{I_i}\).
Set
\[L_{y_L}^{\lfr}=\bigotimes_i L^{(i)}_{y_i}.\]
Let \(\OO_{y_L}^L\) be the nilpotent \(L^\vee\)-orbit attached to the two-sided cell of \(y_L\) in \(\widehat W(L)\).
Then \(X_L=\prod_i X_i\) consists of the Levi labels \(y_L\) for which \(L_{y_L}^{\lfr}\) has a finite-dimensional top space.
The vacuum label \(x_L=(x_i)_i\in X_L\) satisfies
\[L_{x_L}^{\lfr}=\bigotimes_i L_{k_i}(\lfr_i),\qquad \OO_{x_L}^L=\OO_{\mathbf c_0}^L.\]
Every simple subquotient \(L_{y_L}^{\lfr}\) of \(B_L\) has label \(y_L\in X_L\), since \(B_L\) is a graded quotient of \(V_L\) with finite-dimensional graded pieces.

By \eqref{eq:fibre}, \eqref{eq:actual-fibre} and \eqref{eq:actual-nonzero}, it remains to determine when \(B_L\ne0\) (Section~\ref{sec:euler}) and, in this case, to compute \(X_{B_L}\cap\NN(\lfr)\) (Section~\ref{sec:nil-support}).

\section{Twisting functors and top spaces}\label{sec:weak-modules}
Let \(V\) be a nonzero graded quotient of \(V^k(\g)\).
We use Arkhipov's twisting functors and the Kazhdan--Lusztig left preorder to construct weak \(V\)-modules from a given one (Lemma~\ref{lem:motion-order}).
To find points of \(X_V\), we study the common annihilator of the top spaces of the resulting highest weight modules for a shifted grading (Lemma~\ref{lem:mode-symbol}).
We apply this construction to a family of modules in Section~\ref{subsec:semisimple-support} and to a single module in Section~\ref{sec:nil-support}.

\subsection{Twisting functors and the left preorder}\label{subsec:simple-twists}
We recall Arkhipov's \emph{twisting functors} \(T_w\) for \(w\in W_{\rm aff}\) \cite[\S5.4]{Ark}, using the description in \cite[\S4.1, (19)--(22)]{AraBGG}.
Let \(s=s_{\alpha_i}\) be a simple reflection in \(W_{\rm aff}\) and let \(e_i,f_i\) be the corresponding Chevalley generators.
Write \(\dot s=\exp(\ad e_i)\exp(-\ad f_i)\exp(\ad e_i)\) for the \emph{Tits lift} of \(s\).
Let \(U=U(\gh)\) and let \(U[f_i^{-1}]\) be its Ore localization at the powers of \(f_i\).
For a \(\gh\)-module \(E\), set
\(E[f_i^{-1}]=U[f_i^{-1}]\otimes_U E\).
As a vector space,
\[T_sE=\operatorname{coker}\bigl(E\longrightarrow E[f_i^{-1}],\quad m\longmapsto 1\otimes m\bigr).\]
On representatives, \(x\in\gh\) acts by \(x\cdot(u\otimes m)=\dot s^{-1}(x)u\otimes m\).
For a reduced expression \(w=s_{\alpha_{i_1}}\cdots s_{\alpha_{i_m}}\) in \(W_{\rm aff}\), set \(T_w=T_{s_{\alpha_{i_1}}}\circ\cdots\circ T_{s_{\alpha_{i_m}}}\).
Up to natural isomorphism, \(T_w\) does not depend on the reduced expression.
By construction, \(T_w\) is right exact.
For Verma modules, we have
\[\operatorname{ch}T_wM(\xi-\widehat\rho)=\operatorname{ch}M(w\xi-\widehat\rho).\]

\begin{lemma}\label{lem:weak-twists}
  Let \(E\in\mathcal O\) be a weak \(V\)-module and let \(w\in W_{\rm aff}\).
  Then \(T_wE\) and all its \(\gh\)-subquotients are weak \(V\)-modules.
\end{lemma}

\begin{proof}
  It suffices to consider \(w=s=s_{\alpha_i}\).
  By \cite[proof of Theorem~4.9]{FK}, \(E[f_i^{-1}]\) is smooth.
  Let \(P\) be a mode of an element of \(J_V\).
  By the commutator formula, each \((\ad f_i)^j(P)\) is a linear combination of such modes and vanishes for \(j\) sufficiently large.
  Since all these modes act as zero on \(E\), for \(u\in E\) and \(m\ge1\) we have
  \[P f_i^{-m}u=\sum_{j\ge0}\binom{m+j-1}{j}f_i^{-m-j}(\ad f_i)^j(P)u=0.\]
  Thus \(E[f_i^{-1}]\) is a weak \(V\)-module.

  To treat the pullback by \(\dot s^{-1}\), write \(e_i\) or \(f_i\) as \(a(r)\), where \(a\) is a root vector of \(\g\) and \(r=0,\pm1\).
  By \cite[Proposition~1.9]{EK}, \(X(z)=\sum_{j\ge0}\binom rj z^{r-j}a(j)\) is a pseudo-derivation of \(V\).
  The modes \(a(j)\) commute. Those with \(j>0\) lower the degree, and \(a(0)\) acts nilpotently on each homogeneous component of \(V\).
  Hence the exponential of \(X(z)\) is a finite sum on each vector.
  For \(b\in\g\), we have
  \[X(z)b(-1)\vac=z^r[a,b](-1)\vac+rk(a,b)z^{r-1}\vac.\]
  By the affine commutation relations, the change of fields by \(\exp X(z)\) acts on the current modes by \(\exp(\ad a(r))\).
  By \cite[Propositions~2.12 and~3.6]{LiPseudo}, pullback by each factor of \(\dot s^{-1}\) therefore gives a weak \(V\)-module.
  The result follows since every \(\gh\)-subquotient of a weak \(V\)-module is again a weak \(V\)-module.
\end{proof}

For \(u\in W_{\rm aff}\), let \(\mathcal B_u\) be the block of \(\mathcal O\) containing \(L(u\Lambda-\widehat\rho)\).
In particular, \(\mathcal B_1\) is the vacuum block.
Below, \(a,b,y\) denote longest coset representatives in \(\widehat W/W_I\).

\begin{lemma}[{\cite[Lemmas~5.4, 5.5, 5.8 and Corollary~5.9]{AraBGG}}]\label{lem:integral-twists}\leavevmode
  \begin{enumerate}
    \item[(i)] Let \(u\in W_{\rm aff}\) send the positive integral roots of \(k\Lambda_0\) to positive affine roots.
      Then the functors
      \[T_u\colon\mathcal B_1\longrightarrow\mathcal B_u,\qquad T_{u^{-1}}\colon\mathcal B_u\longrightarrow\mathcal B_1\]
      are quasi-inverse equivalences, and \(T_uL_a\simeq L(u,a):=L(ua\Lambda-\widehat\rho)\).
    \item[(ii)] For each \(s\in\mathcal S\), we can choose \(u\) as in \textup{(i)} such that \(t=usu^{-1}=s_{\alpha_i}\) is a simple reflection in \(W_{\rm aff}\).
      Then \(T_t\) preserves \(\mathcal B_u\) and \(T_s\simeq T_{u^{-1}}T_tT_u\) on \(\mathcal B_1\).
    \item[(iii)] For \(w\in\widehat W\), \(T_w\) preserves \(\mathcal B_1\).
      If \(w=r_1\cdots r_m\) is a reduced expression in \(\widehat W\), then \(T_w\simeq T_{r_1}\cdots T_{r_m}\) on \(\mathcal B_1\).
  \end{enumerate}
\end{lemma}

\begin{lemma}\label{lem:twist-multiplicity}
  Let \(s\in\mathcal S\) and \(E\in\mathcal B_1\).
  Then \(E\) has a quotient \(E'\) such that
  \begin{equation}\label{eq:twist-multiplicity}
    [T_sE:L_b]+[E':L_b]=\sum_a h_{s,b,a}(1)[E:L_a]
  \end{equation}
  for every \(b\).
  In particular, if \(a\ne b\), then \([T_sL_a:L_b]=h_{s,b,a}(1)\).
\end{lemma}

\begin{proof}
  Choose \(u\) and \(t=s_{\alpha_i}\) as in Lemma~\ref{lem:integral-twists}\textup{(ii)}.
  Set \(F=T_uE\) and \(F'=\operatorname{im}\bigl(F\to F[f_i^{-1}]\bigr)\).
  By Lemma~\ref{lem:integral-twists}\textup{(i)}, we have
  \[E\simeq T_{u^{-1}}F\twoheadrightarrow T_{u^{-1}}F'=:E'.\]
  Both \(F'\) and \(T_tF\) have finite-dimensional weight spaces.
  Since \(T_tF\) is the pullback of \(F[f_i^{-1}]/F'\) by \(\dot t^{-1}\), the same holds for \(F[f_i^{-1}]\).
  For each weight \(\xi\), we have \(\dim(T_tF)_\xi=\dim F[f_i^{-1}]_{t\xi}-\dim F'_{t\xi}\).
  Since \(f_i\) acts invertibly on \(F[f_i^{-1}]\) and \(t(\xi+\alpha_i)=t\xi-\alpha_i\), we get
  \[\dim(T_tF)_\xi-\dim(T_tF)_{\xi+\alpha_i}=\dim F'_{t\xi-\alpha_i}-\dim F'_{t\xi}.\]
  In terms of characters, this gives
  \[(1-e^{-\alpha_i})\operatorname{ch}T_tF=e^{-\alpha_i}t\bigl((1-e^{-\alpha_i})\operatorname{ch}F'\bigr).\]
  Multiplying by \(\widehat D/(1-e^{-\alpha_i})\) and using \(t\widehat D=-\widehat D\), we obtain \(\widehat D\operatorname{ch}T_tF=t(\widehat D\operatorname{ch}F')\).

  The kernel of \(F\to F'\) consists of the vectors annihilated by some power of \(f_i\).
  Since \(F\in\mathcal O\), \(e_i\) also acts locally nilpotently on this kernel.
  Hence the kernel is integrable for the \(\mathfrak{sl}_2\) generated by \(e_i,f_i\), and its character is invariant under \(t=s_{\alpha_i}\).
  Hence
  \begin{align*}
    \widehat D\bigl(\operatorname{ch}T_tF+\operatorname{ch}F'\bigr)
    &=(1+t)(\widehat D\operatorname{ch}F')\\
    &=(1+t)(\widehat D\operatorname{ch}F).
  \end{align*}

  For \(N\in\mathcal B_u\), define a linear functional \(\varphi_N\) on \(\C[\widehat W]\underline H_{w_I}\) by
  \[\varphi_N(c\underline H_{w_I})=[e^{uc\Lambda}](\widehat D\operatorname{ch}N),\qquad c\in\widehat W.\]
  Conjugation by \(u\) identifies the two integral Coxeter systems, and \(\operatorname{Stab}_{u\widehat W u^{-1}}(u\Lambda)=uW_Iu^{-1}\).
  By \eqref{eq:coset} for \(\mathcal B_u\) and additivity, \(\varphi_N(\underline H_a)=[N:L(u,a)]\).
  Since \(tu=us\) and \(\underline H_s=1+s\), we get
  \begin{align*}
    [T_sE:L_b]+[E':L_b]&=[T_tF:L(u,b)]+[F':L(u,b)]\\
    &=\varphi_{T_tF}(\underline H_b)+\varphi_{F'}(\underline H_b)\\
    &=\varphi_F(\underline H_s\underline H_b)\\
    &=\sum_a h_{s,b,a}(1)[E:L_a].
  \end{align*}
  This proves \eqref{eq:twist-multiplicity}.
  If \(E=L_a\), then \(E'=0\) or \(E'\simeq L_a\).
  Thus \([E':L_b]=0\) for \(a\ne b\).
\end{proof}

\begin{samepage}
\begin{lemma}\label{lem:motion-order}\leavevmode
  \begin{enumerate}
    \item[(i)] For \(w\in\widehat W\), every simple subquotient of \(T_wL_y\) is isomorphic to some \(L_b\) with \(y\preceq_L b\).
    \item[(ii)] If \(L_y\) is a weak \(V\)-module and \(y\preceq_L b\), then \(L_b\) is a weak \(V\)-module.
  \end{enumerate}
\end{lemma}
\end{samepage}

\begin{proof}
  For \textup{(i)}, we use induction on \(\ell(w)\).
  The case \(w=1\) is clear.
  If \(w\ne1\), choose \(s\in\mathcal S\) such that \(\ell(sw)<\ell(w)\).
  By Lemma~\ref{lem:integral-twists}\textup{(iii)}, we have \(T_wL_y\simeq T_s(T_{sw}L_y)\).
  Since \([T_wL_y:L_b]>0\), \eqref{eq:twist-multiplicity} gives \([T_{sw}L_y:L_a]>0\) and \(h_{s,b,a}(1)>0\) for some \(a\).
  By induction, \(y\preceq_L a\), and \(a\leftarrow_L b\) gives \(y\preceq_L b\).

  For \textup{(ii)}, choose a chain
  \[y=y_0\leftarrow_L y_1\leftarrow_L\cdots\leftarrow_L y_m=b\]
  with \(y_{j-1}\ne y_j\) for \(1\le j\le m\).
  For each \(j\), choose \(r_j\in\mathcal S\) such that \(h_{r_j,y_j,y_{j-1}}(1)>0\).
  We first show by descending induction on \(j\) that \(y_j\) is longest in \(y_jW_I\).
  This holds for \(y_m=b\).
  If \(y_j\) is longest in \(y_jW_I\), then \(\underline H_{r_j}\underline H_{y_j}\) is right \(W_I\)-invariant.
  Since the coefficient of \(\underline H_{y_{j-1}}\) is nonzero, \eqref{eq:right-invariants} shows that \(y_{j-1}\) is longest in \(y_{j-1}W_I\).
  Now Lemma~\ref{lem:twist-multiplicity} gives
  \[[T_{r_j}L_{y_{j-1}}:L_{y_j}]=h_{r_j,y_j,y_{j-1}}(1)>0,\qquad 1\le j\le m.\]
  Starting with \(L_{y_0}=L_y\), we apply Lemma~\ref{lem:weak-twists} successively to see that each \(L_{y_j}\) is a weak \(V\)-module.
  In particular, so is \(L_{y_m}=L_b\).
\end{proof}

\subsection{Top spaces for shifted gradings}\label{subsec:bottom}
Let \(\mathcal A_{\rm aff}\) be the fundamental alcove of \(W_{\rm aff}\) and fix \(x'\in\overline{\mathcal A_{\rm aff}}\).
For \(u\in\frakh\), write \(\g_j(u)=\ker(\ad u-j)\) and set
\[\mathfrak a'=\bigoplus_{j\in\Z}\g_j(x'),\qquad R'=-D-x'(0).\]
Since \(L_0-x'(0)=R'+(L_0+D)\) and \(L_0+D\) acts as a scalar on any affine highest weight module of level \(k\), the operators \(L_0-x'(0)\) and \(R'\) give the same grading up to a shift.
We call the lowest \(R'\)-eigenspace the \emph{top space} with respect to \(R'\) and denote it by \(M\).

For \(a_\beta\in\g_\beta\), \(h\in\frakh\) and \(n\in\Z\), we have
\[[R',a_\beta(n)]=-(n+\beta(x'))a_\beta(n),\qquad [R',h(n)]=-nh(n).\]
By the affine commutation relations, \(\mathfrak a'\) acts on \(M\) by
\begin{equation}\label{eq:zero-currents}
  a_\beta\longmapsto a_\beta(-\beta(x')),\qquad h\longmapsto h(0)-k(x',h)
\end{equation}
for \(\beta(x')\in\Z\).

Since \(x'\in\overline{\mathcal A_{\rm aff}}\), we have \(n+\beta(x')\geq0\) for every \(\beta+n\delta\in\widehat\Phi^+\).
Hence the highest weight vector belongs to \(M\).
By the PBW theorem, it generates \(M\) as an \(\mathfrak a'\)-module.
By the same argument, any nonzero \(\mathfrak a'\)-submodule of \(M\) is the top space of the \(\gh\)-submodule it generates.
In particular, if the affine highest weight module is simple, then \(M\) is a simple \(\mathfrak a'\)-module.

\allowbreak
\begin{samepage}
\begin{lemma}\leavevmode\label{lem:mode-symbol}
  Let \(x'\in\overline{\mathcal A_{\rm aff}}\).
  Consider a nonempty family of affine highest weight modules which are weak \(V\)-modules.
  Let \(M\) run through their top spaces with respect to \(R'\).
  For the action \eqref{eq:zero-currents}, set \(I_*=\bigcap_M\operatorname{Ann}_{U(\mathfrak a')}M\).
  Then
  \begin{equation}\label{eq:mode-symbol}
    \mathcal V(\operatorname{gr}_{\rm PBW}I_*)\subseteq X_V\cap\mathfrak a'.
  \end{equation}
\end{lemma}

\begin{proof}
  By \cite[Lemma~2.22]{DSK}, each \(M\) is a \(\operatorname{Zhu}_{1,R'}V\)-module.
  Applying \cite[Theorem~8.2]{Genra} to \(V^k(\g)\) with the identity automorphism, we obtain
  \[U(\mathfrak a')\simeq\operatorname{Zhu}_{1,R'}V^k(\g)\twoheadrightarrow\operatorname{Zhu}_{1,R'}V\twoheadrightarrow U(\mathfrak a')/I_*.\]

  For \(0\ne a\in\g_j(x')\), \(j\in\Z\), we have \([R',a(-1)]=(1-j)a(-1)\).
  Since \(R'\vac=0\), the state \(a(-1)\vac\) has \(R'\)-degree \(1-j\).
  By \cite[Theorem~5.1 and the proof of Theorem~8.2]{Genra}, the corresponding PBW generator of \(U(\mathfrak a')\) has the same filtration degree.
  For a PBW monomial of length \(d\) and \(\ad x'\)-weight \(\lambda\), we have
  \[\deg_{R'}=d-\lambda=\deg_{\rm PBW}-\lambda.\]
  Thus the two filtrations differ only by a shift on each \(\ad x'\)-eigenspace.
  Since \(I_*\) is stable under \(\ad x'\), the same holds for \(U(\mathfrak a')/I_*\).
  Since \(J_V\) is \(R'\)-stable, we can apply \cite[(5.1) and Proposition~5.2]{Genra}.
  Using the canonical surjection \(R_{1,R'}(V)\twoheadrightarrow\operatorname{gr}\operatorname{Zhu}_{1,R'}V\) of \cite[Proposition~2.17(c)]{DSK}, we get
  \[\mathcal V(\operatorname{gr}_{\rm PBW}I_*)\subseteq\operatorname{Specm}R_{1,R'}(V)\subseteq X_V\cap\mathfrak a'.\qedhere\]
\end{proof}
\end{samepage}

\section{Equality of the semisimple loci}\label{sec:euler}
We determine which fibres are nonempty and identify the orbits attached to the simple subquotients of the Levi quotient.

\begin{theorem}\label{thm:purity}
  We have \(\bigl(X_{L_k(\g)}\bigr)_{\rm ss}=Y_{\rm ss}\).
  More precisely, for every standard Levi subgroup \(L\) and every \(s\in\zf(\lfr)^{\mathrm{reg}}\),
  \[s\in X_{L_k(\g)}\quad\Longleftrightarrow\quad B_L\ne0\quad\Longleftrightarrow\quad \Gdual\cdot\OO_{\mathbf c_0}^L=\OO_{\mathbf c_0}\quad\Longleftrightarrow\quad s\in Y.\]
  Moreover, if \(B_L\ne0\), every simple subquotient \(L_{y_L}^{\lfr}\) of \(B_L\) satisfies
  \[\OO_{y_L}^L=\OO_{\mathbf c_0}^L.\]
\end{theorem}

By \eqref{eq:actual-nonzero} and \eqref{eq:fibre}, it remains to show that
\[B_L\ne0\quad\Longleftrightarrow\quad\Gdual\cdot\OO_{\mathbf c_0}^L=\OO_{\mathbf c_0}\]
and that, in this case, \(\OO_{y_L}^L=\OO_{\mathbf c_0}^L\) for every simple subquotient \(L_{y_L}^{\lfr}\) of \(B_L\).
We apply Proposition~\ref{prop:far} twice.
In Section~\ref{subsec:semisimple-support} we take \(y_L=x_L\) and show that \(\Gdual\cdot\OO_{\mathbf c_0}^L=\OO_{\mathbf c_0}\) implies \(\zf(\lfr)\subseteq X_{L_k(\g)}\).
Conversely, suppose that \(B_L\ne0\).
In Section~\ref{subsec:levi-criterion} we show that for each simple subquotient \(L_{y_L}^{\lfr}\) of \(B_L\), all sufficiently large translates of \(y_L\) lie in the vacuum cell.
Proposition~\ref{prop:far} then gives \(\Gdual\cdot\OO_{y_L}^L=\OO_{\mathbf c_0}\).

\subsection{Translations along the centre}\label{sec:motion}
Fix a standard Levi subgroup \(L\subseteq G\) with Lie algebra \(\lfr\).
For \(u_i\in\widehat W_i\), extend the finite weight \(\mu^{(i)}_{u_i}=\overline{u_i\Lambda^{(i)}}-\rho_i\) by zero on the centre of \(\lfr\) and the other simple factors.
Then
\begin{equation}\label{eq:levi-weight}
  \mu_{u x_L^{-1}x}=\sum_i\mu^{(i)}_{u_i}\qquad\bigl(u=(u_i)_i\in\widehat W(L)\bigr).
\end{equation}
Indeed, \(\overline{x\Lambda}=\rho\) restricts to \(\rho_i=\overline{x_i\Lambda^{(i)}}\) on the \(i\)-th factor.
Writing \(u_i x_i^{-1}=t_{\gamma_i}w_i\), we see from \eqref{eq:finite-part-action} and the definition of \(k_i\) that both sides restrict to \(w_i\rho_i-\rho_i+(k_i+h_i^\vee)\kappa_i(\gamma_i,-)\).
Both vanish on the centre.

Let \(J_L\subseteq J\) index the simple roots of \(L\), and let \(\varpi_j^\vee\) denote the fundamental coweights of \(\g\).
Since \(\Gamma\) has finite index in the coweight lattice of \(\g\), we may choose positive integers \(N_j\) such that \(N_j\varpi_j^\vee\in\Gamma\) for all \(j\in J\setminus J_L\).
The element
\[\eta=\sum_{j\in J\setminus J_L}N_j\varpi_j^\vee\]
satisfies
\[
  \begin{cases}
    \alpha_j(\eta)=0,     & j\in J_L,\\
    \alpha_j(\eta)=N_j>0, & j\in J\setminus J_L.
  \end{cases}
\]
Thus \(\eta\in\Gamma\cap\zf(\lfr)\) and \(\beta(\eta)>0\) for every \(\beta\in\Phi^+\setminus\Phi^+(L)\).
In particular, \(\eta=0\) if \(L=G\).

Fix \(y_L\in X_L\).
For \(n\in\Z_{>0}\), let \(y_n\in\widehat W\) be the longest element of the coset \(t_{-n\eta}y_L x_L^{-1}xW_I.\)
Write \(\mu_{y_L}^{\lfr}=\sum_i\mu_{y_i}^{(i)}\).
Since \(W_I\) fixes \(\Lambda\), \eqref{eq:levi-weight} and \eqref{eq:finite-part-action} give
\begin{equation}\label{eq:motion-label}
  \mu_{y_n}=\mu_{y_L x_L^{-1}x}-\frac pq n\eta=\mu_{y_L}^{\lfr}-\frac pq n\eta.
\end{equation}

\begin{proposition}\label{prop:far}
  For each \(y_L\in X_L\) and all sufficiently large \(n\), we have
  \[\OO_{y_n}=\Gdual\cdot\OO_{y_L}^L.\]
\end{proposition}

We prove Proposition~\ref{prop:far} in Section~\ref{subsec:orbit-formula} using the restriction formula below.

\subsection{A restriction formula for anti-spherical modules}
We compare the images of two-sided cell ideals in the anti-spherical modules of \(\widehat W\) and \(\widehat W(L)\).

Take \(\Gdual\) to be of adjoint type, with maximal torus \(T\) and negative Borel subgroup \(B^\vee\) containing \(T\).
Then \(X^*(T)=\Gamma\) and \(W_L=W_{J_L}\).
Recall
\[\widehat W=T_\Gamma\rtimes W,\qquad \widehat W(L)=T_{\Gamma_L}\rtimes W_L.\]
Let \(\cH^L\) be the Hecke algebra of \(\widehat W(L)\) with the normalization of Section~\ref{subsec:kl}.
Write \(H_u^L\) and \(\underline H_u^L\) for its standard and Kazhdan--Lusztig basis elements, respectively.
We define the right anti-spherical modules
\[\mathcal M=\cH\Big/\sum_{i\in J}(H_{s_i}+z)\cH,\qquad \mathcal M_L=\cH^L\Big/\sum_{i\in J_L}(H_{s_i}^L+z)\cH^L.\]
Let \(\pi_J\colon\cH\twoheadrightarrow\mathcal M\) be the quotient map.
The quotient map \(\pi_{J_L}\colon\cH^L\twoheadrightarrow\mathcal M_L\) is defined similarly.

We now specialize to \(z=1\) over \(\C\).
Under the identifications \(H_w(1)=w\) and \(H_u^L(1)=u\), we have
\[\mathcal M=\sgn_W\otimes_{\C[W]}\C[\widehat W],\qquad \mathcal M_L=\sgn_{W_L}\otimes_{\C[W_L]}\C[\widehat W(L)].\]
The specialization of \(\pi_J\) is given by
\[\pi_J\colon\C[\widehat W]\longrightarrow\mathcal M,\qquad w\longmapsto 1\otimes w.\]
Similarly, we have \(\pi_{J_L}\colon\C[\widehat W(L)]\longrightarrow\mathcal M_L\).
The standard bases of \(\mathcal M\) and \(\mathcal M_L\) are, respectively,
\[\{\pi_J(w):w\in{}^J\widehat W\},\qquad \{\pi_{J_L}(u):u\in{}^{J_L}\widehat W(L)\}.\]
In particular, \(X_L\subseteq{}^{J_L}\widehat W(L)\), since each \(y_L\in X_L\) is shortest in \(W_L y_L\).

Every element of \(\widehat W\) can be written uniquely as \(v t_\lambda\) with \(v\in W\) and \(\lambda\in\Gamma\).
Since \(\pi_J(v t_\lambda)=\det(v)\pi_J(t_\lambda),\) the vectors \(\pi_J(t_\lambda)\), \(\lambda\in\Gamma\), form a basis of \(\mathcal M\).
Via the embedding \(\pi_{J_L}(h)\mapsto\pi_J(h)\), we identify
\[\mathcal M_L=\bigoplus_{\lambda\in\Gamma_L}\C\pi_J(t_\lambda)\subseteq\bigoplus_{\lambda\in\Gamma}\C\pi_J(t_\lambda)=\mathcal M.\]
Let \(p_L\colon\mathcal M\to\mathcal M_L\) be the projection defined by
\[
  p_L(\pi_J(t_\lambda))=
  \begin{cases}
    \pi_{J_L}(t_\lambda),&\lambda\in\Gamma_L,\\
    0,&\lambda\notin\Gamma_L.
  \end{cases}
\]
For a closed \(\Gdual\)-stable subset \(\mathcal Y\subseteq\NN(\gdual)\), define
\[\mathcal M(\mathcal Y)=\bigoplus_{\substack{w\in{}^J\widehat W\\\OO_w\subseteq\mathcal Y}}\C\pi_J(\underline H_w).\]
By Theorem~\ref{thm:cell-orbit}, the elements \(\underline H_w\) with \(w\in\widehat W\) and \(\OO_w\subseteq\mathcal Y\) span a two-sided ideal of \(\C[\widehat W]\).
Since \(\pi_J(\underline H_w)=0\) for \(w\notin{}^J\widehat W\), the image of this ideal under \(\pi_J\) is precisely \(\mathcal M(\mathcal Y)\).
Thus \(\mathcal M(\mathcal Y)\) is a right submodule of \(\mathcal M\).
Similarly, for a closed \(L^\vee\)-stable subset \(\mathcal Y_L\subseteq\NN(\lfr^\vee)\), define
\[\mathcal M_L(\mathcal Y_L)=\bigoplus_{\substack{u\in{}^{J_L}\widehat W(L)\\\OO_u^L\subseteq\mathcal Y_L}}\C\pi_{J_L}(\underline H_u^L).\]
Define
\[\Psi=\Phi^+(\Gdual)\setminus\Phi^+(L^\vee),\qquad E_\Psi=\prod_{\gamma\in\Psi}(1-t_\gamma).\]

\begin{lemma}\label{lem:antispherical-restriction}
  For \(\mathcal Y_L=\mathcal Y\cap\lfr^\vee\), we have
  \[p_L\mathcal M(\mathcal Y)=\mathcal M_L(\mathcal Y_L),\qquad \mathcal M_L(\mathcal Y_L)E_\Psi\subseteq\mathcal M(\mathcal Y).\]
\end{lemma}

\begin{proof}
  Write \(K\) for the complexified equivariant Grothendieck group of coherent sheaves.
  Let \(\mathfrak n\) be the nilradical of \(\lie B^\vee\) and let
  \[\pi\colon\widetilde\NN=\Gdual\times^{B^\vee}\mathfrak n\longrightarrow\NN(\gdual)\]
  be the Springer resolution.
  The fibre of the natural projection \(\widetilde\NN\to\Gdual/B^\vee\) over \(eB^\vee\) is \(\mathfrak n\).
  Restriction to this fibre and then restriction of equivariance from \(B^\vee\) to \(T\) give
  \[K_{\Gdual}(\widetilde\NN)\simeq K_{B^\vee}(\mathfrak n)\simeq K_T(\mathfrak n)\simeq K_T(\mathrm{pt})=\C[\Gamma].\]
  The second isomorphism follows from \cite[Corollary~2.15]{Mer} and the third from \cite[Theorem~4.1]{Thomason}.

  For \(\lambda\in\Gamma=X^*(T)\), let \(\mathcal O(\lambda)\) be the pullback to \(\widetilde\NN\) of the \(\Gdual\)-equivariant line bundle on \(\Gdual/B^\vee\) whose fibre at \(eB^\vee\) has character \(e^\lambda\).
  Under the identification in \cite[\S1.1.2]{AB}, we have
  \[\mathcal M\simeq K_{\Gdual}(\widetilde\NN)\simeq\C[\Gamma],\qquad \pi_J(t_{-\lambda})\longleftrightarrow[\mathcal O(\lambda)]\longleftrightarrow e^\lambda.\]
  Indeed, \(\mathcal O(\lambda)\) corresponds to the Wakimoto sheaf of \(\lambda\) \cite[\S2.2, before (10)]{bezrukavnikov2009}.
  On the affine flag side, conjugation by \(\lambda(t)\) raises the loop degree of a root vector of weight \(\alpha\) by \(\langle\alpha,\lambda\rangle\).
  Thus \(\lambda(t)\) represents \(t_{-\lambda}\) in our convention (see \cite[\S\S2.1 and 3.2--3.3]{BezSt}).
  Since translations in \(\widehat W\) have even length, the assertion follows from \cite[\S2.2.1]{bezrukavnikov2009}.
  Let \(T_L=T/Z(L^\vee)\) and \(\mathfrak n_L=\mathfrak n\cap\lfr^\vee\).
  Then \(X^*(T_L)=\Gamma_L\).
  We first show that
  \begin{align}
    \mathcal M(\mathcal Y)&=\operatorname{im}\bigl[K_T(\mathfrak n\cap\mathcal Y)\longrightarrow K_T(\mathfrak n)\bigr]\subseteq\C[\Gamma],\label{eq:antispherical-support}\\
    \mathcal M_L(\mathcal Y_L)&=\operatorname{im}\bigl[K_{T_L}(\mathfrak n_L\cap\mathcal Y_L)\longrightarrow K_{T_L}(\mathfrak n_L)\bigr]\subseteq\C[\Gamma_L].\label{eq:levi-antispherical-support}
  \end{align}
  Both maps are induced by the corresponding closed embeddings.

  Write \(\mathcal Y=\bigcup_{j=1}^r\overline{\OO_j}\).
  By definition, \(\mathcal M(\mathcal Y) =\sum_{j=1}^r\mathcal M(\overline{\OO_j}).\)
By induction on \(r\) using the equivariant localization
sequence \cite[Theorem~2.7]{Thomason}, the natural map
\[
  \bigoplus_{j=1}^r K_T(\mathfrak n\cap\overline{\OO_j})
  \longrightarrow K_T(\mathfrak n\cap\mathcal Y)
\]
is surjective.
  The same argument applies to \(\mathcal Y_L\).
  Thus it suffices to treat a single orbit closure in each group separately.

  Now suppose that \(\mathcal Y=\overline\OO\).
  Specializing the Kazhdan--Lusztig expansion in \cite[\S4.2]{GH} at \(1\) and applying \(\pi_J\), we see that the class of the intersection complex indexed by \(w\) maps to \((-1)^{\ell(w)}\pi_J(\underline H_w)\).
  By \cite[Theorem~4(a)]{bezrukavnikov2009}, the simple objects indexed by \(w\) with \(\OO_w\subseteq\mathcal Y\) generate the subcategory corresponding to complexes supported on \(\pi^{-1}(\mathcal Y)\).
  Passing to Grothendieck groups and using d\'evissage, we obtain
  \[\mathcal M(\mathcal Y)=\operatorname{im}\bigl[K_{\Gdual}(\pi^{-1}(\mathcal Y))\longrightarrow K_{\Gdual}(\widetilde\NN)\bigr].\]
  Since \(\pi^{-1}(\mathcal Y) =\Gdual\times^{B^\vee}(\mathfrak n\cap\mathcal Y)\),
  we obtain \eqref{eq:antispherical-support} by restricting to the fibre over \(eB^\vee\) and then restricting equivariance from \(B^\vee\) to \(T\) as in \cite[Corollary~2.15]{Mer}.
  Applying the same argument to \(L^\vee/Z(L^\vee)\) gives \eqref{eq:levi-antispherical-support} (see \cite[\S1.1, footnote~1, and \S11.3, (27)]{BezSt}).

  Let \(i\colon\mathfrak n_L\hookrightarrow\mathfrak n\) be the inclusion and let \(\mathbf L i^*\) denote the map on equivariant \(K\)-groups induced by derived pullback along \(i\).
  Consider the composition
  \[K_T(\mathfrak n)\xrightarrow{\mathbf L i^*}K_T(\mathfrak n_L)\xrightarrow{(-)^{Z(L^\vee)}}K_{T_L}(\mathfrak n_L).\]
  $\mathbf L i^*$ acts as the identity on \(\C[\Gamma]\), and $(-)^{Z(L^\vee)}$ sends \(e^\lambda\) to \(e^\lambda\) if \(\lambda\in\Gamma_L\) and to zero otherwise.
  Thus the composition coincides with \(p_L\).
  Since \(i^{-1}(\mathfrak n\cap\mathcal Y) =\mathfrak n_L\cap\mathcal Y_L\), it follows from \eqref{eq:antispherical-support} and \eqref{eq:levi-antispherical-support} that
  \[p_L\mathcal M(\mathcal Y)\subseteq\mathcal M_L(\mathcal Y_L).\]
  Conversely, consider the composition
  \[K_{T_L}(\mathfrak n_L)\longrightarrow K_T(\mathfrak n_L)\xrightarrow{i_*}K_T(\mathfrak n),\]
  where the first map is induced by \(T\to T_L\) and the second is the pushforward along \(i\).
  Since \(\mathfrak n_L\cap\mathcal Y_L \subseteq\mathfrak n\cap\mathcal Y\), this composition maps \(\mathcal M_L(\mathcal Y_L)\) into \(\mathcal M(\mathcal Y)\).

  Since \(\mathbf L i^*\) is the identity on \(\C[\Gamma]\), we have
  \[i_*(a)=i_*(\mathbf L i^*a)=a\,[i_*\mathcal O_{\mathfrak n_L}],\qquad a\in\C[\Gamma].\]
  As \(B^\vee\) is a negative Borel subgroup, the weights of \((\mathfrak n/\mathfrak n_L)^*\) are precisely the roots in \(\Psi\).
  Hence the Koszul resolution gives
  \[[i_*\mathcal O_{\mathfrak n_L}]=\sum_{j=0}^{|\Psi|}(-1)^j\bigl[\textstyle\bigwedge^j(\mathfrak n/\mathfrak n_L)^*\bigr]=\prod_{\gamma\in\Psi}(1-e^\gamma).\]
  Let \(a\in\mathcal M_L(\mathcal Y_L)\).
  Under the identification \(\pi_J(t_{-\lambda})\longleftrightarrow e^\lambda\), we have
  \[i_*(a)=a\prod_{\gamma\in\Psi}(1-t_{-\gamma})=(-1)^{|\Psi|}aE_\Psi t_{-\sum_{\gamma\in\Psi}\gamma}\in\mathcal M(\mathcal Y).\]
  Since \(\mathcal M(\mathcal Y)\) is a right \(\C[\widehat W]\)-submodule, we have
  \[aE_\Psi=(-1)^{|\Psi|}i_*(a)t_{\sum_{\gamma\in\Psi}\gamma}\in\mathcal M(\mathcal Y).\]
  Thus \(\mathcal M_L(\mathcal Y_L)E_\Psi \subseteq\mathcal M(\mathcal Y)\).

  Finally, for \(\lambda\in\Gamma_L\) and \(S\subseteq\Psi\), we have
  \(\lambda+\sum_{\gamma\in S}\gamma\in\Gamma_L\) if and only if \(S=\varnothing.\)
  Thus, by the definition of \(p_L\), we have \(p_L(aE_\Psi)=a\) for $a\in\mathcal M_L$.
  It follows that
  \[\mathcal M_L(\mathcal Y_L)=p_L\bigl(\mathcal M_L(\mathcal Y_L)E_\Psi\bigr)\subseteq p_L\mathcal M(\mathcal Y).\]
  This completes the proof.
\end{proof}

\subsection{Proof of the orbit formula}\label{subsec:orbit-formula}
We first compute the orbit of the shortest representative \(g_n\) of \(Wy_n\).
The projection \(p_L\) and multiplication by \(E_\Psi\) in Lemma~\ref{lem:antispherical-restriction} give the two inclusions between orbit closures.
We then compare \(y_n\) with \(g_n\) and \(g_{n+1}\) in the left preorder.

Let \(\ell_L\) denote the length function of \(\widehat W(L)\) and let
\[\mathcal A_L=\{\xi\in\R Q^\vee:0<\langle\xi,\gamma^\vee\rangle<1\text{ for all }\gamma\in\Phi^+(L^\vee)\}\]
be its fundamental alcove.
Each alcove \(g\mathcal A\) of \(\widehat W\) is contained in a unique alcove \(u\mathcal A_L\) with \(u\in\widehat W(L)\).

\begin{proof}[Proof of Proposition~\ref{prop:far}]
  The case \(L=G\) is clear.
  Let \(b_0=x_L^{-1}x\) and \(\xi_0=(q/p)\bar\Lambda\in\overline{\mathcal A}\).
  Taking \(u=1\) in \eqref{eq:levi-weight} and using \eqref{eq:levels}, we see that the projection of \(b_0\xi_0\) to the \(i\)-th factor is \((q_i/p_i)\overline{\Lambda^{(i)}}\).
  Hence \(b_0\xi_0\in\overline{\mathcal A_L}\) and its stabilizer in \(\widehat W(L)\) is \(\prod_i W_{I_i}\).
  Thus \(y_L\) is longest in \(y_L\operatorname{Stab}_{\widehat W(L)}(b_0\xi_0)\).
  Define \(b_n:=y_L^{-1}y_n\in t_{-n\eta}b_0W_I\).
  For every positive affine root \(\beta\) of \(\widehat W(L)\), we have \((y_n^{-1}\beta)(\xi_0)=(y_L^{-1}\beta)(b_0\xi_0),\) since \(W_I\) fixes \(\xi_0\) and \(t_{-n\eta}\) fixes every Levi affine root.
  As \(y_n\) and \(y_L\) are the longest representatives of their respective cosets,
  \[y_n^{-1}\beta<0\quad\Longleftrightarrow\quad y_L^{-1}\beta<0.\]
  Hence \(b_n\mathcal A\subseteq\mathcal A_L\).

  Fix \(\xi\in\mathcal A\).
  For \(r\in\widehat W\), we have
  \[m(r):=\ell(\min Wr)=\sum_{\alpha\in\Phi^+(\Gdual)}\bigl\lfloor|\langle r\xi,\alpha^\vee\rangle|\bigr\rfloor.\]
  Let \(u\in{}^{J_L}\widehat W(L)\) with \(\ell_L(u)\le\ell_L(y_L)\), and let \(\lambda=\sum_{\beta\in S}\beta\) for \(S\subseteq\Psi\).
  For sufficiently large \(n\), we have
  \begin{equation}\label{eq:negative-pairing}
    \langle t_\lambda ur\xi,\gamma^\vee\rangle<0\qquad(r\in t_{-n\eta}b_0W_I,\ \gamma\in\Psi).
  \end{equation}
  Let \(u\in{}^{J_L}\widehat W(L)\).
  Since \(b_n\xi\in\mathcal A_L\) and \(u\) is shortest in \(W_Lu\), we have
  \[
    \begin{aligned}
      m(ub_n)&=\ell_L(u)+\sum_{\gamma\in\Psi}\bigl\lfloor|\langle ub_n\xi,\gamma^\vee\rangle|\bigr\rfloor\\
      &\ge\ell_L(u)+\sum_{\gamma\in\Psi}\bigl\lfloor-\langle ub_n\xi,\gamma^\vee\rangle\bigr\rfloor\\
      &=\ell_L(u)+m(b_n).
    \end{aligned}
  \]
  For the last equality, note that \(\operatorname{lin}(u)\Psi=\Psi\) and \(u(0)\in\Gamma_L\).
  Thus \(\langle u(0),\gamma^\vee\rangle\in\Z\) for \(\gamma\in\Psi\), and \(\sum_{\gamma\in\Psi}\langle u(0),\gamma^\vee\rangle=0\) since \(\sum_{\gamma\in\Psi}\gamma^\vee\) is \(W_L\)-invariant.
  Equality holds if \(\ell_L(u)\le\ell_L(y_L)\).
  Let \(v=w_0w_{0,L}\), where \(w_0\) and \(w_{0,L}\) are the longest elements of \(W\) and \(W_L\), respectively.
  Since \(y_L\) is shortest in \(W_Ly_L\) and \(y_n\mathcal A\subseteq y_L\mathcal A_L\), we have $\langle y_n\xi,\gamma^\vee\rangle>0$ if $\gamma\in\Phi^+(L^\vee)$, and $\langle y_n\xi,\gamma^\vee\rangle<0$ if $\gamma\in\Psi$.
  Let $g_n:=vy_n=\min Wy_n$.
  We have
  \[\ell(g_n)=\ell_L(y_L)+m(b_n).\]
  We first show that \(\OO_{g_n}=\Gdual\cdot\OO_{y_L}^L\).
  Let \(r<g_n\) with \(p_L(\pi_J(r b_n^{-1}))\ne0\).
  Then \(W r b_n^{-1}=W u\) for some \(u\in{}^{J_L}\widehat W(L)\), and
  \[\ell_L(u)+m(b_n)\le m(ub_n)=m(r)\le\ell(r)<\ell(g_n)=\ell_L(y_L)+m(b_n).\]
  Hence \(\ell_L(u)<\ell_L(y_L)\).
  Since \(g_n b_n^{-1}=v y_L\), expanding \(\underline H_{g_n}\) in the standard basis gives
  \[p_L\bigl(\pi_J(\underline H_{g_n})b_n^{-1}\bigr)=(-1)^{\ell(v)}\pi_{J_L}(y_L)+\sum_{\ell_L(u)<\ell_L(y_L)}c_u\pi_{J_L}(u).\]
  By Lemma~\ref{lem:antispherical-restriction}, $p_L\bigl(\pi_J(\underline H_{g_n})b_n^{-1}\bigr)\in\mathcal M_L(\overline{\OO_{g_n}}\cap\lfr^\vee)$.
  Since \(\ell_L(u)<\ell_L(y_L)\) for all \(u\) in the sum, the coefficient of \(\pi_{J_L}(\underline H_{y_L}^L)\) in the Kazhdan--Lusztig basis expansion remains \((-1)^{\ell(v)}\ne0\).
  Hence \(\OO_{y_L}^L\subseteq\overline{\OO_{g_n}}\cap\lfr^\vee,\) and therefore \(\Gdual\cdot\OO_{y_L}^L\le\OO_{g_n}\).

  Conversely, we have
  \[\pi_{J_L}(\underline H_{y_L}^L)E_\Psi b_n=(-1)^{\ell(v)}\pi_J(g_n)+\sum_{\ell(r)<\ell(g_n)}a_r\pi_J(r).\]
  In fact, since \(E_\Psi\) commutes with \(\widehat W(L)\), expanding \(\pi_{J_L}(\underline H_{y_L}^L)\) in the standard basis gives terms of the form \(\pi_J(t_\lambda ub_n)\),
  where \(u=y_L\) or \(\ell_L(u)<\ell_L(y_L)\), and \(\lambda=\sum_{\gamma\in S}\gamma\) for \(S\subseteq\Psi\).
  If \(S\ne\varnothing\), choose \(w\in W\) such that \(wt_\lambda ub_n\xi\) is dominant.
  By our choice of \(n\), \(w\gamma<0\) for every \(\gamma\in S\).
  Hence
  \[m(t_\lambda ub_n)\le m(ub_n)+\Big\langle w\lambda,\sum_{\alpha>0}\alpha^\vee\Big\rangle<m(ub_n)\le\ell(g_n).\]
  If \(S=\varnothing\), then \(m(ub_n)=\ell_L(u)+m(b_n)\le\ell(g_n),\) with equality only if \(u=y_L\).
  In this case, $\pi_J(y_Lb_n)=\pi_J(y_n)=(-1)^{\ell(v)}\pi_J(g_n).$
  By Lemma~\ref{lem:antispherical-restriction},
  \[\pi_{J_L}(\underline H_{y_L}^L)E_\Psi b_n\in\mathcal M(\overline{\Gdual\cdot\OO_{y_L}^L}).\]
  Since \(\ell(r)<\ell(g_n)\) for all \(r\) in the sum, the coefficient of \(\pi_J(\underline H_{g_n})\) in the Kazhdan--Lusztig basis expansion remains \((-1)^{\ell(v)}\ne0\).
  Hence \(\OO_{g_n}\subseteq\overline{\Gdual\cdot\OO_{y_L}^L},\) and therefore \(\OO_{g_n}\le\Gdual\cdot\OO_{y_L}^L\).

  Finally, taking \(u=y_L\) and \(S=\varnothing\) in \eqref{eq:negative-pairing}, we obtain
  \[\langle r\xi,\gamma^\vee\rangle<0\qquad(r\in y_nW_I,\ \gamma\in\Psi).\]
  By our choice of $\eta$,
  \[\ell(t_{-\eta}r)=\ell(t_{-\eta})+\ell(r)\qquad(r\in y_nW_I).\]
  Hence \(y_{n+1}=t_{-\eta}y_n\).
  As \(\langle\eta,\gamma^\vee\rangle\ge1\) for \(\gamma\in\Psi\), we have \(vt_{-\eta}=\min Wt_{-\eta}\).
  Since \(g_n=vy_n=\min Wy_n\), it follows that
  \[
    \begin{aligned}
      \ell(g_{n+1})&=\ell(y_{n+1})-\ell(v)\\
      &=\ell(vt_{-\eta})+\ell(y_n),\\
      \ell(y_n)&=\ell(v^{-1})+\ell(g_n).
    \end{aligned}
  \]
  Recall that \(\ell(aw)=\ell(a)+\ell(w)\) implies \(aw\preceq_L w\) by the Kazhdan--Lusztig multiplication formula.
  Applying this to
  \[g_{n+1}=(vt_{-\eta})y_n,\qquad y_n=v^{-1}g_n,\]
  we obtain \(g_{n+1}\preceq_L y_n\preceq_L g_n\).
  By Theorem~\ref{thm:cell-orbit},
  \[\Gdual\cdot\OO_{y_L}^L=\OO_{g_{n+1}}\le\OO_{y_n}\le\OO_{g_n}=\Gdual\cdot\OO_{y_L}^L.\qedhere\]
\end{proof}

\subsection{Semisimple elements in the associated variety}\label{subsec:semisimple-support}
We now apply Proposition~\ref{prop:far} to the vacuum label \(x_L\).

\begin{proposition}\label{prop:centre}
  If \(L\subseteq G\) is a Levi subgroup and \(\Gdual\cdot\OO_{\mathbf c_0}^L=\OO_{\mathbf c_0}\), then \(\zf(\lfr)\subseteq X_{L_k(\g)}\).
\end{proposition}

\begin{proof}
  Since \(\Gdual\cdot\OO_{\mathbf c_0}^L\) depends only on the \(G\)-conjugacy class of \(L\) and \(X_{L_k(\g)}\) is \(G\)-stable, it suffices to consider standard Levi subgroups.
  The case \(L=G\) follows from \(0\in X_{L_k(\g)}\).
  Otherwise, fix \(\eta\in\Gamma\cap\zf(\lfr)\) as in Section~\ref{sec:motion} and take \(y_L=x_L\).

  By Proposition~\ref{prop:far}, there exists \(n_0\) such that for all $n\geq n_0$
  \[\OO_{y_n}=\Gdual\cdot\OO_{\mathbf c_0}^L=\OO_{\mathbf c_0}=\OO_{w_I}.\]
  Since \(y_n\) is longest in \(y_nW_I\), we have \(y_n\preceq_L w_I\).
  As \(y_n\sim_{LR}w_I\), we must have $a(y_n)=a(w_I)$, where $a$ is Lusztig's $a$-function.
  Hence \(y_n\sim_L w_I\sim_L x.\)
  By Lemma~\ref{lem:motion-order}(ii), \(L_{y_n}\) is a weak \(L_k(\g)\)-module.
  By Section~\ref{subsec:bottom} and \eqref{eq:motion-label}, its top space \(M_n\) with respect to \(-D\) is a simple \(\g\)-module of highest weight \(-(p/q)n\eta\).

  Set
  \[I_*=\bigcap_{n\ge n_0}\operatorname{Ann}_{U(\g)}M_n.\]
  Applying Lemma~\ref{lem:mode-symbol} with \(x'=0\) to the family \(\{L_{y_n}\}_{n\ge n_0}\), we obtain $\mathcal V(\operatorname{gr}I_*)\subseteq X_{L_k(\g)}.$

  Let \(u\in I_*\) have PBW degree \(d\) and principal symbol \(\sigma(u)\), and let \(v_n\) be a highest weight vector of \(M_n\).
  Writing \(u\) in the PBW order \(\mathfrak n_-,\frakh,\mathfrak n_+\), we see that the coefficient of \(v_n\) in \(uv_n\) is a polynomial in \(n\) whose degree-\(d\) term is \(\left(-\frac pq\right)^d\sigma(u)(\eta)n^d.\)
  Since \(uv_n=0\) for all \(n\ge n_0\), we have \(\sigma(u)(\eta)=0\).
  Hence
  \[\eta\in\mathcal V(\operatorname{gr}I_*)\subseteq X_{L_k(\g)}.\]
  Since the fundamental coweights \(\varpi_j^\vee\), \(j\in J\setminus J_L\), form a basis of \(\zf(\lfr)\), the elements
  \[\eta=\sum_{j\in J\setminus J_L}N_j\varpi_j^\vee,\qquad N_j\in\Z_{>0},\quad N_j\varpi_j^\vee\in\Gamma,\]
  form a Zariski dense subset of \(\zf(\lfr)\).
  As \(X_{L_k(\g)}\) is closed, we conclude that \(\zf(\lfr)\subseteq X_{L_k(\g)}\).
\end{proof}

\subsection{Translation into the vacuum cell}\label{subsec:levi-criterion}
Fix a standard Levi subgroup \(L\) and let \(P=L\ltimes U\).
Let \(B_L\) and \(\mathcal F_L\) be as in Section~\ref{subsec:levi-quotient}.
For each \(y_L\in X_L\), fix \(\eta\) as in Section~\ref{sec:motion} and let \(y_n\) be the translates of \(y_L\) defined there.

\begin{proposition}\label{prop:motion}
  For every simple subquotient \(L_{y_L}^{\lfr}\) of \(B_L\), we have \(y_n\sim_L x\) for all sufficiently large \(n\).
\end{proposition}

\begin{proof}
  Since \(y_n\) is longest in \(y_nW_I\), we have \(y_n\preceq_L w_I\sim_L x\) by \eqref{eq:vac-cell}.
  Thus, by Lemma~\ref{lem:motion-order}(i), it suffices to show that \(L_{y_n}\) is a simple subquotient of \(T_{t_{-n\eta}}L_x\) for all sufficiently large \(n\).

  Regard \(L_{y_L}^{\lfr}\) as a submodule of a quotient \(C\) of \(B_L\), and let \(v\) be a highest weight vector of \(L_{y_L}^{\lfr}\) of conformal weight \(d\).
  Set \(E=\mathcal F_L\otimes C\).
  By Theorem~\ref{prop:actual}, the Wakimoto homomorphism induces a homomorphism of \(\gh\)-modules
  \[\varphi\colon L_x\longrightarrow\mathcal F_L\otimes B_L\longrightarrow E.\]
  For \(h\in\frakh\), we have
  \[X_h=-\sum_\beta\beta(h)\gamma_\beta\partial_{\gamma_\beta},\qquad \mathcal J_h=j_h-\sum_\beta\beta(h):p_\beta\gamma_\beta:.\]
  Hence
  \[[h(0),\gamma_\beta(z)]=-\beta(h)\gamma_\beta(z),\qquad [h(0),p_\beta(z)]=\beta(h)p_\beta(z).\]
  It follows that the weights of \(E\) lie in \(k\Lambda_0-\widehat Q_+\).
  By the PBW theorem, each graded component of \(E\) is generated over \(\C[U]\) by finitely many weight vectors.
  Since all roots in \(\Phi(\mathfrak u)\) are positive, only finitely many monomials in the \(\gamma_\beta\) have any given weight.
  Hence every weight space of \(E\) is finite-dimensional, and \(E\in\mathcal O\).
  By \eqref{eq:parabolic-current}, \(\vac\otimes v\) is a highest weight vector of weight \(\lambda=k\Lambda_0+\mu_{y_L}^{\lfr}-d\delta.\)
  Choose \(n\) sufficiently large that \(n\beta(\eta)\ge d\) for all \(\beta\in\Phi(\mathfrak u)\).
  Then
  \[\mathfrak n_{t_{-n\eta}}=\widehat{\mathfrak n}_-\cap t_{n\eta}\widehat{\mathfrak n}_+=\bigoplus_{\beta\in\Phi(\mathfrak u)}\bigoplus_{j=1}^{n\beta(\eta)}\g_\beta t^{-j}.\]
  Write \(v=A\vac_C\), where \(\vac_C\) is the image of the vacuum in \(C\) and \(A\in U(t^{-1}[\lfr,\lfr][t^{-1}])\) is homogeneous of degree \(d\).
  We first show that \(E\) is free over \(U(\mathfrak n_{t_{-n\eta}})\) and that
  \begin{equation}\label{eq:coinvariant-vector}
    \varphi(A\vac)\equiv\vac\otimes v\not\equiv0\pmod{\mathfrak n_{t_{-n\eta}}E}.
  \end{equation}
  Consider the increasing filtration of \(\mathcal D^{\rm ch}(U)\) given by
  \[F_m\mathcal D^{\rm ch}(U)=\operatorname{span}_{\C}\left\{:\prod_{i=1}^s\partial^{a_i}p_{\beta_i}\prod_{j=1}^t\partial^{b_j}\gamma_{\alpha_j}:\,\middle|\,0\le s\le m,\ t\ge0\right\},\qquad m\ge0,\]
  where \(a_i,b_j\ge0\) and \(\alpha_j,\beta_i\in\Phi(\mathfrak u)\).
  By \eqref{eq:parabolic-current}, the symbols of the currents \(\mathcal J_{V_\beta}\) are \(\sum_\alpha p_\alpha X_{V_\beta}^\alpha.\)
  Since the \(X_{V_\beta}\) form a basis of the \(\C[U]\)-module of vector fields on \(U\), the matrix \((X_{V_\beta}^\alpha)_{\beta,\alpha}\) is invertible over \(\C[U]\).
  Hence the symbols \(\sigma(\mathcal J_{V_\beta})\) together with the \(\gamma_\beta\) freely generate \(\operatorname{gr}\mathcal D^{\rm ch}(U)\) as a differential algebra.
  Order the \(V_\beta(-j)\), \(j>0\), so that those belonging to \(\mathfrak n_{t_{-n\eta}}\) come first.
  Since \(V_\beta(-j)\) induces multiplication by \(\frac{1}{(j-1)!}\partial^{j-1} \sigma(\mathcal J_{V_\beta})\) on \(\operatorname{gr}\mathcal D^{\rm ch}(U)\),
  the PBW theorem implies that \(\mathcal D^{\rm ch}(U)\) is free over \(U(\mathfrak n_{t_{-n\eta}})\)
  with basis consisting of ordered monomials in the \(V_\beta(-j)\), \(j>n\beta(\eta)\), applied to monomials in the \(\partial^r\gamma_\beta\), \(r\ge0\).
  Since \(\mathfrak n_{t_{-n\eta}}\) acts only on \(\mathcal D^{\rm ch}(U)\), it follows that \(E\) is also free over \(U(\mathfrak n_{t_{-n\eta}})\) and \(\vac\otimes v\notin\mathfrak n_{t_{-n\eta}}E\).

  By our choice of \(n\), every basis vector above of conformal weight at most \(d\) is a monomial in the \(\partial^r\gamma_\beta\).
  Since each \(\partial^r\gamma_\beta\) has \(\eta(0)\)-weight \(-\beta(\eta)<0\), we obtain
  \[\bigoplus_{j=1}^d\mathcal D^{\rm ch}(U)_j^{\eta(0)=0}\subset\mathfrak n_{t_{-n\eta}}\mathcal D^{\rm ch}(U).\]
  For \(a\in[\lfr,\lfr]\), we have \((\Ad(g_-)a)_{\lfr}=a\) and \([\eta,a]=0\).
  Hence, by \eqref{eq:parabolic-current}, the action of \(a(-j)\), \(j>0\), on \(E\) differs from its action on \(C\) by an operator on \(\mathcal D^{\rm ch}(U)\) that raises conformal weight by \(j\) and commutes with \(\eta(0)\).

  In the expansion of \(\varphi(A\vac)\), the terms in which all modes act on \(C\) sum to \(\vac\otimes A\vac_C=\vac\otimes v\).
  In every other term, the \(\mathcal D^{\rm ch}(U)\)-factor has conformal weight between \(1\) and \(d\) and \(\eta(0)\)-weight zero.
  The preceding inclusion therefore gives
  \[\varphi(A\vac)-\vac\otimes v\in\mathfrak n_{t_{-n\eta}}E,\]
  proving \eqref{eq:coinvariant-vector}.

  We now apply the twisting functor \(T_{t_{-n\eta}}\).
  By \cite[(20)]{AraBGG}, for \(M\in\mathcal O\) we have a natural map
  \[M/\mathfrak n_{t_{-n\eta}}M\longrightarrow T_{t_{-n\eta}}M\]
  induced by the dual of the canonical projection \(U(\mathfrak n_{t_{-n\eta}})\to\C\).
  This map is injective whenever \(M\) is free over \(U(\mathfrak n_{t_{-n\eta}})\).
  Hence, by naturality and \eqref{eq:coinvariant-vector}, the class of \(\vac\otimes v\) maps to a nonzero vector in \(\operatorname{Im}(T_{t_{-n\eta}}\varphi)\).

  Applying \(T_{t_{-n\eta}}\) to the homomorphism \(M(\lambda)\to E\) sending the highest weight vector to \(\vac\otimes v\),
  we see from \cite[(22)]{AraBGG} that this nonzero vector is a highest weight vector of weight \(t_{-n\eta}(\lambda+\widehat\rho)-\widehat\rho\).
  Thus the simple quotient \(L_b\) of the submodule it generates is a subquotient of \(T_{t_{-n\eta}}L_x\).

  By \eqref{eq:finite-part-action} and \eqref{eq:motion-label}, \(\mu_b=\mu_{y_L}^{\lfr}-\frac pq n\eta=\mu_{y_n}.\)
  Hence \(b\Lambda=y_n\Lambda\) by \eqref{eq:highest-weights}.
  Since both labels are longest in their right \(W_I\)-cosets, we conclude that \(b=y_n\), as required.
\end{proof}

\begin{proof}[Proof of Theorem~\ref{thm:purity}]
  Fix a standard Levi subgroup \(L\subseteq G\) with Lie algebra \(\lfr\).
  Suppose \(B_L\ne0\), and let \(L_{y_L}^{\lfr}\) be a simple subquotient of \(B_L\).
  By Section~\ref{subsec:levi-labels}, we have \(y_L\in X_L\).
  Hence Propositions~\ref{prop:far} and~\ref{prop:motion} give
  \[\Gdual\cdot\OO_{y_L}^L=\OO_{y_n}=\OO_{\mathbf c_0}\qquad(n\gg0).\]
  Since \(B_L\) is a nonzero quotient of \(V_L\), its unique simple quotient is \(L_{x_L}^{\lfr}\).
  Taking \(y_L=x_L\), we obtain \(\Gdual\cdot\OO_{\mathbf c_0}^L =\OO_{\mathbf c_0}.\)
  Thus, by \eqref{eq:open}, \(\OO_{y_L}^L \subseteq \OO_{\mathbf c_0}\cap\lfr^\vee =\OO_{\mathbf c_0}^L.\)
  Since both \(\OO_{y_L}^L\) and \(\OO_{\mathbf c_0}^L\) are \(L^\vee\)-orbits, we have \(\OO_{y_L}^L=\OO_{\mathbf c_0}^L\).
  Conversely, suppose that \(\Gdual\cdot\OO_{\mathbf c_0}^L=\OO_{\mathbf c_0}\).
  For any \(s\in\zf(\lfr)^{\mathrm{reg}}\), Proposition~\ref{prop:centre} gives \(s\in X_{L_k(\g)}\).
  Hence \(B_L\ne0\) by \eqref{eq:actual-nonzero}.

  By \eqref{eq:actual-fibre}, \eqref{eq:actual-nonzero} and \eqref{eq:fibre}, for \(s\in\zf(\lfr)^{\mathrm{reg}}\) we have
  \[X_{L_k(\g)}(s)\ne\varnothing\iff B_L\ne0\iff \Gdual\cdot\OO_{\mathbf c_0}^L=\OO_{\mathbf c_0}\iff Y(s)\ne\varnothing.\]
  Each fibre is nonempty if and only if the corresponding variety contains \(s\).
  Since every semisimple element is conjugate to one with standard centralizer, the semisimple loci coincide.
\end{proof}

\section{Equality of the nonempty fibres}\label{sec:nil-support}
By Theorem~\ref{thm:purity}, the fibres of \(X_{L_k(\g)}\) and \(Y\) are nonempty over the same semisimple elements.
We now compute these fibres.

\begin{theorem}\label{thm:fibres}
  Let \(s\in X_{L_k(\g)}\) be semisimple.
  Let \(\lfr_i\) be the simple ideals of \([\lfr_s,\lfr_s]\) and \(k_i\) the levels given by \eqref{eq:levels}.
  Then
  \[X_{L_k(\g)}(s)=\prod_i\bigl(X_{L_{k_i}(\lfr_i)}\cap\NN(\lfr_i)\bigr)=\overline{d_{L_s}(\OO_{\mathbf c_0}^{L_s})}=Y(s).\]
\end{theorem}

By \eqref{eq:actual-fibre} we need to compute \(X_{B_{L_s}}\cap\NN(\lfr_s)\) when \(L_s\) is standard.
We first treat graded quotients for a simple Lie algebra and then apply the result to each simple factor of \([\lfr_s,\lfr_s]\) in Section~\ref{subsec:levi-nil}.

\subsection{A cell criterion for the nilpotent locus}\label{sec:up}
Let \(V\) be a nonzero graded quotient of \(V^k(\g)\).
We combine Drinfeld--Sokolov reduction with the construction of Section~\ref{sec:weak-modules} to compute \(X_V\cap\NN(\g)\) from the two-sided cells of the simple \(\gh\)-subquotients of \(V\).
For \(L_k(\g)\) we obtain a single orbit closure.
For \(f\in\NN(\g)\) we use the notation of Section~\ref{subsec:dynkin-cell}, in particular \(x_f=h_f/2\) and \(z_f=w_f^0w_f\).
Write \(L_y\prec V\) if \(L_y\) is a simple \(\gh\)-subquotient of \(V\).
Each such subquotient lies in the vacuum block and is locally finite over \(\g\), so \(y\in X\).

\begin{samepage}
\begin{theorem}\label{thm:cell-lower}
  For every \(f\in\NN(\g)\), the following conditions are equivalent.
  \begin{enumerate}
    \item[(i)] \(f\in X_V\).
    \item[(ii)] There exists \(y\in X\) such that \(L_y\prec V\) and \(y\preceq_{LR}z_f\).
  \end{enumerate}
  Consequently,
  \begin{equation}\label{eq:orbit-union}
    X_V\cap\NN(\g)=\bigcup_{L_y\prec V}\overline{d_G(\OO_y)},
  \end{equation}
  a union of finitely many distinct orbit closures.
\end{theorem}
\end{samepage}

We prove \textup{(i)} \(\Rightarrow\) \textup{(ii)} in Section~\ref{subsec:ds} and \textup{(ii)} \(\Rightarrow\) \textup{(i)} in Sections~\ref{subsec:construct-weak} and~\ref{subsec:bottom-orbit}.

\begin{proof}[Deduction of \eqref{eq:orbit-union} from the cell criterion]
  For a fixed label \(y\), Theorem~\ref{thm:cell-orbit}, Lemma~\ref{lem:grading-orbit} and the adjunction \eqref{eq:cover-adjunction} give
  \[y\preceq_{LR}z_f\quad\Longleftrightarrow\quad \OO_y\le d_{\Gdual}(G\cdot f)\quad\Longleftrightarrow\quad G\cdot f\le d_G(\OO_y).\]
  Taking the union over \(L_y\prec V\) and using the equivalence of \textup{(i)} and \textup{(ii)} gives \eqref{eq:orbit-union}.
  Only finitely many distinct terms occur since \(\gdual\) has finitely many nilpotent orbits.
\end{proof}

\begin{samepage}
\begin{corollary}\label{cor:nil}
  With the notation of Theorem~\ref{thm:main}, we have
  \[X_{L_k(\g)}\cap\NN(\g)=\overline{d_G(\OO_{\mathbf c_0})}=\overline{\Ind_L^G d_L(\OO_L^\circ)}.\]
\end{corollary}
\end{samepage}

\begin{proof}
  Since \(L_k(\g)=L_x\), only the vacuum label \(x\) occurs, and \(\OO_x=\OO_{\mathbf c_0}\) by \eqref{eq:vac-cell}.
  For \(f\in\NN(\g)\), Theorem~\ref{thm:cell-lower} gives \(f\in X_{L_k(\g)}\iff x\preceq_{LR}z_f\).
  The first equality follows from \eqref{eq:orbit-union}.
  The second follows from \eqref{eq:ind-cover} and \(\Gdual\cdot\OO_L^\circ=\OO_{\mathbf c_0}\).
\end{proof}

\subsection{Drinfeld--Sokolov reduction}\label{subsec:ds}
We return to an arbitrary nonzero graded quotient \(V\) and prove \textup{(i)} \(\Rightarrow\) \textup{(ii)} in Theorem~\ref{thm:cell-lower}.
Let \(H_f^0\) denote \emph{quantum Drinfeld--Sokolov reduction} for the Dynkin grading, with \(H_0^0\) the identity functor.

The quotient \(V\) is generated by the vacuum and its nonnegative \(-D\)-grading has finite-dimensional components.
Thus \(V\) is a finitely generated object of \(\mathrm{KL}_k\) in the sense of \cite[\S2.6]{arakawa2015}.
Since \(X_V\) is closed and \(G\)-stable, Arakawa's nonvanishing criterion \cite[Proposition~4.6.2]{arakawa2015} gives
\begin{equation}\label{eq:ds-nonvanishing}
  f\in X_V\quad\Longleftrightarrow\quad H_f^0(V)\ne0.
\end{equation}
For \(f=0\) this follows directly from homogeneity and \(V\ne0\).

Define a linear functional \(\Psi_V\) on \(\C[\widehat W]\) by
\[\Psi_V(\underline H_y)=[V:L_y]\quad(y\in X),\qquad \Psi_V(\underline H_y)=0\quad(y\notin X).\]
The nonnegative integral Sugawara grading of \(V\) has finite-dimensional \(\g\)-modules in each degree.
Thus the multiplicities are well defined in every finite range of degrees by \cite[Lemma~4.4]{ADS}.

Set \(\mathcal W^k=H_f^0(V^k(\g))\) and use \(\grvar\) for the conformal grading variable.
For \(w\in\widehat W\) and \(\xi\in\frakh^*\), put
\[A_V(w)=\Psi_V(w \underline H_{w_I}),\qquad P_0(\xi)=\prod_{\alpha\in \Phi_0^+}(\xi,\alpha).\]
Write \(E_f(w)\) for the degree of \(w\Lambda-\widehat\rho\) relative to the vacuum in the grading by \(-D-x_f(0)\).
By \eqref{eq:highest-weights},
\begin{align*}
  E_f(w)&=\langle x\Lambda-w\Lambda,D+x_f\rangle=qd_w-(\mu_w,x_f)\\
  &=\frac{q}{2p}\left(\|\overline{w\Lambda}-(p/q)x_f\|^2-\|\rho-(p/q)x_f\|^2\right).
\end{align*}
Both \(A_V(w)\) and \(E_f(w)\) depend only on \(wW_I\).
By the norm formula and discreteness of the translation lattice, only finitely many such cosets satisfy \(E_f(w)\le C\) for any fixed \(C\in\R\).

\begin{lemma}\label{lem:ds-coefficient}
  The degree-zero terms satisfy
  \begin{equation}\label{eq:ds-point}
    \sum_{\substack{wW_I\in\widehat W/W_I\\ E_f(w)=0}}A_V(w)P_0(\overline{w\Lambda})=|W_{\Phi_0}|P_0(\rho)\,\indic{f\in X_V}.
  \end{equation}
\end{lemma}

\begin{proof}
  In the degree completion, expand \(\operatorname{ch}V\) in parabolic Verma characters by iterating \cite[(4.4)]{ADS}.
  By \eqref{eq:coset}, additivity and the Weyl character formula,
  \[A_V(w)=[e^{w\Lambda}](\widehat D\,\operatorname{ch}V),\qquad \widehat D\,\operatorname{ch}\Delta_u=\sum_{\sigma\in W}\det(\sigma)e^{\sigma u\Lambda}.\]
  Thus \(\operatorname{ch}V=\sum_{u\in X}A_V(u)\operatorname{ch}\Delta_u\).
  We reduce this expansion term by term and specialize the Weyl alternants as in \cite[(4.3), Proposition~4.3 and the proof of (16.2) in \S16.2]{ADS}.
  Grouping terms by \(wW_I=\sigma uW_I\) gives
  \[\sum_{wW_I\in\widehat W/W_I}A_V(w)P_0(\overline{w\Lambda})\grvar^{E_f(w)}=\frac{\operatorname{ch}H_f^0(V)}{\operatorname{ch}\mathcal W^k}\sum_{\sigma\in W}\det(\sigma)P_0(\sigma\rho)\grvar^{(\rho-\sigma\rho,x_f)}.\]
  Since \(x_f\) is dominant, the sum on the right has no negative powers, and only \(\sigma\in W_{\Phi_0}\) contribute to its constant term \(|W_{\Phi_0}|P_0(\rho)\).

  By exactness \cite[Theorem~4.5.7]{arakawa2015}, \(H_f^0(V)\) is a graded quotient of \(\mathcal W^k\).
  By \eqref{eq:ds-nonvanishing}, it is nonzero precisely when \(f\in X_V\).
  By \cite[Theorem~4.1(a)--(b) and corrigendum]{KW}, \(\mathcal W^k\) has strong generators of weights \(1-j\), where \(j\le0\) runs over the \(\ad x_f\)-degrees in \(\ker(\ad f)\).
  Thus \(\mathcal W^k\) is nonnegatively graded with \(\mathcal W^k_0=\C\vac\), so the character ratio has no negative powers and has constant term \(\indic{f\in X_V}\).
  Taking constant terms gives \eqref{eq:ds-point}.
\end{proof}

\begin{proof}[Proof of \textup{(i)} \(\Rightarrow\) \textup{(ii)} in Theorem~\ref{thm:cell-lower}]
  If \(f=0\), then \(z_f=1\) and \(y\preceq_{LR}1\) for every \(y\), so we may take the vacuum label \(x\).
  Suppose \(f\ne0\) and \(f\in X_V\).
  For \(s\in W_f\), the element \(r^{-1}sr\) fixes \(x_f\).
  Hence \eqref{eq:finite-part-action} gives
  \[\overline{r^{-1}srw\Lambda}-(p/q)x_f=\operatorname{lin}(r)^{-1}\operatorname{lin}(s)\operatorname{lin}(r)\bigl(\overline{w\Lambda}-(p/q)x_f\bigr).\]
  Thus \(E_f(r^{-1}srw)=E_f(w)\), and \(wW_I\mapsto r^{-1}srwW_I\) permutes the cosets in \eqref{eq:ds-point}.
  For each \(s\in W_f\), make this change of variables in \eqref{eq:ds-point} and sum over \(s\).
  Since the right-hand side is \(|W_f|\,|W_{\Phi_0}|P_0(\rho)\ne0\), there exists \(w\in\widehat W\) with \(E_f(w)=0\) such that
  \[\sum_{s\in W_f} A_V(r^{-1}srw)\,P_0(\overline{r^{-1}srw\Lambda})\ne0.\]
  Set
  \[\xi=\operatorname{lin}(r)\bigl(\overline{w\Lambda}-(p/q)x_f\bigr),\qquad P(\eta)=\prod_{\alpha\in\Phi_0^+}(\eta,\operatorname{lin}(r)\alpha).\]
  Since \(\alpha(x_f)=0\) for \(\alpha\in\Phi_0\), we have \(P_0(\overline{r^{-1}srw\Lambda})=P\bigl(\operatorname{lin}(s)\xi\bigr)\).
  Put \(B=\sum_{s\in W_f}P\bigl(\operatorname{lin}(s)\xi\bigr)s\).
  By the definition of \(A_V\), we can rewrite the above inequality as
  \[\Psi_V(r^{-1}Brw\underline H_{w_I})\ne0.\]
  We now show that \(\C[W_f]B\simeq\sigma_f\).
  For \(s\in W_f\), set \((s\cdot Q)(\eta)=Q\bigl(\operatorname{lin}(s)^{-1}\eta\bigr)\).
  Since \(W_f^0=rW_{\Phi_0}r^{-1}\), we have
  \[P\bigl(\operatorname{lin}(s)\eta\bigr)=\sgn_{W_f^0}(s)P(\eta)\quad(s\in W_f^0),\qquad \deg P=|\Phi_0^+|=\ell(w_f^0).\]
  By Macdonald's construction \cite{Macdonald},
  \[\C[W_f]P\simeq j_{W_f^0}^{W_f}\sgn_{W_f^0}=\sigma_f.\]
  The map
  \[\C[W_f]P\longrightarrow\C[W_f],\qquad Q\longmapsto\sum_{s\in W_f}Q\bigl(\operatorname{lin}(s)\xi\bigr)s\]
  is \(W_f\)-equivariant and sends \(P\) to \(B\ne0\).
  Hence \(\C[W_f]B\simeq\sigma_f\).

  Consider the cell preorders on \(W_f\).
  By Lemma~\ref{lem:grading-orbit} and the sign convention in Section~\ref{subsec:cells}, \(\sigma_f\otimes\sgn_{W_f}\) occurs in \([u]_L\otimes\sgn_{W_f}\) for some \(u\sim_{LR}z_f\).
  Thus \(\sigma_f\) occurs in \([u]_L\).
  As \(d\preceq_L u\) implies \(d\preceq_{LR}z_f\), the left cell module \([u]_L\) is a subquotient of the two-sided ideal
  \[I_{\le z_f}=\operatorname{span}_{\C}\{\underline H_d:d\preceq_{LR}z_f\}.\]
  Hence \(\sigma_f\) occurs in \(I_{\le z_f}\).
  Since \(\C[W_f]\) is semisimple, this two-sided ideal contains the entire \(\sigma_f\)-isotypic component.
  It follows that
  \[\C[W_f]B\subseteq\C[W_f]_{\sigma_f}\subseteq I_{\le z_f},\qquad B=\sum_{d\preceq_{LR}z_f} b_d\underline H_d.\]

  The standard parabolic inclusion \(W_f\subseteq\widehat W\) preserves the Kazhdan--Lusztig basis and the two-sided preorder.
  Hence
  \[r^{-1}Brw\underline H_{w_I}=\sum_{y\preceq_{LR}z_f}c_y\underline H_y,\qquad 0\ne\Psi_V(r^{-1}Brw\underline H_{w_I})=\sum_{\substack{y\in X\\y\preceq_{LR}z_f}}c_y[V:L_y].\]
  Thus \(L_y\prec V\) for some \(y\in X\) with \(y\preceq_{LR}z_f\).
\end{proof}

\subsection{From the two-sided preorder to a weak module}\label{subsec:construct-weak}
Suppose that \(L_y\prec V\) and \(y\preceq_{LR}z_f\).
We first show that there exists \(b\in\widehat W\) such that
\[y\preceq_L b\preceq_R z_f,\qquad b\text{ is the longest element of }bW_I.\]
We use the first inequality to show that \(L_b\) is a weak \(V\)-module.
In Section~\ref{subsec:bottom-orbit} we use the second to show that \(f\) lies in the annihilator variety of the top space of a twist of \(L_b\).

By Section~\ref{subsec:cells} and positivity of the structure constants, we can choose \(a,h\in\widehat W\) with \(D_y(\underline H_a\underline H_{z_f}\underline H_h)>0\).
Write
\[\underline H_{z_f}\underline H_h\underline H_{w_I}=\sum_{b\preceq_R z_f}c_b\underline H_b.\]
By \eqref{eq:right-invariants}, \(c_b\ne0\) only if \(b\) is longest in \(bW_I\).
Since \(y\) is longest in \(yW_I\), we have \(\underline H_y\underline H_{w_I}=|W_I|\underline H_y\).
By positivity,
\begin{align*}
  \sum_{b\preceq_R z_f}c_bD_y(\underline H_a\underline H_b)
  &=D_y(\underline H_a\underline H_{z_f}\underline H_h\underline H_{w_I})\\
  &\ge |W_I|D_y(\underline H_a\underline H_{z_f}\underline H_h)>0.
\end{align*}
Thus \(D_y(\underline H_a\underline H_b)>0\) for some \(b\) with \(c_b>0\), so \(y\preceq_L b\).

Since \(L_y\prec V\), Lemma~\ref{lem:weak-twists} with \(w=1\) shows that \(L_y\) is a weak \(V\)-module.
As \(y\preceq_L b\), so is \(L_b\) by Lemma~\ref{lem:motion-order}\textup{(ii)}.

Choose \(w\in W_{\rm aff}\) such that \(w^{-1}\mathcal A_{\rm aff}\) contains the point \eqref{eq:dynkin-perturbation} for all sufficiently small \(\epsilon>0\).
Then \(x_f\) is in the closure of this alcove.
Since every reflecting hyperplane of \(\widehat W\) is a reflecting hyperplane of \(W_{\rm aff}\), \(w^{-1}\mathcal A_{\rm aff}\subseteq r^{-1}\mathcal A\).
Thus \(v=wr^{-1}\) satisfies \(v^{-1}\mathcal A_{\rm aff}\subseteq\mathcal A\) and sends positive integral roots to positive affine roots.
By Lemmas~\ref{lem:weak-twists} and~\ref{lem:integral-twists}\textup{(i)}, we obtain the weak \(V\)-module
\[T_vL_b\simeq L(v,b)=L(vb\Lambda-\widehat\rho).\]

\subsection{The annihilator variety of the top space}\label{subsec:bottom-orbit}
We apply Section~\ref{subsec:bottom} with \(x'=wx_f\in\overline{\mathcal A_{\rm aff}}\), where \(w=vr\) is as in Section~\ref{subsec:construct-weak}.
Put
\[\mathfrak a=\bigoplus_{j\in\Z}\g_j(x_f),\qquad \mathfrak a'=\bigoplus_{j\in\Z}\g_j(x'),\qquad R'=-D-x'(0).\]
Since \(w\in W_{\rm aff}\), we have \(x'-\operatorname{lin}(w)x_f\in Q^\vee\).
Hence
\[\beta(x_f)\in\Z\quad\Longleftrightarrow\quad (\operatorname{lin}(w)\beta)(x')\in\Z\qquad(\beta\in\Phi).\]
Thus a representative of \(\operatorname{lin}(w)\) in \(G\) identifies \(\mathfrak a\) with \(\mathfrak a'\).
The positive affine roots vanishing at \(x'\) determine the positive roots of \(\mathfrak a'\).
Under the above identification, the corresponding positive roots of \(\mathfrak a\) are \(\Phi_0^+\cup\{\beta\in\Phi_f^{(1)}:\beta(x_f)<0\}\).
Write \(\rho_{\Phi_f^{(1)}}\) for the half-sum of these roots.
On \(\Phi_f^{(q)}\), this choice agrees with that in Section~\ref{subsec:dynkin-cell}.

For \(b\) longest in \(bW_I\), let \(U_b\) be the top space of \(L(v,b)\) with respect to \(R'\).
By Section~\ref{subsec:bottom}, \(U_b\) is a simple \(\mathfrak a'\)-module.
We also view it as an \(\mathfrak a\)-module under the identification above.
Whenever \(L(v,b)\) is a weak \(V\)-module, Lemma~\ref{lem:mode-symbol} and \(G\)-stability of \(X_V\) give
\begin{equation}\label{eq:lowest-support}
  \AV(U_b)\subseteq X_V\cap\mathfrak a.
\end{equation}

To apply Joseph's formula, identify \(W_f\) with \(W_f^{(q)}\) as in Section~\ref{subsec:dynkin-cell} via \(s\mapsto\operatorname{lin}(r^{-1}sr)\).
Write \(\lambda_b-\rho_{\Phi_f^{(1)}}\) for the highest weight of \(U_b\) over \([\mathfrak a,\mathfrak a]\).
Define \(w_{\lambda_b}\) as in Section~\ref{subsec:point-orbits} using the above choice of positive roots.

\begin{lemma}\label{lem:bottom-cell}
  We have \(W_{[\lambda_b]}=W_f^{(q)}\), and the left parabolic factor of \(b\) in \(W_f\) is \(w_{\lambda_b}w_f\).
\end{lemma}

\begin{proof}
  For \(\beta\in\Phi_f^{(1)}\), put \(\alpha=r(\beta-\beta(x_f)\delta)\) and \(\gamma=\operatorname{lin}(w)\beta\).
  Then \(v\alpha=\gamma-\gamma(x')\delta\).
  By \eqref{eq:zero-currents} the highest weight of \(U_b\) over \(\mathfrak a'\) is \(\overline{vb\Lambda}-\rho-kx'\).
  If \(\beta\) is simple for the above choice of positive roots of \(\mathfrak a\), then \(v\alpha\) is an affine simple root since \(x'\in\overline{\mathcal A_{\rm aff}}\).
  Thus \(\langle\widehat\rho,(v\alpha)^\vee\rangle=1\), and
  \[\langle\lambda_b,\beta^\vee\rangle=\langle\overline{vb\Lambda}-\rho-kx',\gamma^\vee\rangle+1=\langle vb\Lambda,(v\alpha)^\vee\rangle.\]
  Since \((v\alpha)^\vee=\gamma^\vee-d_\gamma\gamma(x')K\), linearity on coroots gives, for every \(\beta\in\Phi_f^{(1)}\),
  \[\langle\lambda_b,\beta^\vee\rangle=\langle\overline{vb\Lambda}-(p/q)x',\gamma^\vee\rangle=\langle b\Lambda,\alpha^\vee\rangle.\]
  Since \(b,r\in\widehat W\) and \(\Lambda\in\widehat W(k\Lambda_0+\widehat\rho)\), the pairing is integral if and only if \(\beta-\beta(x_f)\delta\) is an integral root of \(k\Lambda_0\).
  Thus, by Section~\ref{subsec:integral},
  \[\langle b\Lambda,\alpha^\vee\rangle\in\Z\quad\Longleftrightarrow\quad \beta(x_f)\in n_\beta\Z\quad\Longleftrightarrow\quad \beta\in\Phi_f^{(q)}.\]
  Hence \(W_{[\lambda_b]}=W_f^{(q)}\).

  Now let \(\beta\in\Phi_f^{(q)}\) be positive with respect to the choice in Section~\ref{subsec:dynkin-cell}.
  Then \(\alpha\) is a positive affine root of \(W_f\).
  By dominance of \(\Lambda\) and antidominance of \(w_{\lambda_b}^{-1}\lambda_b\) for the integral roots,
  \[b^{-1}\alpha>0\quad\Longleftrightarrow\quad \langle b\Lambda,\alpha^\vee\rangle>0\quad\Longleftrightarrow\quad w_{\lambda_b}^{-1}\beta<0.\]
  Indeed, if the pairing vanishes, \(b^{-1}\alpha\) is a root of \(W_I\) and is negative since \(b\) is longest in \(bW_I\), as in Section~\ref{subsec:block}.
  In this case \(w_{\lambda_b}^{-1}\beta>0\) by minimality of \(w_{\lambda_b}\).
  Thus \(b^{-1}\) and \((w_{\lambda_b}w_f)^{-1}\) have the same inversions among the positive affine roots of \(W_f\).
  This determines the left parabolic factor of \(b\).
\end{proof}

\begin{lemma}\label{lem:select-bottom}
  Suppose \(f\ne0\).
  Let \(b\in\widehat W\) be the longest element of \(bW_I\).
  If \(b\preceq_R z_f\), then \(f\in\AV(U_b)\).
\end{lemma}

\begin{proof}
  Apply parabolic projection \cite[\S4]{GeckInd} to \(b^{-1}\preceq_L z_f^{-1}\) and take inverses.
  By Lemma~\ref{lem:bottom-cell}, this gives \(w_{\lambda_b}w_f\preceq_R w_f^0w_f\) in \(W_f\).
  Since right multiplication by \(w_f\) reverses the right preorder \cite[Corollary~11.7(b)]{lusztig2014}, we obtain
  \[w_f^0\preceq_R w_{\lambda_b}.\]
  For \(\beta\in\Phi_f^{(1)}\) and \(j\in\Z\), the affine reflection \(\xi\mapsto s_\beta\xi+j\beta\) fixes \(\lambda_b\) if and only if \(j=\langle\lambda_b,\beta^\vee\rangle\).
  Since these reflections generate the stabilizer and no nontrivial translation fixes \(\lambda_b\), we obtain
  \[\operatorname{Stab}_{\Z\Phi_f^{(1)}\rtimes W_f^{(1)}}(\lambda_b)\xrightarrow[\sim]{\operatorname{lin}} W_{[\lambda_b]}=W_f^{(q)}.\]
  Choose the alcove containing \(\lambda_b+\epsilon\rho_{\Phi_f^{(1)}}\) for \(0<\epsilon\ll1\) as the base alcove.
  Then the inverse images of \(W_f^{(q)}\) and \(W_{\Phi_0}\) under this isomorphism are standard parabolic subgroups with the above choice of positive roots.
  Transporting the base alcove and both subgroups by \(a\in\Z\Phi_f^{(1)}\rtimes W_f^{(1)}\) conjugates their images by \(\operatorname{lin}(a)\).
  Hence the Springer representations in \eqref{eq:parahoric-springer} are unchanged up to isomorphism.

  By \eqref{eq:joseph} and Lemma~\ref{lem:parahoric-j-cell}, \(\AV(U_b)\) is the closure of the orbit attached to \(w_{\lambda_b}\) in \(\Z\Phi_f^{(1)}\rtimes W_f^{(1)}\).
  Since \(w_f^0\preceq_R w_{\lambda_b}\), \(\AV(U_b)\) contains the orbit \(\OO\) attached to \(w_f^0\).
  Applying Lemma~\ref{lem:parahoric-j-cell} to the inverse image of \(W_{\Phi_0}\) gives
  \[\spr_{\mathfrak a}(\OO,\one)=j_{W_{\Phi_0}}^{W_f^{(1)}}\sgn_{W_{\Phi_0}},\qquad \overline{\OO}\subseteq\AV(U_b).\]
  The parabolic subalgebra \(\bigoplus_{j\in\Z_{\le0}}\g_j(x_f)\) of \(\mathfrak a\) has Levi subalgebra \(\g_0(x_f)\) with root system \(\Phi_0\).
  By \eqref{eq:springer-ind}, \(\OO\) is its Richardson orbit, so \(\overline{\OO}\) contains its nilradical.
  Since \([x_f,f]=-f\), we obtain
  \[f\in\g_{-1}(x_f)\subseteq\bigoplus_{j\in\Z_{<0}}\g_j(x_f)\subseteq\overline{\OO}\subseteq\AV(U_b).\qedhere\]
\end{proof}

\begin{proof}[Proof of \textup{(ii)} \(\Rightarrow\) \textup{(i)} in Theorem~\ref{thm:cell-lower}]
  Assume \textup{(ii)}.
  If \(f=0\), then \(f\in X_V\) by homogeneity and \(V\ne0\).
  Suppose \(f\ne0\) and choose \(y\) as in \textup{(ii)}.
  By Section~\ref{subsec:construct-weak}, there exists \(b\) longest in \(bW_I\) such that \(y\preceq_L b\preceq_R z_f\) and \(L(v,b)\) is a weak \(V\)-module.
  Lemma~\ref{lem:select-bottom} and \eqref{eq:lowest-support} give
  \[f\in\AV(U_b)\subseteq X_V\cap\mathfrak a.\qedhere\]
\end{proof}

\subsection{The fibres over semisimple elements}\label{subsec:levi-nil}
\begin{proof}[Proof of Theorem~\ref{thm:fibres}]
  Up to conjugation, we may assume that \(L=L_s\) is standard.
  Put \(\lfr=\lie L\).
  Since \(s\in X_{L_k(\g)}\), Theorem~\ref{thm:purity} gives \(B_L\ne0\) and \(\Gdual\cdot\OO_{\mathbf c_0}^L=\OO_{\mathbf c_0}\).
  For each \(i\), let \(B^{(i)}\) be the image of \(V^{k_i}(\lfr_i)\) in \(B_L\).
  Since the quotient map \(V_L\to B_L\) factors through the tensor product of these images and \(L_{x_L}^{\lfr}\) is the unique simple quotient of \(B_L\),
  we have surjections \(\bigotimes_i B^{(i)} \overset{\pi}{\twoheadrightarrow} B_L \twoheadrightarrow \bigotimes_i L_{k_i}(\lfr_i).\)
  Taking associated varieties and using \eqref{eq:actual-fibre}, we obtain
  \[\prod_i\bigl(X_{L_{k_i}(\lfr_i)}\cap\NN(\lfr_i)\bigr)\subseteq X_{L_k(\g)}(s)\subseteq \prod_i\bigl(X_{B^{(i)}}\cap\NN(\lfr_i)\bigr).\]
  We show that
  \begin{equation}\label{eq:factor-nil}
    X_{B^{(i)}}\cap\NN(\lfr_i)=X_{L_{k_i}(\lfr_i)}\cap\NN(\lfr_i)
  \end{equation}
  for every \(i\).

  Fix \(i\) and let \(S\) be a simple \(\widehat{\lfr}_i\)-subquotient of \(B^{(i)}\).
  Choose \(\widehat{\lfr}_i\)-submodules \(T\subsetneq A\subseteq B^{(i)}\) such that \(S\simeq A/T\).
  Let \(A'\) and \(T'\) be the respective images of \(A\otimes\bigotimes_{j\ne i}B^{(j)}\) and \(T\otimes\bigotimes_{j\ne i}B^{(j)}\) under \(\pi\).
  Since \(\pi\) preserves the conformal weight in each factor and \((B^{(j)})_0=\C\vac\), we have \(A'\cap B^{(i)}=A\) and \(T'\cap B^{(i)}=T\).
  In particular, \(A'/T'\ne0\).
  The map \(\pi\) induces a surjection from \(S\otimes\bigotimes_{j\ne i}B^{(j)}\) onto \(A'/T'\).
  Hence \(A'/T'\) has the same unique simple quotient as this highest weight module, namely \(S\otimes\bigotimes_{j\ne i}L_{k_j}(\lfr_j)\).
  Applying Theorem~\ref{thm:purity} to this simple subquotient of \(B_L\), we conclude that the orbit attached to \(S\) is the \(i\)-th component of \(\OO_{\mathbf c_0}^L\), which is also the orbit attached to \(L_{k_i}(\lfr_i)\).
  Since \(S\) was arbitrary, \eqref{eq:factor-nil} follows from \eqref{eq:orbit-union}.

  By Corollary~\ref{cor:nil}, Proposition~\ref{prop:levi-compatibility} and \eqref{eq:fibre}, we obtain
  \[X_{L_k(\g)}(s)=\prod_i\bigl(X_{L_{k_i}(\lfr_i)}\cap\NN(\lfr_i)\bigr)=\overline{d_L(\OO_{\mathbf c_0}^L)}=Y(s).\]
  This also holds when \(L\) is a torus, with the empty product interpreted as \(\{0\}\).
\end{proof}

\section{Proof of the main theorem}\label{sec:finish}
\begin{proof}[Proof of Theorem~\ref{thm:main}]
  Fix a semisimple element \(s\in\g\).
  By Theorem~\ref{thm:purity}, \(s\in X_{L_k(\g)}\) if and only if \(s\in Y\).
  Hence the two fibres are either both empty or both nonempty.
  In the latter case, Theorem~\ref{thm:fibres} gives \(X_{L_k(\g)}(s)=Y(s)\).
  The uniqueness of the Jordan decomposition gives \eqref{eq:whole}, and \eqref{eq:main-point} follows from \eqref{eq:incidence}.
\end{proof}

\begin{proof}[Proof of Corollary~\ref{cor:main-geometry}]
  The Jordan class \(J(\lfr,\OO)\) is the image of the irreducible variety \(G\times\zf(\lfr)^{\mathrm{reg}}\times\OO\).
  By~\eqref{eq:whole}, \(X_{L_k(\g)}\) is its closure and is therefore irreducible.
  The descriptions of the semisimple and nilpotent loci in~\eqref{eq:ssnil} follow from Lemma~\ref{lem:jordan} and Corollary~\ref{cor:nil}, respectively.
\end{proof}


\begin{samepage}
\begin{corollary}\label{cor:distinguished}
  For the Levi subgroup \(L\) in Theorem~\ref{thm:main}, we have
  \[X_{L_k(\g)}\subseteq\NN(\g)\quad\Longleftrightarrow\quad \OO_{\mathbf c_0}\text{ is distinguished in }\Gdual\quad\Longleftrightarrow\quad L=G.\]
\end{corollary}

\begin{proof}
  By \eqref{eq:ssnil}, the associated variety is contained in the nilpotent cone exactly when \(\zf(\lfr)=0\), or equivalently \(L=G\).
  This is precisely the case in which \(\OO_{\mathbf c_0}\) is distinguished, by the Bala--Carter classification (see Section~\ref{sec:fibres}).
\end{proof}
\end{samepage}

\section*{Statements and Declarations}

\paragraph{\textbf{Funding.}}
This work was supported by the National Natural Science Foundation of China
(Grant No. 12571028).

\paragraph{\textbf{Competing interests.}} The authors have no relevant financial or non-financial interests to disclose.

\smallskip
\paragraph{\textbf{Data availability.}}  Data sharing is not applicable to this article, as no datasets were generated or analysed during the current study.

\smallskip
\paragraph{\textbf{Declaration.}} During the preparation of this article, the authors used ChatGPT (OpenAI) for mathematical discussion and assistance with calculations.
The authors take full responsibility for the mathematical arguments, calculations, and conclusions presented here.


\begin{thebibliography}{ADFLM25}
  \microtypesetup{protrusion=false}
  \rightskip=0pt plus .5em\relax

  \bibitem[ADS26]{ADS} D.~Adamovi\'c, X.~Dai and K.~Sun,
    \emph{Classification of quasi-lisse simple affine vertex algebras},
    preprint (2026),
    \href{https://arxiv.org/abs/2611.12723v1}{arXiv:2611.12723v1}.

  \bibitem[AV26]{AV} D.~Adamovi\'c and I.~Vukorepa,
    \emph{A new quasi-lisse affine vertex algebra of type \(D_4\)},
    Commun. Contemp. Math. (2026), Paper No.~2650062,
    \href{https://doi.org/10.1142/S0219199726500628}{doi:10.1142/S0219199726500628},
    \href{https://arxiv.org/abs/2504.13783v2}{arXiv:2504.13783v2}.

  \bibitem[Ara12]{Ara12} T.~Arakawa,
    \emph{A remark on the \(C_2\)-cofiniteness condition on vertex algebras},
    Math. Z. \textbf{270} (2012), nos.~1--2, 559--575,
    \href{https://doi.org/10.1007/s00209-010-0812-4}{doi:10.1007/s00209-010-0812-4},
    \href{https://arxiv.org/abs/1004.1492v2}{arXiv:1004.1492v2}.

  \bibitem[Ara14]{AraBGG} T.~Arakawa,
    \emph{Two-sided BGG resolutions of admissible representations},
    Represent. Theory \textbf{18} (2014), 183--222,
    \href{https://doi.org/10.1090/S1088-4165-2014-00454-0}{doi:10.1090/S1088-4165-2014-00454-0},
    \href{https://arxiv.org/abs/1207.4276v3}{arXiv:1207.4276v3}.

  \bibitem[Ara15]{arakawa2015} T.~Arakawa,
    \emph{Associated varieties of modules over Kac--Moody algebras and \(C_2\)-cofiniteness of \(W\)-algebras},
    Int. Math. Res. Not. IMRN (2015), no.~22, 11605--11666,
    \href{https://doi.org/10.1093/imrn/rnu277}{doi:10.1093/imrn/rnu277},
    \href{https://arxiv.org/abs/1004.1554v5}{arXiv:1004.1554v5}.

  \bibitem[ADFLM25]{ADFLM} T.~Arakawa, X.~Dai, J.~Fasquel, B.~Li and A.~Moreau,
    \emph{On some simple orbifold affine VOAs at non-admissible level arising from rank one 4D SCFTs},
    Comm. Math. Phys. \textbf{406} (2025), no.~2, Paper No.~30,
    \href{https://doi.org/10.1007/s00220-024-05196-z}{doi:10.1007/s00220-024-05196-z},
    \href{https://arxiv.org/abs/2403.04472v2}{arXiv:2403.04472v2}.

  \bibitem[AFK24]{AFK} T.~Arakawa, V.~Futorny and L.~K\v{r}i\v{z}ka,
    \emph{Generalized Grothendieck's simultaneous resolution and associated varieties of simple affine vertex algebras},
    preprint (2024),
    \href{https://arxiv.org/abs/2404.02365v2}{arXiv:2404.02365v2}.

  \bibitem[AJM21]{AJM} T.~Arakawa, C.~Jiang and A.~Moreau,
    \emph{Simplicity of vacuum modules and associated varieties},
    J. \'Ec. polytech. Math. \textbf{8} (2021), 169--191,
    \href{https://doi.org/10.5802/jep.144}{doi:10.5802/jep.144},
    \href{https://arxiv.org/abs/2003.12997v1}{arXiv:2003.12997v1}.

  \bibitem[AM17]{AMSheets} T.~Arakawa and A.~Moreau,
    \emph{Sheets and associated varieties of affine vertex algebras},
    Adv. Math. \textbf{320} (2017), 157--209,
    \href{https://doi.org/10.1016/j.aim.2017.08.039}{doi:10.1016/j.aim.2017.08.039},
    \href{https://arxiv.org/abs/1601.05906v4}{arXiv:1601.05906v4}.
    Corrigendum, Adv. Math. \textbf{372} (2020), Paper No.~107302,
    \href{https://doi.org/10.1016/j.aim.2020.107302}{doi:10.1016/j.aim.2020.107302}.

  \bibitem[AM18]{AMJoseph} T.~Arakawa and A.~Moreau,
    \emph{Joseph ideals and lisse minimal \(W\)-algebras},
    J. Inst. Math. Jussieu \textbf{17} (2018), no.~2, 397--417,
    \href{https://doi.org/10.1017/S1474748016000025}{doi:10.1017/S1474748016000025},
    \href{https://arxiv.org/abs/1506.00710v3}{arXiv:1506.00710v3}.

  \bibitem[AvEM22]{AvEM} T.~Arakawa, J.~van Ekeren and A.~Moreau,
    \emph{On the nilpotent orbits arising from admissible affine vertex algebras},
    Proc. Lond. Math. Soc. (3) \textbf{125} (2022), no.~3, 681--699,
    \href{https://doi.org/10.1112/plms.12467}{doi:10.1112/plms.12467},
    \href{https://arxiv.org/abs/2010.08429v2}{arXiv:2010.08429v2}.

  \bibitem[Ark96]{Ark} S.~Arkhipov,
    \emph{A new construction of the semi-infinite BGG resolution},
    preprint (1996),
    \href{https://arxiv.org/abs/q-alg/9605043v3}{arXiv:q-alg/9605043v3}.

  \bibitem[AB09]{AB} S.~Arkhipov and R.~Bezrukavnikov,
    \emph{Perverse sheaves on affine flags and Langlands dual group},
    Israel J. Math. \textbf{170} (2009), no.~1, 135--183,
    \href{https://doi.org/10.1007/s11856-009-0024-y}{doi:10.1007/s11856-009-0024-y},
    \href{https://arxiv.org/abs/math/0201073v6}{arXiv:math/0201073v6}.

  \bibitem[BGWX25]{BGWX} Z.~Bai, F.~Gao, Y.~Wang and X.~Xie,
    \emph{Gelfand--Kirillov dimensions and annihilator varieties of highest weight modules of exceptional Lie algebras},
    preprint (2025, revised 2026),
    \href{https://arxiv.org/abs/2509.24346v3}{arXiv:2509.24346v3}.

  \bibitem[BC76]{BalaCarter} P.~Bala and R.~W. Carter,
    \emph{Classes of unipotent elements in simple algebraic groups. I},
    Math. Proc. Cambridge Philos. Soc. \textbf{79} (1976), no.~3, 401--425,
    \href{https://doi.org/10.1017/S0305004100052403}{doi:10.1017/S0305004100052403}.
    \emph{Classes of unipotent elements in simple algebraic groups. II},
    Math. Proc. Cambridge Philos. Soc. \textbf{80} (1976), no.~1, 1--18,
    \href{https://doi.org/10.1017/S0305004100052610}{doi:10.1017/S0305004100052610}.

  \bibitem[Bez09]{bezrukavnikov2009} R.~Bezrukavnikov,
    \emph{Perverse sheaves on affine flags and nilpotent cone of the Langlands dual group},
    Israel J. Math. \textbf{170} (2009), no.~1, 185--206,
    \href{https://doi.org/10.1007/s11856-009-0025-x}{doi:10.1007/s11856-009-0025-x},
    \href{https://arxiv.org/abs/math/0201256v4}{arXiv:math/0201256v4}.

  \bibitem[Bez16]{BezSt} R.~Bezrukavnikov,
    \emph{On two geometric realizations of an affine Hecke algebra},
    Publ. Math. Inst. Hautes \'Etudes Sci. \textbf{123} (2016), 1--67,
    \href{https://doi.org/10.1007/s10240-015-0077-x}{doi:10.1007/s10240-015-0077-x},
    corrected version
    \href{https://arxiv.org/abs/1209.0403v5}{arXiv:1209.0403v5}.

  \bibitem[Bor86]{Bor86} R.~E. Borcherds,
    \emph{Vertex algebras, Kac--Moody algebras, and the Monster},
    Proc. Natl. Acad. Sci. USA \textbf{83} (1986), no.~10, 3068--3071,
    \href{https://doi.org/10.1073/pnas.83.10.3068}{doi:10.1073/pnas.83.10.3068}.

  \bibitem[Bor81]{Borho} W.~Borho,
    \emph{\"Uber Schichten halbeinfacher Lie-Algebren},
    Invent. Math. \textbf{65} (1981), no.~2, 283--317,
    \href{https://doi.org/10.1007/BF01389016}{doi:10.1007/BF01389016}.

  \bibitem[CM93]{CM} D.~H. Collingwood and W.~M. McGovern,
    \emph{Nilpotent Orbits in Semisimple Lie Algebras},
    Routledge, 2017 (first published in 1993),
    \href{https://doi.org/10.1201/9780203745809}{doi:10.1201/9780203745809}.

  \bibitem[dBF97]{dBF} J.~de Boer and L.~Feh\'er,
    \emph{Wakimoto realizations of current algebras: an explicit construction},
    Comm. Math. Phys. \textbf{189} (1997), no.~3, 759--793,
    \href{https://doi.org/10.1007/s002200050228}{doi:10.1007/s002200050228},
    \href{https://arxiv.org/abs/hep-th/9611083v2}{arXiv:hep-th/9611083v2}.

  \bibitem[DSK06]{DSK} A.~De Sole and V.~G. Kac,
    \emph{Finite vs affine \(W\)-algebras},
    Jpn. J. Math. \textbf{1} (2006), no.~1, 137--261,
    \href{https://doi.org/10.1007/s11537-006-0505-2}{doi:10.1007/s11537-006-0505-2},
    \href{https://arxiv.org/abs/math-ph/0511055v3}{arXiv:math-ph/0511055v3}.

  \bibitem[EW14]{EW} B.~Elias and G.~Williamson,
    \emph{The Hodge theory of Soergel bimodules},
    Ann. of Math. (2) \textbf{180} (2014), no.~3, 1089--1136,
    \href{https://doi.org/10.4007/annals.2014.180.3.6}{doi:10.4007/annals.2014.180.3.6}.

  \bibitem[EK00]{EK} P.~Etingof and D.~Kazhdan,
    \emph{Quantization of Lie bialgebras, Part V: Quantum vertex operator algebras},
    Selecta Math. (N.S.) \textbf{6} (2000), no.~1, 105--130,
    \href{https://doi.org/10.1007/s000290050004}{doi:10.1007/s000290050004},
    \href{https://arxiv.org/abs/math/9808121v1}{arXiv:math/9808121v1}.

  \bibitem[Fas22]{Fasquel} J.~Fasquel,
    \emph{\href{https://pepite-depot.univ-lille.fr/LIBRE/EDMADIS/2022/2022ULILB013.pdf}{Geometry and new rational \(W\)-algebras}},
    Ph.D. thesis, Universit\'e de Lille, 2022,
    \href{https://doi.org/10.70675/2342ccf2z3f14z4b91zbea1z7eed60562520}{doi:10.70675/2342ccf2z3f14z4b91zbea1z7eed60562520}.

  \bibitem[FF92]{FF92} B.~Feigin and E.~Frenkel,
    \emph{Affine Kac--Moody algebras at the critical level and Gelfand--Dikii algebras},
    Internat. J. Modern Phys. A \textbf{7} (1992), Suppl.~1A, 197--215,
    \href{https://doi.org/10.1142/S0217751X92003781}{doi:10.1142/S0217751X92003781}.

  \bibitem[Fie06]{fiebig2006} P.~Fiebig,
    \emph{The combinatorics of category \(\mathcal O\) over symmetrizable Kac--Moody algebras},
    Transform. Groups \textbf{11} (2006), no.~1, 29--49,
    \href{https://doi.org/10.1007/s00031-005-1103-8}{doi:10.1007/s00031-005-1103-8},
    \href{https://arxiv.org/abs/math/0305378v2}{arXiv:math/0305378v2}.

  \bibitem[Fre05]{Frenkel} E.~Frenkel,
    \emph{Wakimoto modules, opers and the center at the critical level},
    Adv. Math. \textbf{195} (2005), no.~2, 297--404,
    \href{https://doi.org/10.1016/j.aim.2004.08.002}{doi:10.1016/j.aim.2004.08.002},
    preprint \emph{Lectures on Wakimoto modules, opers and the center at the critical level},
    \href{https://arxiv.org/abs/math/0210029v2}{arXiv:math/0210029v2}.

  \bibitem[FBZ04]{FBZ04} E.~Frenkel and D.~Ben-Zvi,
    \emph{Vertex Algebras and Algebraic Curves},
    2nd ed., Math. Surveys Monogr. \textbf{88}, Amer. Math. Soc., Providence, RI, 2004,
    \href{https://doi.org/10.1090/surv/088}{doi:10.1090/surv/088}.

  \bibitem[FG04]{FG04} E.~Frenkel and D.~Gaitsgory,
    \emph{\(D\)-modules on the affine Grassmannian and representations of affine Kac--Moody algebras},
    Duke Math. J. \textbf{125} (2004), no.~2, 279--327,
    \href{https://doi.org/10.1215/S0012-7094-04-12524-2}{doi:10.1215/S0012-7094-04-12524-2},
    \href{https://arxiv.org/abs/math/0303173v3}{arXiv:math/0303173v3}.

  \bibitem[FLM89]{FLM89} I.~B. Frenkel, J.~Lepowsky and A.~Meurman,
    \emph{\href{https://shop.elsevier.com/books/vertex-operator-algebras-and-the-monster/frenkel/978-0-12-267065-7}{Vertex Operator Algebras and the Monster}},
    Pure Appl. Math. \textbf{134}, Academic Press, Boston, MA, 1989.

  \bibitem[FZ92]{FZ92} I.~B. Frenkel and Y.~Zhu,
    \emph{Vertex operator algebras associated to representations of affine and Virasoro algebras},
    Duke Math. J. \textbf{66} (1992), no.~1, 123--168,
    \href{https://doi.org/10.1215/S0012-7094-92-06604-X}{doi:10.1215/S0012-7094-92-06604-X}.

  \bibitem[FK21]{FK} V.~Futorny and L.~K\v{r}i\v{z}ka,
    \emph{Positive energy representations of affine vertex algebras},
    Comm. Math. Phys. \textbf{383} (2021), no.~2, 841--891,
    \href{https://doi.org/10.1007/s00220-020-03861-7}{doi:10.1007/s00220-020-03861-7},
    \href{https://arxiv.org/abs/2002.05586v1}{arXiv:2002.05586v1}.

  \bibitem[GLLS25]{GLLS} F.~Gao, B.~Liu, C.-H. Lo and F.~Shahidi,
    \emph{Covering Barbasch--Vogan duality and wavefront sets of genuine representations},
    preprint (2025, revised 2026),
    \href{https://arxiv.org/abs/2511.14750v2}{arXiv:2511.14750v2}.

  \bibitem[GW26]{GW} F.~Gao and R.~Wang,
    \emph{Geometric wavefront sets of genuine Iwahori-spherical representations},
    preprint (2026),
    \href{https://arxiv.org/abs/2601.15670v1}{arXiv:2601.15670v1}.

  \bibitem[Gec03]{GeckInd} M.~Geck,
    \emph{On the induction of Kazhdan--Lusztig cells},
    Bull. Lond. Math. Soc. \textbf{35} (2003), no.~5, 608--614,
    \href{https://doi.org/10.1112/S0024609303002236}{doi:10.1112/S0024609303002236}.

  \bibitem[Gen24]{Genra} N.~Genra,
    \emph{Twisted Zhu algebras},
    preprint (2024),
    \href{https://arxiv.org/abs/2409.09656v1}{arXiv:2409.09656v1}.

  \bibitem[Ger61a]{GerA} M.~Gerstenhaber,
    \emph{On dominance and varieties of commuting matrices},
    Ann. of Math. (2) \textbf{73} (1961), no.~2, 324--348,
    \href{https://doi.org/10.2307/1970336}{doi:10.2307/1970336}.

  \bibitem[Ger61b]{GerClassical} M.~Gerstenhaber,
    \emph{Dominance over the classical groups},
    Ann. of Math. (2) \textbf{74} (1961), no.~3, 532--569,
    \href{https://doi.org/10.2307/1970297}{doi:10.2307/1970297}.

  \bibitem[GK07]{GK07} M.~Gorelik and V.~G. Kac,
    \emph{On simplicity of vacuum modules},
    Adv. Math. \textbf{211} (2007), no.~2, 621--677,
    \href{https://doi.org/10.1016/j.aim.2006.09.004}{doi:10.1016/j.aim.2006.09.004},
    \href{https://arxiv.org/abs/math-ph/0606002v2}{arXiv:math-ph/0606002v2}.

  \bibitem[GH07]{GH} U.~G\"ortz and T.~J. Haines,
    \emph{The Jordan--H\"older series for nearby cycles on some Shimura varieties and affine flag varieties},
    J. Reine Angew. Math. \textbf{609} (2007), 161--213,
    \href{https://doi.org/10.1515/CRELLE.2007.063}{doi:10.1515/CRELLE.2007.063},
    \href{https://arxiv.org/abs/math/0402143v1}{arXiv:math/0402143v1}.

  \bibitem[Hes76]{Hesselink} W.~Hesselink,
    \emph{Singularities in the nilpotent scheme of a classical group},
    Trans. Amer. Math. Soc. \textbf{222} (1976), 1--32,
    \href{https://doi.org/10.1090/S0002-9947-1976-0429875-8}{doi:10.1090/S0002-9947-1976-0429875-8}.

  \bibitem[JS25]{JS} C.~Jiang and J.~Song,
    \emph{Associated varieties of simple affine VOAs \(L_k(\mathfrak{sl}_3)\) and \(W\)-algebras \(W_k(\mathfrak{sl}_3,f)\)},
    Comm. Math. Phys. \textbf{406} (2025), no.~5, Paper No.~104,
    \href{https://doi.org/10.1007/s00220-025-05291-9}{doi:10.1007/s00220-025-05291-9},
    \href{https://arxiv.org/abs/2409.03552v3}{arXiv:2409.03552v3}.

  \bibitem[JSW26]{JSW} C.~Jiang, J.~Song and T.~Wu,
    \emph{Maximal ideals of universal affine vertex algebras},
    preprint (2026),
    \href{https://arxiv.org/abs/2612.10317v1}{arXiv:2612.10317v1}.

  \bibitem[Jos85]{Joseph} A.~Joseph,
    \emph{On the associated variety of a primitive ideal},
    J. Algebra \textbf{93} (1985), no.~2, 509--523,
    \href{https://doi.org/10.1016/0021-8693(85)90172-3}{doi:10.1016/0021-8693(85)90172-3}.

  \bibitem[Kac90]{kac1990} V.~G. Kac,
    \emph{Infinite-Dimensional Lie Algebras},
    3rd ed., Cambridge Univ. Press, Cambridge, 1990,
    \href{https://doi.org/10.1017/CBO9780511626234}{doi:10.1017/CBO9780511626234}.

  \bibitem[Kac98]{Kac98} V.~G. Kac,
    \emph{Vertex Algebras for Beginners},
    2nd ed., Univ. Lecture Ser. \textbf{10}, Amer. Math. Soc., Providence, RI, 1998,
    \href{https://doi.org/10.1090/ulect/010}{doi:10.1090/ulect/010}.

  \bibitem[KW89]{KW89} V.~G. Kac and M.~Wakimoto,
    \emph{Classification of modular invariant representations of affine algebras},
    in \emph{Infinite-Dimensional Lie Algebras and Groups} (Luminy-Marseille, 1988),
    Adv. Ser. Math. Phys. \textbf{7}, World Sci. Publ., Teaneck, NJ, 1989, 138--177.

  \bibitem[KW04]{KW} V.~G. Kac and M.~Wakimoto,
    \emph{Quantum reduction and representation theory of superconformal algebras},
    Adv. Math. \textbf{185} (2004), no.~2, 400--458,
    \href{https://doi.org/10.1016/j.aim.2003.12.005}{doi:10.1016/j.aim.2003.12.005},
    \href{https://arxiv.org/abs/math-ph/0304011v2}{arXiv:math-ph/0304011v2}.
    Corrigendum, Adv. Math. \textbf{193} (2005), no.~2, 453--455,
    \href{https://doi.org/10.1016/j.aim.2005.01.001}{doi:10.1016/j.aim.2005.01.001}.

  \bibitem[KW08]{KW08} V.~G. Kac and M.~Wakimoto,
    \emph{On rationality of \(W\)-algebras},
    Transform. Groups \textbf{13} (2008), nos.~3--4, 671--713,
    \href{https://doi.org/10.1007/s00031-008-9028-7}{doi:10.1007/s00031-008-9028-7},
    \href{https://arxiv.org/abs/0711.2296v1}{arXiv:0711.2296v1}.

  \bibitem[KT00]{KT2} M.~Kashiwara and T.~Tanisaki,
    \emph{Characters of irreducible modules with non-critical highest weights over affine Lie algebras},
    in \emph{Representations and Quantizations} (Shanghai, 1998),
    Higher Education Press, Beijing, and Springer-Verlag, Berlin, 2000, 275--296,
    \href{https://arxiv.org/abs/math/9903123v2}{arXiv:math/9903123v2}.

  \bibitem[KL79]{kazhdan1979} D.~Kazhdan and G.~Lusztig,
    \emph{Representations of Coxeter groups and Hecke algebras},
    Invent. Math. \textbf{53} (1979), no.~2, 165--184,
    \href{https://doi.org/10.1007/BF01390031}{doi:10.1007/BF01390031}.

  \bibitem[LL04]{LL04} J.~Lepowsky and H.~Li,
    \emph{Introduction to Vertex Operator Algebras and Their Representations},
    Progr. Math. \textbf{227}, Birkh\"auser, Boston, MA, 2004,
    \href{https://doi.org/10.1007/978-0-8176-8186-9}{doi:10.1007/978-0-8176-8186-9}.

  \bibitem[Li05]{LiPseudo} H.~Li,
    \emph{Pseudoderivations, pseudoautomorphisms and simple current modules for vertex algebras},
    in \emph{Infinite-Dimensional Aspects of Representation Theory and Applications},
    Contemp. Math. \textbf{392}, Amer. Math. Soc., Providence, RI, 2005, 55--65,
    \href{https://doi.org/10.1090/conm/392/07353}{doi:10.1090/conm/392/07353},
    \href{https://arxiv.org/abs/math/0503041v1}{arXiv:math/0503041v1}.

  \bibitem[Lus84]{Lus84} G.~Lusztig,
    \emph{Characters of Reductive Groups over a Finite Field},
    Ann. of Math. Stud. \textbf{107}, Princeton Univ. Press, Princeton, NJ, 1984,
    \href{https://doi.org/10.1515/9781400881772}{doi:10.1515/9781400881772}.

  \bibitem[Lus89]{lusztig1989} G.~Lusztig,
    \emph{\href{https://repository.dl.itc.u-tokyo.ac.jp/record/39432/files/jfs360208.pdf}{Cells in affine Weyl groups, IV}},
    J. Fac. Sci. Univ. Tokyo Sect. IA Math. \textbf{36} (1989), no.~2, 297--328.

  \bibitem[Lus03]{lusztig2014} G.~Lusztig,
    \emph{Hecke Algebras with Unequal Parameters},
    CRM Monogr. Ser. \textbf{18}, Amer. Math. Soc., Providence, RI, 2003,
    \href{https://doi.org/10.1090/crmm/018}{doi:10.1090/crmm/018}.
    Revised edition (2014),
    \href{https://arxiv.org/abs/math/0208154v2}{arXiv:math/0208154v2}.

  \bibitem[Lus09]{LusUni} G.~Lusztig,
    \emph{Unipotent classes and special Weyl group representations},
    J. Algebra \textbf{321} (2009), no.~11, 3418--3449,
    \href{https://doi.org/10.1016/j.jalgebra.2008.04.004}{doi:10.1016/j.jalgebra.2008.04.004},
    \href{https://arxiv.org/abs/0711.4287v1}{arXiv:0711.4287v1}.

  \bibitem[LS79]{LS} G.~Lusztig and N.~Spaltenstein,
    \emph{Induced unipotent classes},
    J. Lond. Math. Soc. (2) \textbf{19} (1979), no.~1, 41--52,
    \href{https://doi.org/10.1112/jlms/s2-19.1.41}{doi:10.1112/jlms/s2-19.1.41}.

  \bibitem[Mac72]{Macdonald} I.~G. Macdonald,
    \emph{Some irreducible representations of Weyl groups},
    Bull. Lond. Math. Soc. \textbf{4} (1972), no.~2, 148--150,
    \href{https://doi.org/10.1112/blms/4.2.148}{doi:10.1112/blms/4.2.148}.

  \bibitem[Mer98]{Mer} A.~S. Merkurjev,
    \emph{\href{https://www.mathnet.ru/php/archive.phtml?jrnid=aa&option_lang=eng&paperid=864&wshow=paper}{Comparison of the equivariant and the standard \(K\)-theory of algebraic varieties}},
    St. Petersburg Math. J. \textbf{9} (1998), no.~4, 815--850.

  \bibitem[SYZ25]{SYZ25} P.~Shan, W.~Yan and Q.~Zhao,
    \emph{Cyclotomic level maps and associated varieties of simple affine vertex algebras},
    preprint (2025, revised 2026),
    \href{https://arxiv.org/abs/2507.09254v2}{arXiv:2507.09254v2}.

  \bibitem[SYZ26]{SYZ} P.~Shan, W.~Yan and Q.~Zhao,
    \emph{Associated varieties of simple affine vertex algebras at rational levels},
    Sci. China Math. \textbf{69} (2026), no.~12, 3519--3536,
    \href{https://doi.org/10.1007/s11425-026-2667-7}{doi:10.1007/s11425-026-2667-7},
    \href{https://arxiv.org/abs/2606.08990v2}{arXiv:2606.08990v2}.

  \bibitem[Spa82]{Spalt} N.~Spaltenstein,
    \emph{Classes unipotentes et sous-groupes de Borel},
    Lecture Notes in Math. \textbf{946}, Springer-Verlag, Berlin, 1982,
    \href{https://doi.org/10.1007/BFb0096302}{doi:10.1007/BFb0096302}.
    Closure diagrams reproduced by J.~Adams,
    \href{https://math.umd.edu/~jda/unipotentOrbits/}{\emph{Tables of unipotent orbits}}.

  \bibitem[Tho87]{Thomason} R.~W. Thomason,
    \emph{Algebraic \(K\)-theory of group scheme actions},
    in \emph{Algebraic Topology and Algebraic \(K\)-Theory} (Princeton, NJ, 1983),
    Ann. of Math. Stud. \textbf{113}, Princeton Univ. Press, Princeton, NJ, 1987, 539--563,
    \href{https://doi.org/10.1515/9781400882113-021}{doi:10.1515/9781400882113-021}.

  \bibitem[Wei18]{Weissman} M.~H. Weissman,
    \emph{\(L\)-groups and parameters for covering groups},
    Ast\'erisque \textbf{398} (2018), 33--186,
    \href{https://doi.org/10.24033/ast.1046}{doi:10.24033/ast.1046},
    \href{https://arxiv.org/abs/1507.01042v2}{arXiv:1507.01042v2}.

  \bibitem[Zhu96]{Zhu96} Y.~Zhu,
    \emph{Modular invariance of characters of vertex operator algebras},
    J. Amer. Math. Soc. \textbf{9} (1996), no.~1, 237--302,
    \href{https://doi.org/10.1090/S0894-0347-96-00182-8}{doi:10.1090/S0894-0347-96-00182-8}.
\end{thebibliography}
\end{document}